\documentclass[11pt,twoside,a4paper]{article}
\newcommand{\shorttitle}{Retained genealogies and sampling thresholds}
\ifdefined\pdfinfoomitdate
  \pdftrailerid{}
\fi

\usepackage[T1]{fontenc}
\usepackage[utf8]{inputenc}
\usepackage{lmodern}
\usepackage[
  a4paper,textwidth=158mm,textheight=236mm,
  headheight=14pt,headsep=6mm,footskip=11mm,top=30mm
]{geometry}
\usepackage{amsmath,amssymb,amsthm,mathtools}

\usepackage{graphicx,xcolor,booktabs,enumitem,placeins}
\usepackage{microtype,fancyhdr,titlesec,caption}
\usepackage[numbers,sort&compress]{natbib}
\usepackage[hypertexnames=false]{hyperref}

\definecolor{ink}{rgb}{.06,.20,.31}
\hypersetup{
  colorlinks,linkcolor=ink,citecolor=ink,urlcolor=ink,
  pdfauthor={},pdftitle={},pdfcreator={},pdfproducer={},
  bookmarksnumbered=true,linktoc=all
}
\newcommand{\doi}[1]{\href{https://doi.org/#1}{\mbox{\nolinkurl{#1}}}}

\setlist{nosep,topsep=4pt,leftmargin=*}

\providecommand{\natexlab}[1]{#1}
\renewcommand{\bibsection}{\section*{References}\pdfbookmark[1]{References}{paper-bib}}

\titleformat{\section}[block]{\centering\large\bfseries}{\thesection.}{.45em}{}
\titleformat{\subsection}[hang]{\normalsize\bfseries}{\thesubsection.}{.45em}{}
\titlespacing*{\section}{0pt}{2.6ex plus .6ex minus .3ex}{1.35ex}
\titlespacing*{\subsection}{0pt}{1.8ex plus .4ex minus .25ex}{.85ex}

\newtheorem{theorem}{Theorem}
\newtheorem{proposition}{Proposition}
\newtheorem{lemma}{Lemma}
\newtheorem{corollary}{Corollary}
\theoremstyle{definition}
\newtheorem{definition}{Definition}
\newtheorem{algorithm}{Algorithm}
\theoremstyle{remark}
\newtheorem{remark}{Remark}

\newcommand{\PP}{\mathbb{P}}
\newcommand{\EE}{\mathbb{E}}
\newcommand{\VV}{\mathbb{V}}
\newcommand{\1}{\mathbf{1}}
\newcommand{\Hist}{\mathcal{H}}
\newcommand{\Tree}{\mathcal{T}}
\newcommand{\Leaves}{\mathcal{L}}
\newcommand{\Nodes}{\mathcal{N}}
\newcommand{\SampleTree}{\mathcal{S}}
\newcommand{\SurvEvent}{\mathcal{E}_{\mathrm{surv}}}
\newcommand{\Fil}{\mathcal{F}}

\newcommand{\papertitle}{Retained genealogies and sampling thresholds\\
  in Markov branching processes}
\newcommand{\authorline}{Margherita Bruno, Gurvan Hermange and Samis Trevezas}
\newcommand{\authorblock}{%
  {\large\scshape Margherita Bruno$^{2,3}$,
   \href{https://orcid.org/0009-0003-6182-4054}{Gurvan Hermange}$^{2,3}$\\[2pt]
   and \href{https://orcid.org/0000-0003-2262-8299}{Samis Trevezas}$^{1,2}$}\par}

\begin{document}
\pdfbookmark[0]{Retained genealogies and sampling thresholds in Markov branching processes}{paper}
\thispagestyle{plain}
\begin{center}
  {\LARGE\bfseries\papertitle\par}
  \vspace{12pt}
  \authorblock
\end{center}
\begingroup
  \small
  \noindent$^{1}$Department of Mathematics, National and Kapodistrian University of Athens,
  Panepistimiopolis, 15784 Athens, Greece.\\
  $^{2}$Universit\'e Paris-Saclay, CentraleSup\'elec, MICS, Gif-sur-Yvette, France.\\
  $^{3}$Cancer Data Science, IHU PRISM National PRecISion Medicine Center in Oncology,
  Universit\'e Paris-Saclay, Gustave Roussy, Inserm, CentraleSup\'elec, 94805 Villejuif,
  France.\par
  \smallskip
  \noindent Correspondence to Samis Trevezas,
  \href{mailto:strevezas@math.uoa.gr}{strevezas@math.uoa.gr}.\par
\endgroup

\begin{abstract}
  The genealogy of a living population can shrink abruptly when a single individual dies. For
  supercritical Markov branching processes with finite offspring variance, we prove a joint
  functional central limit theorem for the size of this genealogy at population crossings, its
  running maximum and the passage times. On survival, the peak and the count at passage have
  the same Gaussian fluctuation. We control the risk of missing a split in a later uniform
  sample, conditional on its feasibility, for every sampling delay. The least recording
  threshold grows quadratically with sample size. A finite third offspring moment is necessary
  and sufficient for a linear correction and a finite fourth moment for a bounded remainder.
  The correction affects peak storage on the Gaussian scale. We obtain exact thresholds for a
  binary model of stem-cell growth.
\end{abstract}

\begingroup
  \par
\endgroup

\addtocontents{toc}{\protect\setcounter{tocdepth}{-1}}
\section{Introduction}
\label{sec:introduction}

In a branching process, the individuals alive at time $t$ and their distinct ancestors form
a tree, the \emph{retained genealogy}. Let $C(t)$ count the living individuals and $N(t)$
all vertices of this tree. When an individual dies childless, $C$ decreases by one. The tree
loses the individual and every ancestor for which it was the last living descendant. Even
with binary reproduction, a single death can remove an arbitrarily long ancestral line.

For a supercritical Markov branching process with finite offspring variance, $N(t)/C(t)$
converges almost surely on survival to a constant $\kappa_N$ by the theory of
\citet{Nerman_convergence_1981}. Let $\tau_n$ be the first time that $C$ reaches or exceeds
$n$. How much larger can the peak $P_n=\sup_{t\le\tau_n}N(t)$ be than $N(\tau_n)$? On
survival, $(P_n-N(\tau_n))/\sqrt n$ tends to zero in probability. As the level varies, the
two counts centred at $\kappa_N n$ and scaled by $\sqrt n$ converge to the same Gaussian
process, jointly with the centred and scaled passage times.

The choice of level arises in the simulation of sampled trees. If genealogical recording
ends at $\tau_n$, a split in a later sample is lost precisely when two sampled individuals
have the same ancestor at $\tau_n$. We call this event a \emph{collision}. In studies of
clonal growth the sample may comprise only a few cells, even when the clone has been
expanding for decades.

For a uniform sample of $K$ distinct individuals, we control the collision probability
conditional on at least $K$ individuals being alive at sampling. The bound must hold for
every duration after the crossing. At fixed tolerance the least admissible threshold grows
quadratically with $K$. Its linear correction, when it exists, changes the predicted peak
storage by an amount of the same order as the Gaussian fluctuations.

\subsection{Genealogies at population-size crossings}

The difference $N(t)-C(t)$ counts the dead individuals with descendants alive at $t$.
\citet{vatutin_total_1994} studied this count in a critical reduced Bellman--Harris process.
For earlier work on reduced trees see
\citet{Fleischmann_structure_1977,yakymiv_reduced_1981,yakymiv_asymptotic_1986}. For general
branching processes, \citet[Section~7, Example~1]{Nerman_convergence_1981} gives precisely
the characteristic defining $N(t)$ \citep[see also][]{Jagers_growth_1984,JNcomposition1984}.

\citet[Problem~14.2]{HolmgrenJanson2017} ask which Crump--Mode--Jagers processes yield an
asymptotically normal count when one characteristic is observed at the first passage of
another. Theorem~\ref{thm:functional} answers this question for the Markov model above, with
$N$ evaluated at the first passage of $C$.

If every individual has at least one child, $(C,N-C)$ is a two-type branching process in
which the second type is inactive. In this case \citet[Corollary~3.30(i)]{Janson2004} gives
the functional count limit at passage and the peak equals the terminal count. With childless
deaths, $C$ and $N$ together need not determine the law of the next jump in $N$
(Remark~\ref{rem:history-erasure}).

The related fixed-time question is Problem~14.3 of \citet{HolmgrenJanson2017}. Retention can
depend on arbitrarily many generations, beyond the fixed depth in
\citet[Theorem~3.8]{Berzunza_central_2025}. The central limit theorem of
\citet[Theorem~2.8]{Charmoy_central_2017} allows dependence on progeny under a uniform
moment condition of order greater than two on the normalised centred count. Under a second
moment alone, finite-dimensional limits at fixed time offsets follow from
\citet{Iksanov_asymptotic_2024} after a change of representation. Attaching the finite
descendant trees to the individuals with infinite descent makes both counts sums of
individual characteristics on the surviving skeleton (Section~\ref{supp:sec:cmj-comparison}
of the supplement). For multitype processes see \citet{Kolesko_multitype_2026}.

Passage times and running maxima require control of the path between observation dates. We
obtain this control by bounding the lengths of ancestral chains lost at a death and treating
large offspring numbers separately (Lemma~\ref{lem:osc}). The resulting functional central
limit theorem on moving time intervals (Theorem~\ref{thm:retained-node-fluctuation})
requires only finite offspring variance. Related functional limits concern the
coming-generation martingale \citep{IKMmart}, sums over living particles under a fourth
moment assumption \citep[Theorem~2.6]{DeanHorton} and processes with a growing number of
founders \citep{DramePardoux2026}. For random observation times in a two-urn model see
\citet{KoleskoSavaHuss2025}.

The limit in Theorem~\ref{thm:functional} is stable. At each level the common Gaussian
fluctuation is independent of the limiting passage-time error. The second moment is
necessary for the passage-time limit at this scale (Remark~\ref{rem:time-sharp}). With
childless deaths, Section~\ref{supp:sec:local-peak} of the supplement resolves the
difference between peak and terminal counts down to individual vertices.

\subsection{Ancestry of a later sample}

For uniform samples taken at a fixed date, the distribution of coalescence times is well
studied \citep{Lambert2003,chen_asymptotic_2013,johnston_coalescent_2021}. In a birth--death
process \citet{harris_coalescent_2020} give the joint law of the split times.
\citet{Cheek2022} allows sampling at a population-size crossing. Here the sample is taken
later and we count its distinct ancestors at the crossing. Related sampling problems concern
the kin of a chosen individual \citep{Waugh1981,JoffeWaugh1982}, ancestral reproductive bias
\citep{Igelbrink_ancestral_2024}, heavy-tailed offspring \citep{HarrisPardo2024}, multitype
trees \citep{Angtuncio2026} and sampling along branches \citep{HarrisKagan2026}.

For a sample from a single generation, \citet{Maki1989} and, in the multitype case,
\citet{Contador2025} give conditions under which the sampled individuals have distinct
parents with probability tending to one. In our setting $K$ is of order $\sqrt n$ and the
collision probability need not vanish. For a fixed positive duration, the leading term
follows by conditioning on the family sizes and applying the birthday limit of
\citet[Theorem~6.1(2)]{SchulteGeers2014}. For growing samples in birth--death trees,
\citet{SchweinsbergShuai2025} study the lengths of branches subtending a given number of
tips.

We seek a bound valid for every duration, conditional on there being at least $K$
individuals to sample without replacement. The integral of
\citet[Proposition~1]{GrosjeanHuillet2018} gives the probability that a sample is feasible
and its members have distinct ancestors at the earlier date. We use the branching property
to express this integral as a beta expectation and prove that it decreases with duration
(Theorem~\ref{thm:beta}). Division by the probability of feasibility changes the problem.
For small samples the collision probability can exceed its long-time limit at a finite
duration. For each fixed offspring law, however, the long-time limit gives the exact
supremum for all sufficiently large samples (Theorem~\ref{thm:optimization}).

At the first crossing the population may exceed the threshold. We therefore require the
bound at every population size at or above it. At fixed tolerance the first two offspring
moments determine the quadratic coefficient (Theorem~\ref{thm:expansion}). With a finite
third moment, Corollary~\ref{cor:design} gives asymptotic quantiles of peak storage. If the
third moment is infinite, the quadratic approximation eventually overestimates the threshold
by more than any fixed multiple of $K$ (Proposition~\ref{prop:sharp-moments}).

\subsection{Sampled trees and clonal growth}

In myeloproliferative neoplasms, shared mutations in sampled cells help reconstruct the
history of a clone descended from a mutated haematopoietic stem cell (HSC)
\citep{VanEgeren_reconstructing_2021,Williams_life_2022}. The age and growth rate of the
clone inform studies of disease progression and treatment response
\citep{hermange_initiation_2022,Hermange_optimizing_2023,hermange_minimal_dose_2024,Snyder_mathematical_2026}.
A branching process describes the division and differentiation of individual cells
\citep{Kimmel_branching_2015}. In the model of \citet{hermange_initiation_2022}, each HSC
produces zero, one or two active HSCs.

The clonal fraction (CF) provides additional information on population size. In a companion
study, Bruno et al.\ (unpublished manuscript) simulate the lineage-through-time (LTT) curve
of a sample jointly with the CF for approximate Bayesian computation (ABC). In the
approximation studied here, a sample taken at the crossing represents the later sample, with
terminal branches extended to the observation date. The effect on inference depends on which
features of the sample are observed.

Coalescence depths between consecutive tips in planar order encode the genealogy
\citep{Popovic2004,LambertPopovic2013}. For binary branching, reconstructed trees and
coalescent point processes give direct access to sample genealogies
\citep{lambert_population_2008,stadler_incomplete_2009,lambert_birthdeath_2013}. For the
joint law with population size see \citet{lambert_coalescent_2018}. Exact simulation and
likelihood methods are available for other observation schemes
\citep{Celentano_exact_2025,dieselhorst_information_2026,King2026}.

We compare the full and approximate genealogies by a coupling that preserves the population
observation (Theorem~\ref{thm:threshold-to-LTT}). In the joint limit of
Theorem~\ref{thm:hidden}, the total variation distance between the laws of the precisely
dated LTT curves tends to the limiting conditional collision probability, even when the
crossing time is unobserved. Under the same coupling the expected area between the
normalised curves is $O(K^{-1})$ (Proposition~\ref{prop:area}). A lost split may thus be
detectable from its date and have little effect on an integrated discrepancy.

In the HSC model the Yule separation probabilities of \citet{EPW2006} enter an exact bound
for every sample size (Theorem~\ref{thm:binary-sharp-collision}). At fixed sample size and
tolerance, the extinction probability determines the threshold, while storage also depends
on the growth advantage of the clone. Algorithm~\ref{alg:binary} in
Section~\ref{sec:application} combines the threshold with exact continuation of the
population.

\section{The branching model and the retained genealogy}
\label{sec:preliminaries}
Start with one active individual. At the end of an exponential lifetime of rate $\alpha>0$
it is replaced by $\nu$ active children. Lifetimes and offspring numbers are independent,
and the pairs are independent and identically distributed across individuals. Assume
supercriticality and finite offspring variance. Write
\begin{equation}
  \label{eq:general-parameters}
  \begin{aligned}
    &\PP(\nu=j)=p_j,\quad j=0,1,\ldots,\qquad
    f(z)=\sum_{j\ge0}p_jz^j,\\
    &m_1=f'(1)>1,\qquad m_{[2]}=f''(1)<\infty,\qquad r=\alpha(m_1-1),
  \end{aligned}
\end{equation}
where $f$ is the offspring probability generating function. The extinction probability $q$
is the smallest fixed point of $f$ in $[0,1]$ and satisfies $0\le q<1$. We allow unbounded
offspring and specify any additional moment condition or upper bound $J$ where needed. Write
$(x)_k=x(x-1)\cdots(x-k+1)$ with $(x)_0=1$, and $x_+=\max\{x,0\}$.

Label individuals by finite words on $\{1,2,\ldots\}$, with founder $\varnothing$.
Individual $u$ is born at $\sigma_u$ and replaced at $\sigma_u+\zeta_u$. The completed
natural filtration $(\Fil_t)$ records births, replacements and offspring revealed by time
$t$. Write $B(t)$ for the number born by $t$, including the founder. Since $C\le B$ and $B$
jumps by $\nu$, the drift of $B^2$ is at most $\alpha(2m_1+\EE[\nu^2])B^2$. Stop when $B$
first reaches or exceeds $m$. At most $m$ replacements occur up to this stop, so the stopped
count has finite second moment even with the last jump included. Gronwall's inequality gives
a bound independent of $m$ on compact intervals. This excludes explosion and yields
$\EE[B^2(t)]<\infty$ by Fatou's lemma. The argument applies to any higher integer moment
finite for $\nu$.

The three trees used in the simulation have different roles.
\begin{enumerate}[label=(\roman*)]
  \item The historical tree $\Hist$ has vertex set $V(\Hist)$ consisting of all individuals
  ever born, with edges joining each child to its parent.
  \item The pruned extant tree $\Tree_t$ contains all individuals with an active descendant
  at $t$, counting each active individual as its own descendant.
  \item On $\{C(T)\ge K\}$, the sampled reduced tree $\overline{\SampleTree}^{(K)}_T$ is
  formed by choosing $K$ active individuals uniformly without replacement at time $T$,
  taking their rooted ancestral genealogy, and suppressing non-root unary vertices.
\end{enumerate}
For each $u$ let $C_u(a)$ count its active descendants at age $a$ of the family. Write
$\Nodes_t$ and $\Leaves_t$ for the vertex and active leaf sets of $\Tree_t$. Thus
\begin{equation}
  \label{eq:retained-vertices}
  \begin{aligned}
    \Nodes_t&=\{u\in V(\Hist):\sigma_u\le t,\ C_u(t-\sigma_u)>0\},\\
    N(t)&=|\Nodes_t|,\qquad C(t)=|\Leaves_t|.
  \end{aligned}
\end{equation}
Both counts vanish after extinction. We denote the event of survival by
\begin{equation*}
  \SurvEvent=\{C(t)>0\text{ for all }t\ge0\}.
\end{equation*}

In the chronological tree an individual is represented by a segment ending at its
replacement, which dates the possible branch point. Sampled tips lie at the observation
time. Suppressing a unary vertex adds the lengths of its two adjacent edges. We keep the
origin at time zero and its stem when present. Endpoints introduced to draw life segments do
not affect $N(t)$.

\begin{remark}
\label{rem:historical-tree}
A simulation can maintain $\Tree_t$ by recursively deleting extinct pendant lineages
\citep[Algorithm~2]{Moreno2024}. Suppressing unary vertices during recording, as in pedigree
simplification \citep{Kelleher2018}, changes the storage count. Genealogies of sampled
individuals can also discard the ancestry of unsampled lineages \citep{King2022}. Here every
active leaf is a potential member of the sample until it is drawn.

Label the sampled tips $1,\ldots,K$ and identify trees up to root- and label-preserving
isometry. The resulting chronological trees, including stem and observation time, form a
standard Borel space. After unary suppression there are finitely many combinatorial shapes,
each parametrised by its edge lengths.
\end{remark}

For each $\ell\in\Leaves_{t-}$ let $H_t(\ell)$ be the number of vertices that would be
deleted if $\ell$ died childless at $t$. With $u\preceq\ell$ denoting ancestry including
equality,
\begin{equation*}
  H_t(\ell)=\sum_{u\preceq\ell}\1_{\{C_u((t-\sigma_u)-)=1\}}.
\end{equation*}
Deletion of this pendant chain gives $N(t)=N(t-)-H_t(\ell)$. Replacement by $j\ge1$ children
retains the parent and adds $j$ vertices, changing $C$ by $j-1$.

\begin{remark}
\label{rem:history-erasure}
Knowing both $C$ and $N$ can still leave the deletion law undetermined. Suppose $p_0p_d>0$
for some $d\ge2$. Let the founder and then one of its children each produce $d$ children.
Now let either $d-1$ grandchildren or all $d-1$ unsplit children of the founder die
childless. In both cases $d$ active and two inactive vertices remain. In the first tree one
active leaf has deletion length two. In the second all deletion lengths are one. Recording
the rooted tree with its active leaves gives a Markov state. Birth times and the current
time also preserve the chronology. For related tree-valued processes with different pruning
rules see \citet{Abraham_continuum-tree-valued_2012,Abraham_pruning_2012}.
\end{remark}

For the sampled tree, $L_T^{(K)}(a)$ is the number of ancestral lineages at chronological
time $T-a$, for $0\le a\le T$. At branching times we choose the values that make its
backward-time path right-continuous. This choice has no effect on integrated LTT distances.
We write $L(\mathfrak t)$ for the resulting measurable function of a chronological sampled
tree $\mathfrak t$.

\subsection{Random characteristics}
\label{sec:CMJ}
A vertex occupies storage as long as its family survives. This gives a random characteristic
in the sense of Crump--Mode--Jagers (CMJ) theory.

An individual's reproduction measure is $\xi=\nu\delta_\zeta$, where
$\zeta\sim\operatorname{Exp}(\alpha)$. The associated mean measure, Laplace transform and
discounted mean reproduction age are
\begin{equation}
  \label{eq:CMJ-measure}
  \mu_\xi(da)=\alpha m_1e^{-\alpha a}\,da,\qquad
  \widehat{\mu}_\xi(z)=\frac{\alpha m_1}{\alpha+z},\qquad
  \beta=\int_0^\infty a e^{-ra}\mu_\xi(da)=\frac1{\alpha m_1}.
\end{equation}
The transform is defined for $\operatorname{Re}z>-\alpha$, and $\widehat{\mu}_\xi(r)=1$.
Thus our Markov branching model is a Bellman--Harris process with Malthusian parameter $r$,
within the wider CMJ class.

Let $C^{(1)}$ denote a generic copy of the population started from one individual. The
active and retained characteristics vanish on negative ages and, for $a\ge0$, are given by
\begin{equation}
  \label{eq:characteristics}
  \begin{aligned}
    &\psi(a)=\1_{\{a<\zeta\}},\qquad
    \phi(a)=\1_{\{C^{(1)}(a)>0\}},\\
    &C(t)=\sum_u\psi_u(t-\sigma_u),\qquad
    N(t)=\sum_u\phi_u(t-\sigma_u).
  \end{aligned}
\end{equation}
For each $u$ we evaluate $\phi_u$ on the subtree rooted at $u$. Marks on disjoint subtrees
are independent, whereas an ancestor's mark can depend on arbitrarily distant descendants.

We use the following ratio theorem for the storage count and later for the bracket of a
martingale on the reduced tree.
\begin{lemma}
\label{lem:Nerman-specialization}
Under \eqref{eq:general-parameters}, let $\chi$ be a non-negative, measurable, c\`adl\`ag
characteristic that vanishes on negative ages. For each $u$, define $\chi_u$ by applying the
same measurable rule to the descendant tree rooted at $u$, with ages measured from its
birth. If
\begin{equation*}
  \EE\left[\sup_{a\ge0}e^{-ra/2}\chi(a)\right]<\infty,
\end{equation*}
then, on $\SurvEvent$,
\begin{equation}
  \label{eq:Nerman-specialization}
  \frac{\sum_u\chi_u(t-\sigma_u)}{C(t)}
  \longrightarrow \alpha m_1\int_0^\infty e^{-ra}\EE[\chi(a)]\,da
  \qquad\text{almost surely}.
\end{equation}
\end{lemma}

\begin{proof}
Apply the ratio theorem of \citet[Section~7]{Nerman_convergence_1981} in the form given by
\citet[equation~(5.5) and Remarks~5.5 and~5.10]{HolmgrenJanson2017}. The latter remarks
allow extinction and dependence on descendants, respectively. Include the lifetime in each
individual's marks. The birth law in \eqref{eq:CMJ-measure} is non-lattice, has no mass at
zero and satisfies $\widehat{\mu}_\xi(r/2)<\infty$. The displayed integrability condition is
their condition (A6) with exponent $r/2$, and $\psi$ is bounded. Divide the two limits
relative to the total number born, using
$\int_0^\infty e^{-ra}\EE[\psi(a)]\,da=1/(\alpha m_1)$.
\end{proof}

\section{Moment identities and first-order asymptotics}
\label{sec:first-order}
Write $g_t$ for the probability generating function of $C(t)$, with $0^0=1$. The extinction
and survival probabilities at time $t$ are $Q(t)=g_t(0)$ and $u(t)=1-Q(t)$, respectively.
Conditioning on the ancestor's lifetime, and using independence of its child families after
replacement, gives
\begin{equation*}
  g_t(z)=ze^{-\alpha t}
  +\alpha\int_0^t e^{-\alpha s}f(g_{t-s}(z))\,ds.
\end{equation*}
Multiplying by $e^{\alpha t}$ and changing variables inside the integral yields the backward
equations
\begin{equation}
  \label{eq:population-pgf}
  \partial_tg_t(z)=\alpha\bigl(f(g_t(z))-g_t(z)\bigr),\quad g_0(z)=z,
  \qquad Q'(t)=\alpha\bigl(f(Q(t))-Q(t)\bigr),\quad Q(0)=0.
\end{equation}
The integral equation gives continuity and then differentiability. Since extinction is
absorbing, $Q(t)\uparrow q$ and $u(t)\downarrow 1-q$.

We first collect the classical moments of the active population
\citep{Athreya_branching_1972}. The coefficient
\begin{equation*}
  \Gamma=\frac{m_{[2]}}{m_1-1},\qquad
  \Gamma-1=\frac{\EE[(\nu-1)^{2}]}{m_1-1}>0
\end{equation*}
links the variability of family sizes to the probability of sampling relatives in
Section~\ref{sec:families}.
\begin{proposition}
\label{prop:population-moments}
For $t\ge0$,
\begin{equation}
  \label{eq:population-moments}
  \EE[C(t)]=e^{rt},\qquad
  \EE[(C(t))_2]=\Gamma e^{rt}(e^{rt}-1),\qquad
  \VV[C(t)]=(\Gamma-1)e^{rt}(e^{rt}-1).
\end{equation}
\end{proposition}

\begin{proof}
Differentiate \eqref{eq:population-pgf} once and twice at $z=1$ from the left. The
dominating birth count justifies these derivatives on compact time intervals. The mean
$c_1(t)=\EE C(t)$ solves $c_1'=rc_1$, $c_1(0)=1$. The factorial moment
$c_2(t)=\EE[(C(t))_2]$ solves $c_2'=rc_2+\alpha m_{[2]}c_1^{\,2}$, $c_2(0)=0$. Integration
and the identity $\VV[C(t)]=c_2(t)+c_1(t)-c_1^{\,2}(t)$ give \eqref{eq:population-moments}.
\end{proof}

The next identities give the mean and variance of the storage count at a prescribed time,
including extinct populations.
\begin{proposition}
\label{prop:EN}
Let $M(t)=\EE[N(t)]$ and $A_N(t)=\EE[(N(t))_2]$. Then
\begin{align}
  M(t)&=u(t)+\alpha m_1\int_0^t e^{rs}u(t-s)\,ds,\label{eq:EN-general}\\
  A_N'(t)&=rA_N(t)+2\alpha m_1M(t)+\alpha m_{[2]}M^{2}(t),
  \qquad A_N(0)=0.\label{eq:AN-ODE}
\end{align}
Consequently,
\begin{equation}
  \label{eq:AN-integral}
  \begin{aligned}
    A_N(t)&=\alpha e^{rt}\int_0^t e^{-rs}\bigl(2m_1M(s)+m_{[2]}M^{2}(s)\bigr)\,ds,\\
    \VV[N(t)]&=A_N(t)+M(t)-M^{2}(t).
  \end{aligned}
\end{equation}
With
\begin{equation}
  \label{eq:kappaN}
  \kappa_N=\alpha m_1\int_0^\infty e^{-ra}u(a)\,da,
\end{equation}
the mean satisfies $M(t)\sim\kappa_Ne^{rt}$ and the variance satisfies
\begin{equation}
  \label{eq:VN-asymptotic}
  \VV[N(t)]\sim(\Gamma-1)\kappa_N^{2}e^{2rt}.
\end{equation}
\end{proposition}

\begin{proof}
Let $(\zeta,\nu)$ be the lifetime and offspring number of the ancestor, and let $N_i$ be the
retained counts in its independent child families, extended by zero to negative times. The
branching decomposition is
\begin{equation}
  \label{eq:retained-first-generation}
  N(t)=\1_{\{C(t)>0\}}
  +\1_{\{\zeta\le t\}}\sum_{i=1}^{\nu}N_i(t-\zeta).
\end{equation}
The root contributes exactly when the family survives to $t$. Taking expectations gives
\begin{equation}
  \label{eq:retained-mean-renewal}
  M(t)=u(t)+\alpha m_1\int_0^t e^{-\alpha s}M(t-s)\,ds.
\end{equation}
Write $k(s)=\alpha m_1e^{-\alpha s}$ for $s\ge0$ and let $*$ denote convolution on
$[0,\infty)$. Then
\begin{equation*}
  k^{*n}(s)=(\alpha m_1)^n e^{-\alpha s}\frac{s^{n-1}}{(n-1)!},\qquad
  \sum_{n\ge1}k^{*n}(s)=\alpha m_1e^{rs}.
\end{equation*}
The remainder after $n$ iterations of \eqref{eq:retained-mean-renewal} on $[0,T]$ is bounded
by $\sup_{s\le T}M(s)(\alpha m_1T)^n/n!$, which tends to zero by the birth-count bound.
Summing the convolutions gives \eqref{eq:EN-general}.

Given $\zeta=s\le t$ and $\nu=j$, put $X=\sum_{i=1}^jN_i(t-s)$. Since $N(t)=X+\1_{\{X>0\}}$,
its second factorial power equals $(X)_2+2X$. By independence the conditional mean of
$(X)_2$ is $jA_N(t-s)+(j)_2M^2(t-s)$. On $\{\zeta>t\}$ the factorial power vanishes. Hence
\begin{equation*}
  e^{\alpha t}A_N(t)=\alpha\int_0^t e^{\alpha a}
  \bigl(m_1A_N(a)+m_{[2]}M^2(a)+2m_1M(a)\bigr)\,da .
\end{equation*}
Local boundedness first gives continuity and then differentiability. This proves
\eqref{eq:AN-ODE} and \eqref{eq:AN-integral}.

From \eqref{eq:EN-general}, $M(t)=\kappa_N e^{rt}+O(1)$, since $u$ is bounded. Substituting
this expression into \eqref{eq:AN-integral} gives
$A_N(t)=\Gamma\kappa_N^2e^{2rt}+O((1+t)e^{rt})$, which proves \eqref{eq:VN-asymptotic}.
\end{proof}

For multitype populations the corresponding means satisfy a system of Markov renewal
equations \citep[Theorem~4.2]{KMT2026}. Here the scalar resolvent also controls centred sums
when a parent's contribution depends on the very subtrees in the sum
(Lemma~\ref{lem:desc-moment}). Section~\ref{supp:sec:moment-details} of the supplement
derives the mixed moment of $N$ and $C$.

To separate variation in the size of the clone from variation in its genealogy, we first
identify the random growth factor common to both counts.
\begin{proposition}
\label{prop:W-law}
The non-negative martingale $e^{-rt}C(t)$ converges almost surely and in $L^{2}$ to a random
variable $W$, with
\begin{equation}
  \label{eq:W-definition}
  \begin{aligned}
    &W=\lim_{t\to\infty}e^{-rt}C(t),\qquad
    \EE[W]=1,\qquad \VV[W]=\Gamma-1,\\
    &\{W>0\}=\SurvEvent\quad\text{up to null sets}.
  \end{aligned}
\end{equation}
Its distribution satisfies
\begin{equation}
  \label{eq:W-smoothing}
  W\stackrel d=e^{-r\zeta}\sum_{i=1}^{\nu}W_i,
\end{equation}
where the $W_i$ are independent copies of $W$, independent of $(\zeta,\nu)$.
\end{proposition}

\begin{proof}
The branching property gives $\EE[C(t+s)\mid\Fil_t]=C(t)e^{rs}$, and
\eqref{eq:population-moments} gives
\begin{equation*}
  \EE[(e^{-rt}C(t))^2]=\Gamma-(\Gamma-1)e^{-rt}\le\Gamma .
\end{equation*}
The $L^2$ martingale convergence theorem yields both limits and the stated moments. For
$t\ge\zeta$,
\begin{equation*}
  e^{-rt}C(t)=e^{-r\zeta}\sum_{i=1}^{\nu}e^{-r(t-\zeta)}C_i(t-\zeta).
\end{equation*}
Letting $t\to\infty$ in the finitely many independent child families gives
\eqref{eq:W-smoothing}. Hence $\PP(W=0)$ is a fixed point of $f$, strictly below one since
$\EE W=1$. It equals $q$ by strict convexity. As extinction implies $W=0$, the events agree
up to null sets.
\end{proof}

Nerman's ratio theorem identifies $\kappa_N$ as the long-run number of vertices stored per
active individual on a surviving trajectory.
\begin{corollary}
\label{cor:AS-ratio}
On $\SurvEvent$,
\begin{equation}
  \label{eq:AS-ratio}
  \frac{N(t)}{C(t)}\longrightarrow\kappa_N\quad\text{almost surely},
  \qquad e^{-rt}N(t)\longrightarrow\kappa_NW\quad\text{almost surely}.
\end{equation}
The second convergence also holds on extinction.
\end{corollary}

\begin{proof}
The characteristic $\phi$ in \eqref{eq:characteristics} is c\`adl\`ag, bounded by one, and
has expectation $u(a)$ at age $a\ge0$. Lemma~\ref{lem:Nerman-specialization} therefore gives
the ratio limit with coefficient \eqref{eq:kappaN}. Multiplying by $e^{-rt}C(t)$ and using
\eqref{eq:W-definition} gives the second limit on survival. On extinction, both counts are
zero after the finite extinction time.
\end{proof}

\section{Fluctuations of the retained genealogy}
\label{sec:fluctuations}

The ratio limit \eqref{eq:AS-ratio} suggests two distinct errors. One arises in
approximating the retained count by a multiple of the active count. The other arises in
approximating the active count by its limiting exponential growth curve. Write
\begin{equation*}
  D(t)=N(t)-\kappa_N C(t),\qquad U(t)=e^{rt}W-C(t).
\end{equation*}
For the living population of a binary homogeneous branching process,
\citet[Theorem~3.2]{Henry2017} gives a fixed-time fluctuation limit of the second kind. For
$D$ we compute the variance at a fixed date using the reduced tree. Evaluating both errors
at passage and controlling the peak require a joint limit over an interval.

\subsection{A reduced genealogy with retained-vertex marks}
Fix $t>0$. Write $\PP^{(t)}=\PP(\,\cdot\mid C(t)>0)$ with expectation $\EE^{(t)}$. For
$0\le s\le t$, let $Y_s^{(t)}$ count those active at $s$ with descendants at $t$, and let
$R_s^{(t)}$ count the vertices of $\Tree_t$ born by $s$. Under $\PP^{(t)}$,
\begin{equation*}
  Y_0^{(t)}=R_0^{(t)}=1,\qquad
  Y_t^{(t)}=C(t),\qquad R_t^{(t)}=N(t).
\end{equation*}
Let $\mathcal R_s^{(t)}$ record this reduced genealogy up to $s$, including replacements
with only one retained child. It reveals which lines are represented at $t$. Given this
information, each residual family need only survive to $t$. By branching and memorylessness
the $Y_s^{(t)}$ residual families evolve independently under this conditioning.

The process $Y^{(t)}$ is the finite-horizon reduced branching process of
\citet{yakymiv_reduced_1981,yakymiv_asymptotic_1986}. The extra coordinate $R^{(t)}$ records
the cost of each surviving child, including those born at unary events invisible in
$Y^{(t)}$.

\begin{lemma}
\label{lem:reduced-rates}
Under $\PP^{(t)}$, the transitions at time $0\le s<t$ with remaining duration $a=t-s$ are
\begin{equation}
  \label{eq:reduced-rates}
  (y,\rho)\longrightarrow(y+j-1,\rho+j)
  \quad\text{at rate }y\gamma_j(t-s),\qquad
  \gamma_j(a)=\alpha u^{j-1}(a)\frac{f^{(j)}(Q(a))}{j!},\quad j\ge1.
\end{equation}
The rates satisfy
\begin{equation}
  \label{eq:reduced-identities}
  \sum_{j\ge1}j\gamma_j(a)=\alpha m_1,
  \qquad
  b_R(a):=\sum_{j\ge1}(j-1)\gamma_j(a)
  =r-\frac{u'(a)}{u(a)}.
\end{equation}
\end{lemma}

\begin{proof}
Independent thinning at replacement gives the generating function $f(Q(a)+u(a)z)$ for the
retained children. Each outcome $j\ge1$ implies survival to $t$. Its probability times
$\alpha/u(a)$ gives the conditional rate by continuity of $u$. Indeed, integrating over the
first replacement time bounds the probability of two or more replacements in one family over
length $\delta$ by $\alpha^2m_1\delta^2/\{2(1-q)\}$ under the conditioning. Differentiating
at $z=1$ gives the first identity in \eqref{eq:reduced-identities}. Subtract the total rate
$\alpha(1-f(Q(a)))/u(a)$ and use \eqref{eq:population-pgf} for the second.
\end{proof}

For example, if $I_j^{(t)}$ counts the internal vertices with $j$ retained children,
counting the edges of the tree gives
\begin{equation*}
  N(t)=2C(t)-1+I_1^{(t)}-\sum_{j\ge3}(j-2)I_j^{(t)}.
\end{equation*}
The unary term can be random even with binary offspring. To compute the variance of $D(t)$
we reveal the reduced tree progressively. Each residual family starts with a vertex already
counted in $R_s^{(t)}$. By \eqref{eq:EN-general} and \eqref{eq:kappaN} its expected
contribution beyond that vertex is
\begin{equation*}
  h(a):=\EE[D(a)\mid C(a)>0]-1
  =\frac{M(a)-\kappa_N e^{ra}}{u(a)}-1
  =-\frac{\alpha m_1}{u(a)}\int_0^\infty e^{-rz}u(a+z)\,dz.
\end{equation*}
Thus $h(0)=-\kappa_N$, $|h|\le\alpha m_1/r$ and $h(a)\to-\alpha m_1/r$ by dominated
convergence. Write
\begin{equation*}
  v(a)=\sum_{j\ge1}\gamma_j(a)\{j+(j-1)h(a)\}^2,\qquad
  I(t)=\int_0^t e^{-ra}u(a)v(a)\,da .
\end{equation*}
The identity $\sum_{j\ge1}j^2\gamma_j(a)=\alpha(m_1+u(a)m_{[2]})$ shows that $v$ is bounded.
These functions give both the finite-time variance and its limiting coefficient.

\begin{proposition}
\label{prop:reduced-martingale}
Under $\PP^{(t)}$ the process
\begin{equation*}
  M_s^{(t)}=R_s^{(t)}+h(t-s)Y_s^{(t)}-1-h(t),\quad 0\le s\le t,
\end{equation*}
is a square-integrable martingale with predictable quadratic variation
\begin{equation}
  \label{eq:reduced-bracket}
  \langle M^{(t)}\rangle_s=\int_0^sY_{z-}^{(t)}v(t-z)\,dz.
\end{equation}
Under the original law,
\begin{equation}
  \label{eq:D-moments}
  \begin{aligned}
    d_N(t):=\EE[D(t)]&=u(t)(1+h(t)),\\
    \VV[D(t)]&=e^{rt}I(t)+u(t)(1-u(t))(1+h(t))^2.
  \end{aligned}
\end{equation}
For $X(t)=D(t)-\1_{\{C(t)>0\}}$ the formulas hold with $1+h(t)$ replaced by $h(t)$.
\end{proposition}

\begin{proof}
The contribution of individuals already replaced is $R_s^{(t)}-Y_s^{(t)}$. Adding the
conditional means of the residual families gives
\begin{equation*}
  \EE^{(t)}[D(t)\mid\mathcal R_s^{(t)}]
  =R_s^{(t)}+h(t-s)Y_s^{(t)} .
\end{equation*}
Subtracting the initial value gives $M^{(t)}$, square integrable by
Proposition~\ref{prop:EN}. Its paths have finite variation between jumps. Compensating the
squared jumps $\{j+(j-1)h(t-s)\}^2$ by \eqref{eq:reduced-rates} gives
\eqref{eq:reduced-bracket}. Under the original law, setting both coordinates to zero on
extinction by $t$, we have $\EE[Y_s^{(t)}\mid\Fil_s]=C(s)u(t-s)$. Hence martingale isometry
gives
\begin{equation*}
  u(t)\EE^{(t)}[(M_t^{(t)})^2]=\int_0^t e^{rs}u(t-s)v(t-s)\,ds=e^{rt}I(t).
\end{equation*}
On $\{C(t)>0\}$ we have $D(t)=M_t^{(t)}+1+h(t)$ and $X(t)=M_t^{(t)}+h(t)$. Both vanish
otherwise.
\end{proof}

The variance of the storage error per expected active individual therefore has limit
\begin{equation}
  \label{eq:sigma-N-general}
  \sigma_N^2=\lim_{t\to\infty}e^{-rt}\VV[D(t)]
  =\int_0^\infty e^{-ra}u(a)v(a)\,da<\infty.
\end{equation}
The non-negative integrand avoids the cancellation of the leading terms in the separate
count moments (Section~\ref{supp:sec:moment-details}). This is the variance coefficient used
to size storage in \eqref{eq:quant}. Corollary~\ref{supp:cor:bracket-ratio} gives its
pathwise interpretation.

\begin{corollary}
\label{cor:degeneracy}
If $p_0>0$ then $\sigma_N^2>0$. If $p_0=0$ then
\begin{equation*}
  \kappa_N=\frac{m_1}{m_1-1},\qquad
  \sigma_N^2=\frac{\VV[\nu]}{(m_1-1)^3}.
\end{equation*}
\end{corollary}

\begin{proof}
For $p_0>0$, $\gamma_1(a)=\alpha f'(Q(a))>0$ at every positive age and the corresponding
jump is one. For $p_0=0$, $u=1$, $\gamma_j=\alpha p_j$ and the jumps are $(m_1-j)/(m_1-1)$.
Substitution gives the result. In particular, if $\nu=d$ almost surely, then
$N(t)=(dC(t)-1)/(d-1)$ identically.
\end{proof}

The filtration in Proposition~\ref{prop:reduced-martingale} depends on the terminal time. To
work in the original filtration $(\Fil_t)$, we control the number of vertices with a single
active descendant and the lengths of the chains they form. The next estimate also applies to
ancestors retained across a fixed cut. Write $\|X\|_p=(\EE|X|^p)^{1/p}$ for $1\le p<\infty$.
Constants denoted by $B$ may vary.

\begin{lemma}
\label{lem:desc-moment}
Let $\chi(a)$ be a bounded measurable function of age and the descendant tree of an
individual. It may depend on the subtree beyond age $a$. Let $A_\chi(t)$ sum these marks at
ages $t-\sigma_u$ over all individuals born by $t$. Write $g(a)=\EE[\chi(a)]$ and set
\begin{equation*}
  a_\chi=\alpha m_1\int_0^\infty e^{-ra}g(a)\,da,\qquad
  X_\chi(t)=A_\chi(t)-a_\chi C(t).
\end{equation*}
Then, uniformly for marks with a common bound,
\begin{equation*}
  \EE[X_\chi(t)]=g(t)-\alpha m_1\int_0^\infty e^{-ra}g(t+a)\,da,\qquad
  \EE[X_\chi^{\,2}(t)]\le B e^{rt}.
\end{equation*}
If $\EE[\nu^4]<\infty$, then also $\EE[|X_\chi(t)|^4]\le B e^{2rt}$.
\end{lemma}

\begin{proof}
The birth count gives local moment bounds. The mean of $A_\chi$ solves
\eqref{eq:retained-mean-renewal} with $g$ in place of $u$. Its resolvent gives the stated
bounded mean of $X_\chi$.

Write $d(t)=\EE[X_\chi(t)]$ and $Y=X_\chi-d$. Separating the centred child terms gives
\begin{equation*}
  Y(t)=\xi(t)+S(t),\qquad S(t)=\1_{\{\zeta\le t\}}\sum_{i=1}^{\nu}Y_i(t-\zeta).
\end{equation*}
Here, with $d=0$ at negative ages,
\begin{equation*}
  \xi(t)=\chi(t)-a_\chi\1_{\{\zeta>t\}}-d(t)+\nu\1_{\{\zeta\le t\}}d(t-\zeta).
\end{equation*}
Its $p$th norm is bounded for $p=2$, and for $p=4$ under the fourth moment assumption. The
root term $\xi(t)$ may depend on $S(t)$. Given $(\zeta,\nu)$ the child terms are independent
and centred. For $v_p(t)=\EE[|Y(t)|^p]$ and $k_2(s)=\alpha m_{[2]}e^{-\alpha s}$, this
gives, whenever the indicated moments exist,
\begin{equation*}
  \EE[S^2(t)]=(k*v_2)(t),\qquad
  \EE[S^4(t)]=(k*v_4)(t)+3(k_2*v_2^{\,2})(t).
\end{equation*}
Put $B_p(T)=\sup_{t\le T}e^{-rt/2}\|Y(t)\|_p$. For $t\le T$, Cauchy--Schwarz gives
\begin{equation*}
  L(t):=v_2(t)-(k*v_2)(t)=\EE[\xi(t)\{2Y(t)-\xi(t)\}]
  \le B\{1+B_2(T)e^{rt/2}\}.
\end{equation*}
Apply the resolvent of \eqref{eq:retained-mean-renewal} to $v_2=L+k*v_2$ and multiply by
$e^{-rt}$. Since $\int_0^\infty e^{-rs/2}\,ds<\infty$, we get $B_2^{\,2}(T)\le B(1+B_2(T))$.
Hence $v_2(t)=O(e^{rt})$. If $\EE[\nu^4]<\infty$, the second term for $\EE[S^4(t)]$ is
$O(e^{2rt})$ and the first is at most $\rho e^{2rt}B_4^{\,4}(T)$, where
\begin{equation*}
  \rho=\int_0^\infty e^{-2rs}k(s)\,ds=\frac{\alpha m_1}{\alpha+2r}<1.
\end{equation*}
Minkowski's inequality gives $B_4(T)\le B+\rho^{1/4}B_4(T)$, proving the uniform bound.
\end{proof}

Each vertex with exactly one active descendant belongs to just one deletion chain. Thus
$\sum_\ell H_t(\ell)=N_1(t-)$, where $N_1$ counts these vertices. The coefficient from
Lemma~\ref{lem:desc-moment} for their indicator is
\begin{equation*}
  \kappa_1=\alpha m_1\int_0^\infty e^{-ra}\PP(C(a)=1)\,da .
\end{equation*}
The rate of entering zero gives $u'(t)=-\alpha p_0\PP(C(t)=1)$. Integration by parts yields
$p_0\kappa_1=m_1-(m_1-1)\kappa_N$. A replacement by $j\ge1$ changes $D$ by
$j-\kappa_N(j-1)$, whereas the childless death of $\ell$ changes it by $\kappa_N-H_t(\ell)$.
Summing their rates gives
\begin{equation}
  \label{eq:forward-drift}
  D(t)=D(0)+M_D(t)+\int_0^t B_D(s)\,ds,\qquad
  B_D(s)=-\alpha p_0\{N_1(s)-\kappa_1 C(s)\},
\end{equation}
where $M_D$ is a martingale in $(\Fil_t)$. The second moment of the birth count justifies
localisation on compact intervals. By Lemma~\ref{lem:desc-moment}, $D$ and $B_D$ have
bounded means and second moments of order at most $e^{rt}$.

To control large deletions, let $G_a$ denote the generation of the unique active individual
on $\{C(a)=1\}$, with the founder in generation zero. Set $G_a=0$ otherwise. Given survival
to $a$, we have $C(a)=1$ precisely when every replacement in the reduced tree was unary. In
particular,
\begin{equation}
  \label{eq:unique-depth}
  \EE[\1_{\{C(a)=1\}}z^{G_a}]
  =\exp\left(-\alpha a+\alpha z\int_0^a f'(Q(s))\,ds\right),\qquad z\ge0.
\end{equation}
Indeed, under $\PP^{(a)}$ the unary events up to the first split are a Poisson process of
rate $\gamma_1(a-s)$ stopped by an independent clock of rate $\sum_{j\ge2}\gamma_j(a-s)$.
Conditional on no split by $a$, $G_a$ is therefore Poisson with mean
$\int_0^a\gamma_1(s)\,ds$. Multiplying its generating function by $u(a)$ and the no-split
probability gives \eqref{eq:unique-depth}, since $\gamma_1(s)=\alpha f'(Q(s))$ and
$\sum_j\gamma_j=\alpha+u'/u$ by \eqref{eq:reduced-identities}.

Choose $\theta>0$ so small that $e^\theta f'(q)<1$ and $e^{4\theta}\widehat{\mu}_\xi(2r)<1$,
possible since $f$ is strictly convex on $(0,1)$ and $f'(q)<1$. The mark
\begin{equation*}
  \chi(a)=\1_{\{C(a)=1\}}\bigl(e^{\theta(G_a+1)}-e^{\theta G_a}\bigr)
\end{equation*}
has bounded mean uniformly in $a$ by \eqref{eq:unique-depth}. Thus
$\EE[A_\chi(t)]\le B e^{rt}$ by the mean renewal formula, applied first to truncated marks
and then by monotone convergence. Summing down the pendant chains gives
\begin{equation}
  \label{eq:pendant}
  A_\chi(t-)=\sum_{\ell\in\Leaves_{t-}}\bigl(e^{\theta H_t(\ell)}-1\bigr).
\end{equation}
Thus a single characteristic controls the sizes of all possible deletions. The next lemma
uses the exponential bound for deletions and only a second moment for births.

\begin{lemma}
\label{lem:osc}
For $X=D,U$, every $L<\infty$ with $L>0$ and every $\varepsilon>0$,
\begin{equation}
  \label{eq:osc}
  \lim_{h\downarrow0}\limsup_{t\to\infty}
  \PP\left(\sup_{\substack{0\le v,w\le L\\ |v-w|\le h}}
  |X(t+v)-X(t+w)|>\varepsilon e^{rt/2}\right)=0.
\end{equation}
\end{lemma}

\begin{proof}
Use \eqref{eq:forward-drift} for $D$. For $U$ write
\begin{equation*}
  U(t)-U(0)=r\int_0^t U(s)\,ds-M_C(t),\qquad
  M_C(t)=C(t)-1-r\int_0^t C(s)\,ds .
\end{equation*}
Although $U$ involves the terminal variable $W$, $M_C$ is a martingale in the original
filtration. Given $\Fil_t$ the future population martingale limits $W_{t,i}$ are independent
copies of $W$, and
\begin{equation}
  \label{eq:future-W}
  U(t)=\sum_{i=1}^{C(t)}(W_{t,i}-1).
\end{equation}
Thus $\EE[U^2(t)]=(\Gamma-1)e^{rt}$. For either drift $B_X=B_D$ or $rU$, the square of any
drift increment over length at most $h$ in the window is bounded by
$h\int_t^{t+L}B_X^{\,2}(s)\,ds$, of expectation $O_L(he^{rt})$.

For each of $M_C,M_D$ split the jumps at absolute size $R>\max(1,\kappa_N)$ and compensate
each part separately. At time $s$ the expected rate of squared jumps larger than $R$ is at
most $\epsilon_R e^{rs}$, with $\epsilon_R\to0$. For positive offspring the jump size is at
most $B(1+\nu)$, so finite variance suffices. For a childless death with a large jump,
$H_s(\ell)>R$. Use $H_s^{\,2}(\ell)\le B e^{-\theta R/2}e^{\theta H_s(\ell)}$ and
\eqref{eq:pendant}. Doob's inequality bounds the expected squared maximum of the compensated
large-jump increments on $[t,t+L]$ by $B_L\epsilon_R e^{rt}$.

For the remaining martingale $M_R$ the predictable rates of the sums of squared and fourth
powers of jumps are at most $B_R C(s-)$. On an interval $[a,a+h]\subseteq[t,t+L]$ the
increment $Q$ of $[M_R]$ is the sum of its compensator increment and a martingale increment
with second moment at most $B_R\int_a^{a+h}\EE C(s)\,ds$. By \eqref{eq:population-moments}
and the Burkholder--Davis--Gundy inequality
\citep{Burkholder_distribution_1973,Jacod_limit_2003},
\begin{equation*}
  \EE\sup_{0\le v\le h}|M_R(a+v)-M_R(a)|^4
  \le B\EE[Q^2]\le B_{R,L}(h^2e^{2rt}+he^{rt}).
\end{equation*}
Partition the window at mesh $h$. Two times at distance at most $h$ lie in one or two
adjacent intervals. Markov's inequality and a union bound over the mesh bound the
probability in \eqref{eq:osc} by
\begin{equation*}
  B_{\varepsilon,L}(h+\epsilon_R)+B_{\varepsilon,R,L}(h+e^{-rt}).
\end{equation*}
Take $t\to\infty$, then $h\downarrow0$, then $R\to\infty$. The fourth moment estimate was
needed only for the truncated jumps.
\end{proof}

\subsection{Joint fluctuations over bounded time intervals}
Write $\mathbf X(t)=(D(t),U(t))^{\,\mathsf T}$ and $\Fil_\infty=\sigma(\bigcup_t\Fil_t)$.
Stable convergence is relative to $\Fil_\infty$, hence joint with every bounded variable
measurable in the original history. This allows the window to be shifted by the random
growth factor $W$ at passage. We use the Skorokhod $J_1$ topology on compact intervals.

\begin{theorem}
\label{thm:retained-node-fluctuation}
There is a continuous centred stationary Gaussian process $(\mathcal Z,\mathcal G)$ on
$\mathbb R$, independent of $\Fil_\infty$, such that on every compact interval of $s$,
\begin{equation}
  \label{eq:retained-joint-CLT}
  \bigl(e^{-r(t+s)/2}\mathbf X(t+s)\bigr)_s
  \xrightarrow{\mathrm{st}}
  \bigl(\sqrt W\,(\mathcal Z(s),\mathcal G(s))^{\,\mathsf T}\bigr)_s
  \qquad(t\to\infty).
\end{equation}
The covariance matrix of the Gaussian process at $0$ and $v\ge0$, with rows corresponding to
time zero, is
\begin{equation}
  \label{eq:window-kernel}
  \mathcal K(v)=\lim_{t\to\infty}
  e^{-rt-rv/2}\EE[\mathbf X(t)\mathbf X(t+v)^{\,\mathsf T}].
\end{equation}
In particular $\mathcal K_{11}(0)=\sigma_N^2$, $\mathcal K_{12}(v)=0$ and
$\mathcal K_{22}(v)=(\Gamma-1)e^{-rv/2}$.
\end{theorem}

\begin{proof}
We first identify the covariance at two dates. In the first-generation decomposition of
$\mathbf X(t)$ the child terms sum to
$\1_{\{\zeta\le t\}}\sum_{i=1}^{\nu}\mathbf X_i(t-\zeta)$. By
\eqref{eq:retained-first-generation} and \eqref{eq:W-smoothing} the remaining term is
\begin{equation*}
  \boldsymbol\xi(t)=
  \bigl(\1_{\{C(t)>0\}}-\kappa_N\1_{\{\zeta>t\}},\,
  (e^{rt}W-1)\1_{\{\zeta>t\}}\bigr)^{\,\mathsf T}.
\end{equation*}
It has bounded second moment since, conditional on $\zeta>t$, $e^{rt}W$ has the law of $W$.
Write $F_v(t)=\EE[\mathbf X(t)\mathbf X(t+v)^{\,\mathsf T}]$. Terms from the same child give
$k*F_v$. Terms from distinct children are bounded by independence and the bounded means.
Products involving a root term are $O_v(e^{rt/2})$ by Cauchy--Schwarz. Thus $L_v=F_v-k*F_v$
is $O_v(e^{rt/2})$, and the resolvent gives
\begin{equation}
  \label{eq:kernel-resolvent}
  \mathcal K(v)=\alpha m_1 e^{-rv/2}\int_0^\infty e^{-rt}L_v(t)\,dt .
\end{equation}
The value of $\mathcal K_{11}(0)$ follows from \eqref{eq:D-moments}. Given $\Fil_{t+v}$,
$U(t+v)$ has mean zero and variance $(\Gamma-1)C(t+v)$ by \eqref{eq:future-W}. This gives
$\mathcal K_{12}(v)=0$ and, since $U(t)-e^{-rv}U(t+v)$ is $\Fil_{t+v}$-measurable, the
stated value of $\mathcal K_{22}(v)$.

For finite-dimensional convergence, fix $A>0$ and cut the tree at $s_0=t-A$. The old
ancestors contribute on the same scale as the means of the restarted families. We show that
these contributions cancel to leading order.

Restart at the individuals active at $s_0$. For $a\ge0$,
\begin{equation}
  \label{eq:early-cut-decomposition}
  \mathbf X(s_0+a)=\sum_{i=1}^{C(s_0)}\mathbf X_i(a)
  +(R(a),0)^{\,\mathsf T},\qquad 0\le R(a)\le N(s_0).
\end{equation}
Here $U$ is additive and $R(a)$ counts ancestors already inactive at $s_0$ with descendants
at $s_0+a$. This is $A_{\chi_a}(s_0)$ for the mark
$\chi_a(v)=\1_{\{\zeta\le v,\,C(v+a)>0\}}$. By memorylessness,
\begin{equation*}
  \EE[\chi_a(v)]=u(v+a)-e^{-\alpha v}u(a),\qquad
  a_{\chi_a}=-d_N(a).
\end{equation*}
For the second identity use \eqref{eq:EN-general} and \eqref{eq:kappaN}. Thus
Lemma~\ref{lem:desc-moment} gives
\begin{equation*}
  e^{-r(s_0+a)}\EE[(R(a)+d_N(a)C(s_0))^2]\le B e^{-ra}.
\end{equation*}
This bounds the squared error of replacing the scaled vector by the sum of centred family
vectors, allowing dependence of the error on those families.

For finitely many offsets $s$ choose $A$ so that all ages $a=A+s$ are non-negative. Given
$\Fil_{s_0}$ the families are independent copies. Apply the multivariate central limit
theorem to the vector of $e^{-ra/2}(\mathbf X(a)-\EE\mathbf X(a))$ at these fixed ages. As
$e^{-rs_0}C(s_0)\to W$, the conditional characteristic functions of the sums scaled by
$e^{-rs_0/2}$ converge almost surely to those of a Gaussian law with covariance $W$ times
the one-family covariance. On extinction the sums eventually vanish. For a bounded
$\Fil_\infty$-measurable test $Y$ we may insert $\EE[Y\mid\Fil_{s_0}]$ before averaging
since this multiplier converges to $Y$ in $L^1$.

Let $A\to\infty$. The squared error just obtained tends to zero uniformly in $t\ge A$, and
the covariance at offsets $s,s+v$ tends to $\mathcal K(v)$ by \eqref{eq:window-kernel} and
boundedness of the means. This proves stable finite-dimensional convergence with a
stationary Gaussian factor independent of the history.

Tightness with continuous limits now follows from Lemma~\ref{lem:osc} and the second moment
bound at the left endpoint of each compact interval, first with normalisation $e^{-rt/2}$
and then by multiplication by $e^{-rs/2}$. The argument applies under every bounded
non-negative history weight. It proves stable path convergence and, since $W>0$ with
positive probability, gives a continuous version of the Gaussian process.
\end{proof}

At any fixed time the two Gaussian coordinates are independent since $\mathcal K_{12}(0)=0$.
Independence need not persist across times. Section~\ref{supp:sec:kernels} of the supplement
computes the remaining entries and shows that $\mathcal K_{21}(v)<0$ for $v>0$ when $p_0=0$
and $\VV[\nu]>0$.

For a deterministic observation time, normalisation by the observed population removes the
random scale. Put $Z_N=\mathcal Z(0)$ and $G=\mathcal G(0)$.

\begin{corollary}
\label{cor:coupled-fluctuation}
Under $\PP(\,\cdot\mid\SurvEvent)$,
\begin{equation}
  \label{eq:coupled-normalized-CLT}
  \left(e^{-rt}C(t),\frac{C(t)-e^{rt}W}{\sqrt{C(t)}},
  \frac{N(t)-\kappa_N C(t)}{\sqrt{C(t)}}\right)
  \xrightarrow{d} (W,-G,Z_N).
\end{equation}
In particular, $e^{-rt/2}(N(t)-\kappa_N e^{rt}W)$ converges stably to
$\sqrt W(Z_N-\kappa_N G)$.
\end{corollary}

\begin{proof}
Use \eqref{eq:retained-joint-CLT} at $s=0$ with the survival indicator in the history weight
and $e^{-rt}C(t)\to W>0$ on survival.
\end{proof}

\section{Population-size crossings and peak storage}
\label{sec:hitting-times}
Two discrepancies matter when allocating storage. A replacement can take the population
beyond the threshold, and the largest tree can occur before the crossing. For $n\ge2$ put
\begin{equation*}
  \tau_n=\inf\{t\ge0:C(t)\ge n\},\qquad
  V_n=C(\tau_n),\qquad P_n=\sup_{0\le t\le\tau_n}N(t),
\end{equation*}
using $V_n,P_n$ on finite crossings. With an offspring bound $J$ one has
$n\le V_n\le n+J-2$. For general offspring we need two estimates on the overshoot $V_n-n$.

The stopping rule uses the weight $\psi$ of \eqref{eq:characteristics}. For first-order
limits of the passage time and the total number of individuals born under such a rule, see
\citet[Remark~5.5 and Theorem~5.12]{HolmgrenJanson2017}. Here we count the individuals still
represented at the crossing and the largest number retained up to that time.

\begin{proposition}
\label{prop:hitting-time-active}
The mean overshoot given a finite crossing is bounded uniformly in $n$. Almost surely on
$\SurvEvent$ all crossings are finite, $\tau_n\to\infty$, $V_n-n=o(\sqrt n)$ and
\begin{equation}
  \label{eq:hitting-time-limits}
  ne^{-r\tau_n}\longrightarrow W,\qquad
  \frac{N(\tau_n)}n\longrightarrow\kappa_N,\qquad
  \frac{P_n}n\longrightarrow\kappa_N.
\end{equation}
Moreover,
\begin{equation}
  \label{eq:hitting-conditioned}
  1-q\le\PP(\tau_n<\infty)\le\frac{1-q}{1-q^n},\qquad
  \PP(\SurvEvent^{\,c}\mid\tau_n<\infty)\le q^n.
\end{equation}
The upper bound on the crossing probability is attained for binary offspring. Conditional on
$\tau_n<\infty$, both $N(\tau_n)/n$ and $P_n/n$ converge in probability to $\kappa_N$.
\end{proposition}

\begin{proof}
Index the replacements by independent offspring counts $\nu_i$, continuing the sequence
after absorption if necessary. The embedded population is the walk with steps $\nu_i-1$
started at one and killed at zero. On survival the strong law gives a crossing index
asymptotic to $n/(m_1-1)$. Since $\EE[\nu^2]<\infty$, Borel--Cantelli gives
$\nu_i/\sqrt i\to0$ almost surely. The overshoot is at most the last offspring count,
proving the claimed order.

The unrestricted walk has a uniformly bounded expected number of visits to any integer, by
the strong Markov property and transience. Summing over the possible last positions $n-i$
thus gives
\begin{equation*}
  \EE[(V_n-n)\1_{\{\tau_n<\infty\}}]
  \le B\sum_{i\ge1}\EE[(\nu-1-i)_+]<\infty .
\end{equation*}
The crossing probability is at least $1-q$. Non-explosion gives $\tau_n\to\infty$ on
survival. The first two limits follow by evaluating \eqref{eq:W-definition} and
\eqref{eq:AS-ratio} at $\tau_n$ and using $V_n/n\to1$. For each fixed $\delta>0$,
\begin{equation}
  \label{eq:early-peak}
  \limsup_{n\to\infty}\frac1n\sup_{0\le t\le\tau_n-\delta}N(t)
  \le\kappa_N e^{-r\delta}\quad\text{almost surely on }\SurvEvent .
\end{equation}
Indeed, for any $\varepsilon>0$, $N(t)\le(\kappa_N W+\varepsilon)e^{rt}$ after a finite
random time, and the earlier maximum is finite. Use the first limit and let
$\varepsilon\downarrow0$. The same bound with $\delta=0$, together with $P_n\ge N(\tau_n)$,
gives the third limit. Finally, given $\Fil_{\tau_n}$ on a hit, the extinction probability
is $q^{V_n}\le q^n$. Thus $1-q=\EE[\1_{\{\tau_n<\infty\}}(1-q^{V_n})]$, proving
\eqref{eq:hitting-conditioned}. The conditional convergence follows since among paths
crossing $n$ the proportion that later become extinct is at most $q^n$.
\end{proof}

The same survival integral occurs in a related observation model. For neutral mutations
arriving along lifetimes at rate $\omega$, \citet[Proposition~2]{Gunnarsson2025} obtain the
limiting number of mutations present per active individual,
$\omega\int_0^\infty e^{-ra}u(a)\,da$, at large times and at population-size crossings. In
\eqref{eq:kappaN} the factor $\alpha m_1$ comes from births of individuals. The fluctuations
depend on what is counted. For example, \citet[Theorem~4]{Ahmed2026} study the driver site
frequency spectrum at detection in a two-type model. Here each retained vertex contributes
once regardless of the size of its surviving family.

Comparing several recording thresholds on the same trajectory requires a joint limit across
levels. Multiplying the threshold by a constant translates the observation window by a fixed
time, giving stationarity on the logarithmic scale.

\begin{theorem}
\label{thm:functional}
Let $0<l<L<\infty$ and $j=\lfloor nx\rfloor$ for $l\le x\le L$. Under
$\PP(\,\cdot\mid\SurvEvent)$, stably in $D([l,L],\mathbb R^3)$,
\begin{equation}
  \label{eq:functional}
  \begin{pmatrix}
    (N(\tau_j)-\kappa_N j)/\sqrt j\\
    (P_j-\kappa_N j)/\sqrt j\\
    \sqrt j\,\{r\tau_j-\log(j/W)\}
  \end{pmatrix}
  \xrightarrow{\mathrm{st}}
  \begin{pmatrix}
    \mathcal Z(r^{-1}\log x)\\
    \mathcal Z(r^{-1}\log x)\\
    \mathcal G(r^{-1}\log x)
  \end{pmatrix}.
\end{equation}
The processes on the right are those of Theorem~\ref{thm:retained-node-fluctuation}.
\end{theorem}

\begin{proof}
Put $t_n=r^{-1}\log n$. By \eqref{eq:hitting-time-limits}, uniformly in $x$ on the given
interval,
\begin{equation*}
  \tau_j-t_n=\frac{\log x-\log W}{r}+o(1),\qquad
  \frac{e^{r\tau_j}}j=\frac1W+o(1)
  \quad\text{almost surely on }\SurvEvent .
\end{equation*}
Uniformity follows by taking the supremum of the errors over $j\ge\lfloor nl\rfloor$.
Restrict first to $A^{-1}\le W\le A$. All these times relative to $t_n$ then lie eventually
in a fixed compact interval. By stability, \eqref{eq:retained-joint-CLT} holds jointly with
$W$ and hence with the shifts and normalising factors above. Since its limiting paths are
continuous, evaluation at the shifts gives the limit of $\mathbf X(\tau_j)/\sqrt j$. The
factor $\sqrt W$ cancels and the common shift $-r^{-1}\log W$ does not change the
conditional law of the stationary Gaussian process given the history. Letting $A\to\infty$
removes the restriction.

The almost sure estimate $(V_j-j)/\sqrt j=o(1)$ holds uniformly over $j\ge\lfloor nl\rfloor$
on survival and gives the first coordinate in \eqref{eq:functional}. For the time coordinate
use
\begin{equation*}
  \frac{e^{r\tau_j}W}{j}=1+\frac{U(\tau_j)+V_j-j}{j}.
\end{equation*}
The supremum of $|U(\tau_j)|/\sqrt j$ is tight, so the unscaled logarithmic remainder is
$O_{\PP}(n^{-1})$. After scaling,
\begin{equation*}
  \sup_x\left|\sqrt j\{r\tau_j-\log(j/W)\}-U(\tau_j)/\sqrt j\right|
  \le\sup_x(V_j-j)/\sqrt j+O_{\PP}(n^{-1/2})=o_{\PP}(1).
\end{equation*}

By \eqref{eq:early-peak}, for each $\delta>0$ the maximum for every $j\ge\lfloor nl\rfloor$
is eventually attained in $[\tau_j-\delta,\tau_j]$. Before the first crossing
$C(t)<j\le V_j$, whence
\begin{equation*}
  N(t)-N(\tau_j)\le D(t)-D(\tau_j),\qquad t\le\tau_j.
\end{equation*}
On the localised time interval the processes $D(t_n+s)/\sqrt n$ are tight with continuous
limits by \eqref{eq:retained-joint-CLT}. Bounding the last difference by their modulus of
continuity, then letting $\delta\downarrow0$ and $A\to\infty$, gives
$\sup_{l\le x\le L}(P_j-N(\tau_j))/\sqrt j\to0$ in probability. This proves the joint
assertion.
\end{proof}

For the pair $(\phi,\psi)$ in \eqref{eq:characteristics}, the first coordinate below is the
stopped count in \citet[Problem~14.2]{HolmgrenJanson2017}, centred and scaled.

\begin{corollary}
\label{cor:crossing}
On survival,
\begin{equation}
  \label{eq:crossing}
  \left(\frac{N(\tau_n)-\kappa_N n}{\sqrt n},
  \frac{P_n-\kappa_N n}{\sqrt n},
  \sqrt n\,\{r\tau_n-\log(n/W)\}\right)
  \xrightarrow{\mathrm{st}} (Z_N,Z_N,G),
\end{equation}
where $Z_N$ and $G$ are independent centred normals of variances $\sigma_N^2$ and
$\Gamma-1$, independent of the original history. The first two coordinates also converge
conditional on $\tau_n<\infty$.
\end{corollary}

\begin{proof}
Take $x=1$ in Theorem~\ref{thm:functional} and use \eqref{eq:hitting-conditioned} to change
the conditioning for the two counts.
\end{proof}

For trajectories reaching $n$, the peak therefore has the same Gaussian approximation as the
terminal count. The storage allowance above $\kappa_N n$ for an upper quantile is on the
scale $\sigma_N\sqrt n$ when $\sigma_N>0$. Under $\EE[\nu^4]<\infty$,
Proposition~\ref{supp:prop:stopped-moments} also gives convergence of the first two moments
of the normalised counts. At the finer scale of individual vertices,
Proposition~\ref{supp:prop:local-peak} identifies the limiting law of
$(V_n-n,P_n-N(\tau_n))$ for $p_0>0$. This pair is independent of the Gaussian vector. The
excess has an atom at zero and unbounded support with an exponential tail bound.

\begin{remark}
\label{rem:time-sharp}
The second moment condition is necessary for the passage-time coordinate at this scale.
Suppose only that $1<m_1<\infty$ and $\EE[\nu^2]=\infty$. The population martingale still
has an almost sure limit. If $W=0$ almost surely the logarithmic centring is unavailable.
Otherwise the fixed point argument of Proposition~\ref{prop:W-law} gives $\PP(W=0)=q$. Since
$0<\EE W\le1$ by Fatou's lemma, conditioning \eqref{eq:W-smoothing} on $(\zeta,\nu)$ and
applying Jensen's inequality gives $\EE[W^2]=\infty$. For an independent copy $W'$ and the
characteristic function $\varphi$ of $W$, Fatou's lemma gives, for $t\ne0$,
\begin{equation*}
  n\{1-|\varphi(t/\sqrt n)|^2\}
  =\EE\left[n\{1-\cos(t(W-W')/\sqrt n)\}\right]\longrightarrow\infty .
\end{equation*}
On a hit, the conditional characteristic function of $\sqrt n(e^{r\tau_n}W/n-1)$ given
$\Fil_{\tau_n}$ has modulus $|\varphi(t/\sqrt n)|^{V_n}\le|\varphi(t/\sqrt n)|^n\to0$. Hence
these variables are not tight given a hit, or on survival by \eqref{eq:hitting-conditioned},
whose proof uses only the branching property. Tightness of the logarithmic error in
\eqref{eq:crossing} would imply tightness of these variables by exponentiation.
\end{remark}

\subsection{Recording up to a prescribed observation time}
A simulation with sampling date $T_n$ records only up to the earlier of $T_n$ and $\tau_n$.
In particular the storage budget for a run continued to level $n$ may overstate what is
needed if sampling often comes first.

\begin{corollary}
\label{cor:calendar}
For deterministic observation times $T_n$, suppose $e^{rT_n}/n\to w\in(0,\infty]$. Set
\begin{equation*}
  M_n^*=\sup_{0\le t\le T_n\wedge\tau_n}N(t),
  \qquad m_n^*=\min\{n,e^{rT_n}W\}.
\end{equation*}
On survival,
\begin{equation}
  \label{eq:calendar}
  \frac{M_n^*}{n}\longrightarrow\kappa_N\min\{1,wW\}
  \quad\text{almost surely},\qquad
  \frac{M_n^*-\kappa_Nm_n^*}{\sqrt{m_n^*}}
  \xrightarrow{\mathrm{st}} Z_N-\kappa_N\1_{\{wW<1\}}G.
\end{equation}
For $w=\infty$ take $wW=\infty$ on survival.
\end{corollary}

\begin{proof}
The smoothing identity \eqref{eq:W-smoothing} and independence of the continuous founder
lifetime imply that $W$ has no positive atoms. Hence \eqref{eq:hitting-time-limits} gives
$\1_{\{\tau_n\le T_n\}}\to\1_{\{wW>1\}}$ almost surely on survival, and the choice of branch
in $m_n^*$ eventually agrees with the stopping rule. On $\{wW>1\}$ apply
Proposition~\ref{prop:hitting-time-active} and Corollary~\ref{cor:crossing}. Otherwise
$w<\infty$ and $T_n$ is the relevant endpoint. As in \eqref{eq:early-peak}, the maximum up
to $T_n$ lies eventually in $[T_n-\delta,T_n]$ for any fixed $\delta>0$, giving the first
limit. Put $B_N(t)=D(t)-\kappa_N U(t)=N(t)-\kappa_N e^{rt}W$. For $t\le T_n$,
\begin{equation*}
  N(t)-N(T_n)\le B_N(t)-B_N(T_n).
\end{equation*}
The time-window limit \eqref{eq:retained-joint-CLT} thus allows replacement of this maximum
by $N(T_n)$ with error $o_{\PP}(\sqrt n)$ on survival. Apply the stable limit following
\eqref{eq:coupled-normalized-CLT} and use $m_n^*/n\to\min\{1,wW\}>0$. The two stable limits
can be combined by including each limiting event in the history weight.
\end{proof}

At a crossing the population is fixed up to a negligible overshoot. On paths sampled earlier
its fluctuation contributes the term $-\kappa_N G$. Consequently, even after centring with
the random amplitude $W$, the marginal limit can be a mixture of two normal laws.

\section{Sampling from descendant families}
\label{sec:families}

On $\{\tau_n<\infty\}$, conditional on $\Fil_{\tau_n}$, the strong Markov property gives
$k=V_n$ independent families, each started by a single individual. For fixed $k$ and
duration $s$, let $D_i(s)$ be the size of family $i$ and $S_k(s)=\sum_{i=1}^k D_i(s)$. Write
$\PP_k$ for the joint law of these families and the sampling, and $\EE_k$ for the
corresponding expectation.
\begin{definition}
\label{def:late-coalescence-event}
For integers $k\ge K\ge2$ and $s\ge0$, draw an ordered uniform sample of $K$ distinct
individuals if $S_k(s)\ge K$. A collision, denoted by $E_{k,s,K}$, occurs if two sampled
individuals belong to the same family. We set the collision indicator to zero on
infeasibility. Write
\begin{equation*}
  v_{k,K}(s)=\PP_k(S_k(s)\ge K),\qquad
  R_{k,K}(s)=\PP_k(E_{k,s,K}\mid S_k(s)\ge K).
\end{equation*}
\end{definition}

Write $v_s=v_{k,K}(s)$ and $U_s=v_s(1-R_{k,K}(s))$. Thus $U_s$ is the probability that a
sample is feasible and all its families are distinct. To control the error on runs that
yield a sample we must minimise $U_s/v_s$ over the remaining duration. Minimising $U_s$
alone can give a different answer.

\subsection{Distinct families and pairs of relatives}

For one generation of a Galton--Watson tree, \citet[equation~(7)]{Maki1989} use
exchangeability to average over the selected families. Treating the interval of length $s$
as one generation gives the distinct-ancestor integral of
\citet[Proposition~1]{GrosjeanHuillet2018}. We derive it for $U_s$ using the beta integral
for a reciprocal falling factorial, as in \citet[Lemma~4.6]{Johnston2019}. See also
\citet{harris_coalescent_2020,johnston_coalescent_2021} for uniform sampling.
\begin{proposition}
\label{prop:exact-collision}
For family sizes $d_i$ with $S=\sum_i d_i\ge K$, let $e_K$ denote the elementary symmetric
polynomial of degree $K$. Then
\begin{equation}
  \label{eq:conditional-exact-collision}
  \PP_k(E_{k,s,K}^{\,c}\mid D_i(s)=d_i,\ 1\le i\le k)
  =\frac{K!e_K(d_1,\ldots,d_k)}{(S)_K}.
\end{equation}
For independent families with a common generating function $g_s$, we have
\begin{equation}
  \label{eq:pgf-exact-collision}
  U_s=\frac{(k)_K}{(K-1)!}
  \int_0^1(1-z)^{K-1}(g_s')^{\,K}(z)\,g_s^{\,k-K}(z)\,dz .
\end{equation}
Here the powers of $g_s$ and its derivative are pointwise.
\end{proposition}

\begin{proof}
There are $(S)_K$ ordered samples. Summing products of family sizes over ordered choices of
distinct families counts exactly $K!e_K$ of them. To average, fix one such choice. A
positive product implies feasibility, so we may use
\begin{equation*}
  \frac{1}{(S)_K}=\frac{1}{(K-1)!}\int_0^1 z^{S-K}(1-z)^{K-1}\,dz
\end{equation*}
on that event. By independence each selected family contributes $g_s'(z)$ and each
unselected one $g_s(z)$. Tonelli's theorem gives the result.
\end{proof}

On a simulated genealogy, multiplying the factors of $\prod_i(1+d_i z)$ and retaining terms
through degree $K$ gives $e_K$ as the coefficient of $z^K$ in $O(kK)$ operations. Averaging
\eqref{eq:conditional-exact-collision} over feasible runs avoids repeated sampling from each
genealogy. Alternatively, \eqref{eq:pgf-exact-collision} gives the numerator of
$1-R_{k,K}(s)$ and the denominator is $v_s=1-\sum_{j=0}^{K-1}[z^j]g_s^{\,k}(z)$, where
$[z^j]$ extracts the coefficient of $z^j$.

To locate the branch points lost by stopping, let $\mathcal B_s(I)$ count ordered pairs of
terminal individuals in the same family whose lines split at a replacement time in
$I\subset(0,s)$. For pair coalescence in critical and near-critical populations see
\citet{Durrett1978,OConnell1995}. In continuous time, \citet[Theorem~2.1]{Le2014} gives a
joint transform of population size and pair coalescence time. Here we count each pair at its
separating replacement.
\begin{lemma}
\label{lem:tail}
For $0<\varepsilon<1$ and $s\ge0$,
\begin{align}
  \PP_k\bigl(S_k(s)<(1-\varepsilon)ke^{rs}\bigr)
  &\le \exp\{-k\varepsilon^2/(2\Gamma)\},\label{eq:lower-tail}\\
  \EE_k[\mathcal B_s(dt)]&=k\Gamma e^{2rs}r e^{-rt}\,dt,\quad 0<t<s .
  \label{eq:dated-pairs}
\end{align}
\end{lemma}

\begin{proof}
By \eqref{eq:population-moments}, $Z=e^{-rs}C(s)$ has mean one and second moment at most
$\Gamma$. Hence $\EE e^{-\theta Z}\le \exp(-\theta+\theta^2\Gamma/2)$ for $\theta\ge0$, by
the quadratic upper bound for $e^{-x}$ on $x\ge0$. Use independence and the exponential
Markov inequality with $\theta=\varepsilon/\Gamma$. For the second identity, replacements
occur at mean rate $\alpha ke^{rt}$ at time $t$. Choose two distinct children in order, and
use the independent descendant means at age $s-t$. Each pair is counted once, giving the
density $\alpha ke^{rt}f''(1)e^{2r(s-t)}$.
\end{proof}

A sample has $\binom K2$ pairs. The next estimate explains why a threshold of order $K^2$ is
relevant even when the fraction sampled at the crossing is small.
\begin{proposition}
\label{prop:threshold}
On feasibility, writing $D_i=D_i(s)$ and $S=S_k(s)$, we have
\begin{equation*}
  \PP_k(E_{k,s,K}\mid D_1,\ldots,D_k)
  \le \min\left\{1,\binom K2\frac{\sum_i(D_i)_2}{(S)_2}\right\}.
\end{equation*}
For fixed $s$, as $k\to\infty$, with the ratio taken as zero if $S<2$,
\begin{equation*}
  k\frac{\sum_i(D_i)_2}{(S)_2}\longrightarrow
  \Gamma(1-e^{-rs})\qquad\text{in }L^1 .
\end{equation*}
The same $L^1$ limit holds given a finite crossing as $n\to\infty$, with $V_n$ families and
prefactor $n$.
\end{proposition}

\begin{proof}
For each sample pair the probability of a shared family is $\sum_i(D_i)_2/(S)_2$. Sum over
pairs to obtain the bound. By the law of large numbers and \eqref{eq:population-moments},
the scaled ratio converges almost surely to the stated limit. On $S\ge ke^{rs}/2$ it is
bounded for large $k$ by $8e^{-2rs}k^{-1}\sum_i(D_i)_2$. These empirical means are uniformly
integrable by their $L^1$ convergence. On the complement the scaled ratio is at most $k$, so
\eqref{eq:lower-tail} completes the proof. At a crossing, condition first on
$\Fil_{\tau_n}$. The $L^1$ error for $V_n$ families is at most the supremum of the errors
over $k\ge n$. Replacing the prefactor $V_n$ by $n$ preserves convergence since
$0\le 1-n/V_n\le(V_n-n)/n$ has conditional mean $O(n^{-1})$ by
Proposition~\ref{prop:hitting-time-active}.
\end{proof}

\begin{remark}
\label{rem:families}
The pair bound proves the distinct-parent limit of \citet[Theorem~1]{Maki1989} directly.
Section~\ref{supp:sec:three-children} of the supplement gives the argument in the multitype
setting of \citet{Contador2025}. The lower bound in \citet[equation~(9)]{Maki1989} need not
hold. Replacing all family sizes by the upper endpoint of their support removes variation
between families. For three parents with independent family sizes taking values $1,2,3$ with
probabilities $(2,1,7)/10$, the probability of distinct parents in a sample of three
satisfies
\begin{equation*}
  3\int_0^1(1-z)^2\left(\frac{2+2z+21z^2}{10}\right)^3 dz
  =\frac{123}{400}<\frac9{28}=\frac{3^3}{\binom93}.
\end{equation*}
The right-hand side is the probability for three families of size three. For a sample of
three the inequality has the same direction for any number of parents $k\ge3$
(Section~\ref{supp:sec:three-children}).
\end{remark}

\subsection{The largest risk over the remaining duration}

At the design stage, both the overshoot and the time remaining at the crossing are unknown.
To cover all possible values, define
\begin{equation*}
  \mathcal R_{n,K}=\sup_{k\ge n}\sup_{s\ge0}R_{k,K}(s),\qquad n\ge K.
\end{equation*}
The key step is to separate the sampling parameters $k,K$ from the evolution of one family
in \eqref{eq:pgf-exact-collision}. Put $a=1-q$, $b=\Gamma/2$ and
\begin{equation}
  \label{eq:H-risk}
  H(x)=\frac{1-x-f(1-x)}{(m_1-1)x}
  =\frac{\int_0^1 f'(1-tx)\,dt-1}{m_1-1},\quad 0<x\le1,
\end{equation}
with $H(0)=1$. This decreasing convex function vanishes at $a$ and has $H'(0)=-b$. In
particular $1-bx\le H(x)\le 1-x/a$ on $[0,a]$ and $ab\ge1$. For
$X\sim\operatorname{Beta}(K,k-K+1)$ write
\begin{equation*}
  A_{k,K}=\EE[H_+^{\,K-1}(X)],\qquad H_+(x)=\max\{H(x),0\}.
\end{equation*}

A single beta integral bounds $\mathcal R_{n,K}$ from both sides with a gap of at most
$q^n$. We write $\infty$ for the limit as $s\to\infty$.
\begin{theorem}
\label{thm:beta}
For every $k\ge K\ge2$, $U_s$ decreases to $U_\infty=A_{k,K}$ as $s\to\infty$. For $n\ge K$,
\begin{equation}
  \label{eq:risk-bracket}
  1-\frac{A_{n,K}}{1-q^n}=R_{n,K}(\infty)
  \le \sup_{s\ge0} R_{n,K}(s)\le\mathcal R_{n,K}\le1-A_{n,K}.
\end{equation}
In particular,
\begin{equation}
  \label{eq:uniform-bound}
  \mathcal R_{n,K}\le
  1-\left(1-\frac{bK}{n+1}\right)_+^{K-1}
  \le\min\left\{1,\frac{bK(K-1)}{n+1}\right\}.
\end{equation}
\end{theorem}

\begin{proof}
For $\phi_s(d)=1-g_s(1-d)$ define
\begin{equation*}
  d_s(x)=\phi_s^{-1}(x),\qquad h_s(x)=\frac{d_s(x)\phi_s'(d_s(x))}{x},
  \qquad 0<x<u(s).
\end{equation*}
Extend $h_s$ by zero. Concavity of $\phi_s$ gives $0\le h_s\le1$. In
\eqref{eq:pgf-exact-collision} put $x=1-g_s(z)$. One derivative gives the Jacobian. Pair
each remaining derivative with $1-z$ to obtain $x h_s(x)$. The resulting beta density gives
\begin{equation}
  \label{eq:beta-flow}
  U_s=\EE[h_s^{\,K-1}(X)].
\end{equation}
The chain rule for $\phi_{s+v}=\phi_s\circ\phi_v$ gives
\begin{equation*}
  h_{s+v}(x)=h_s(x)h_v(d_s(x))\le h_s(x),\qquad 0<x<u(s+v).
\end{equation*}
The inequality holds everywhere by the zero extension. To identify the limit, use the
branching equation $\partial_s\phi_s(d)=F(\phi_s(d))$ for $F(x)=rxH(x)$. Differentiating
$\phi_s(\phi_v(d))=\phi_{s+v}(d)$ at $v=0$ gives $\phi_s'(d)F(d)=F(\phi_s(d))$.
Consequently, for $0<x<a$,
\begin{equation}
  \label{eq:inverse-flow}
  \partial_s d_s(x)=-F(d_s(x)),\qquad
  xe^{-rs}\le d_s(x)\le x,\qquad
  h_s(x)=\frac{H(x)}{H(d_s(x))}.
\end{equation}
Since $d_0(x)=x$ and $0<F(v)\le rv$ for $0<v<a$, we have $d_s(x)\downarrow0$ and
$h_s(x)\downarrow H(x)$. For $x>a$, $h_s(x)$ eventually vanishes since $u(s)\downarrow a$.
Bounded convergence proves the assertion about $U_s$.

On survival of at least one family the total population tends to infinity, so $v_s\to1-q^k$.
For finite $s$, $U_s/v_s\ge U_s$. Also $X$ has the law of the $K$th order statistic of $k$
independent uniforms on $(0,1)$, which decreases upon adding uniforms. Hence $A_{k,K}$ is
non-decreasing in $k$, proving \eqref{eq:risk-bracket}. Its width is at most $q^n$ since
$A_{n,K}\le1-q^n$. Apply Jensen's inequality to $(1-bX)_+^{K-1}\le H_+^{\,K-1}(X)$, using
$\EE X=K/(k+1)$, and then Bernoulli's inequality.
\end{proof}

For many choices of $n$ one can decide whether the risk meets a prescribed tolerance using
\eqref{eq:risk-bracket}. The sufficient bound \eqref{eq:uniform-bound} requires only the
first two offspring moments.

At a fixed extinction probability, every binary law has $H(x)=1-x/a$. By convexity, any law
with $\PP(\nu\ge3)>0$ gives a strictly smaller $H(x)$ on $(0,a)$ and hence a smaller
$A_{n,K}$. By Theorem~\ref{thm:binary-sharp-collision} below, the lower bound in
\eqref{eq:risk-bracket} is exact in the binary case for all $K$. Thus binary reproduction
minimises the worst conditional risk at fixed $q$.

\subsection{When is the limit for long durations exact?}

Although $U_s\ge U_\infty$, sampling can be more likely to succeed at finite $s$ than in the
limit. The next theorem shows when the long-duration risk alone determines the threshold.
\begin{theorem}
\label{thm:optimization}
There exists $K_0(f)$ such that for all $n\ge K\ge K_0(f)$,
\begin{equation}
  \label{eq:optimization}
  \mathcal R_{n,K}=\sup_{s\ge0}R_{n,K}(s)
  =R_{n,K}(\infty)=1-\frac{A_{n,K}}{1-q^n}.
\end{equation}
For $q=0$ one may take $K_0=2$.
\end{theorem}

\begin{proof}
For $q=0$ use \eqref{eq:risk-bracket}. For $0<q<1$ fix $k\ge n$ and put
\begin{equation*}
  \lambda_q=\alpha(1-f'(q))>0,\quad \rho_0=r/\lambda_q,\quad
  B=2+\alpha q f''(q)/\lambda_q,\quad y=e^{-\lambda_q s}.
\end{equation*}
We first show $U_s/A_{k,K}\ge v_s/(1-q^k)$. We compare the two sides according to the
expected population $ky$ at time $s$ given eventual extinction.

Suppose first that $ky\le1$. Write $S=S_k(s)$ and use a hat for conditioning on eventual
extinction of every family. The branching property gives
$\widehat{\PP}_k(S=j)=q^{j-k}\PP_k(S=j)$. Under this law the families are independent with
offspring generating function $f(qz)/q$ and unchanged lifetime law. The one-family second
factorial moment solves $M_2'=-\lambda_q M_2+\alpha q f''(q)y^2$, $M_2(0)=0$. Hence
\begin{equation*}
  \widehat{\EE}_k S=ky,\qquad
  \frac{\widehat{\EE}_k S^2}{\widehat{\EE}_k S}
  =1+(k-1)y+(B-2)(1-y)\le B .
\end{equation*}
For every integer $j\ge0$, Bernoulli's inequality gives
\begin{equation*}
  q^{-j}\1_{\{j<K\}}\ge 1+\frac aq j-
  \left(\frac{1}{K^2}+\frac{a}{qK}\right)j^2,
\end{equation*}
since the right-hand side is non-positive for $j\ge K$. Taking expectations under the
extinction law gives
\begin{equation*}
  \frac{\PP_k(S<K)}{q^k}
  \ge 1+\widehat{\EE}_k S
  \left\{\frac aq\left(1-\frac BK\right)-\frac B{K^2}\right\}.
\end{equation*}
For large $K$ the expression in braces is positive, so $v_s\le1-q^k$. Now use
$U_s\ge A_{k,K}$.

For $ky>1$ it suffices to show that $U_s/A_{k,K}-1$ dominates $q^k/(1-q^k)$, since
$v_s\le1$. Weight the beta law by $H_+^{\,K-1}(X)/A_{k,K}$ and denote expectation by
$\EE_*$. Integration of the derivative of $x^K(1-x)^{k-K+1}H^K(x)$ over $(0,a)$ gives
\begin{equation*}
  0=\EE_*[(K-(k+1)X)H(X)+KX(1-X)H'(X)].
\end{equation*}
Since $1-bx\le H(x)\le1$ and $H'(x)\ge-b$, the integrand is at least $K-(k+1+2bK)X$. Thus
$\EE_* X\ge K/(k+1+2bK)$. By \eqref{eq:inverse-flow}, $H(d_s(x))\le1-xe^{-rs}/a$ on $(0,a)$.
Dropping the contribution from $x>a$ in \eqref{eq:beta-flow} now gives
\begin{equation*}
  \frac{U_s}{A_{k,K}}-1
  \ge \frac{(K-1)e^{-rs}}a\EE_* X
  \ge\frac{K(K-1)k^{-\rho_0}}{a(k+1+2bK)}
  \ge \frac{q^k}{1-q^k}.
\end{equation*}
Indeed $e^{-rs}=y^{\rho_0}$, and the final inequality holds uniformly for $k\ge K$ large
since $k+1+2bK\le (2+2b)k$ and $k^{1+\rho_0}q^k\to0$.

It remains to show that $A_{k,K}/(1-q^k)$ is non-decreasing in $k$. In the order statistic
representation let $J_a$ count the uniforms below $a$. Given $J_a=j\ge K$, $X$ has the law
of $a$ times the $K$th order statistic of $j$ uniforms. Thus $\EE[H_+^{\,K-1}(X)\mid J_a=j]$
is non-decreasing in $j$, with value zero for $j<K$. Its mean given $J_a>0$ is
$A_{k,K}/(1-q^k)$. The binomial law conditional on a positive count increases stochastically
with $k$, since the ratio of the masses at $j$ for $k+1$ and $k$ trials is proportional to
$(k+1)/(k+1-j)$ with additional mass at $k+1$. At a fixed number of trials, the same
ordering holds as the success probability increases, by the binomial likelihood ratio. We
shall also use this fact in Section~\ref{sec:application}. This completes the proof of
\eqref{eq:optimization}.
\end{proof}

For small $K$ the feasibility correction can change which duration gives the largest risk.
Suppose $p_0>0$ and $\PP(\nu\ge3)>0$. Put $w_s=q-g_s(0)$.
Section~\ref{supp:sec:sign-duration} of the supplement shows that
$w_s\sim c_0e^{-\lambda_q s}$ for some $c_0>0$ and that, for fixed $k,K$,
\begin{equation}
  \label{eq:numerator-decay}
  U_s=A_{k,K}+o(w_s).
\end{equation}
Take $p_0=36/61$, $p_3=25/61$ and $k=K=2$. Then $q=4/5$, $\lambda_q=13\alpha/61$ and
integration of $2xH(x)$ on $[0,a]$ gives $A_{2,2}=9/700$. By the flow identity
$g_s'(0)=-w_s'/(\alpha p_0)$, so
\begin{equation*}
  v_s=1-g_s^{\,2}(0)-2g_s(0)g_s'(0)
  =1-q^2+2q\{1-\lambda_q/(\alpha p_0)\}w_s+O(w_s^2).
\end{equation*}
The linear coefficient is positive. By \eqref{eq:numerator-decay},
$R_{2,2}(s)>R_{2,2}(\infty)=27/28$ for all sufficiently large finite $s$.
Proposition~\ref{supp:prop:finite-opt} in the supplement gives a finite-sample test
sufficient for \eqref{eq:optimization}. Proposition~\ref{supp:prop:sign} determines the sign
of the leading correction when nonzero and shows why $K_0$ must depend on the law.

\section{Threshold selection and storage requirements}
\label{sec:design}

Fix a tolerance $0<\delta<1$ for the conditional probability of a collision. We aim to
determine
\begin{equation}
  \label{eq:design-definition}
  n_*=n_*(K,\delta)=\min\{n\ge K:\mathcal R_{n,K}\le\delta\}.
\end{equation}
By \eqref{eq:uniform-bound} a sufficient integer is
\begin{equation*}
  \max\left\{K,\left\lceil
  \frac{bK}{1-(1-\delta)^{1/(K-1)}}-1
  \right\rceil\right\}.
\end{equation*}
A common upper bound on $b$ gives a single safe threshold over a parameter set. Restricting
the design to reachable overshoots or to a specified observation time may reduce the minimum
in \eqref{eq:design-definition}.

For a fixed sample size $K$, write $b_s=b(1-e^{-rs})$. The proof of
Theorem~\ref{thm:expansion} below gives $h_s(x)=1-b_sx+o(x)$ uniformly in $s$ as
$x\downarrow0$. Thus \eqref{eq:beta-flow} and \eqref{eq:lower-tail} give
\begin{equation}
  \label{eq:collision-first-order}
  R_{k,K}(s)=\binom K2\frac{\Gamma(1-e^{-rs})}{k}+o_{f,K}(k^{-1}).
\end{equation}
The error is uniform in $s$ and is $O_{f,K}(k^{-2})$ if $\EE[\nu^3]<\infty$, since then the
remainder in $h_s$ is $O(x^2)$ and the beta moments satisfy $\EE X=K/(k+1)$ and
$\EE X^2=O_K(k^{-2})$. At a finite crossing the same expansion holds with $n$ in place of
$k$ for any prescribed duration, conditional on feasibility. Indeed
$0\le 1/n-1/V_n\le (V_n-n)/n^2$, the mean overshoot is bounded by
Proposition~\ref{prop:hitting-time-active}, and infeasibility is exponentially unlikely. For
a history-dependent duration, condition first on the crossing history. In particular
$n\mathcal R_{n,K}\to\Gamma\binom K2$ for fixed $K$.

When $K$ grows at fixed tolerance, the relevant scale is $K^2/k\to\theta\in(0,\infty)$. At
each fixed $s>0$ the leading term follows from the urn limit of
\citet[Theorem~6.1(2)]{SchulteGeers2014}. Indeed the finite second moment gives
$\max_{i\le k}D_i^{\,2}(s)=o(k)$ almost surely, while $\sum_i(D_i(s))_2/k$ tends to a
positive constant. Hence the largest family contributes a vanishing fraction of the related
pairs. Conditioning on the family sizes and using Proposition~\ref{prop:threshold} gives a
limiting probability $\exp\{-\theta b_s\}$ of distinct families. For the number of matching
pairs, \citet{HeOttolini2023} give a Poisson approximation with error of order $K/k$ under
balance conditions on the multiplicities. One condition requires the average multiplicity to
be at least a fixed positive fraction of the largest. This fails almost surely as $k$ grows
because the family sizes have finite mean and unbounded support even for binary offspring.
Moreover, a bound of order $K/k$ on the risk error leaves the order-$K$ correction to the
threshold undetermined.

The birthday problem with unequal probabilities suggests the form of the correction. Given
feasible family sizes, divide the probability of distinct family labels in $K$ independent
draws with probabilities $d_i/S$ by the probability of distinct individual labels with
probabilities $1/S$. For label probabilities $w_i$ and $\rho_j=\sum_i w_i^j$, the second
term in the formal logarithmic approximation of \citet[Section~5, following (5.9)]{Mase1992}
is $(K)_3(\rho_3/3-\rho_2^2/2)$. When $\EE[\nu^3]<\infty$, put $c=f'''(1)/\{6(m_1-1)\}$ and
$c_s=c(1-e^{-2rs})$. Differentiation of \eqref{eq:population-pgf} gives
\begin{equation*}
  e^{-3rs}\EE[(C(s))_3]=6b_s^2+3c_s.
\end{equation*}
For family labels, $k\rho_2$ and $k^2\rho_3$ converge at fixed $s$ to $2b_s+e^{-rs}$ and
$6b_s^2+3c_s+6b_se^{-rs}+e^{-2rs}$. For individual labels the limits are $e^{-rs}$ and
$e^{-2rs}$. Subtracting the two formal expansions predicts the coefficient $c_s$. To choose
a threshold before observing the crossing, we need a remainder estimate after averaging over
families and conditioning on feasibility, uniform even for durations that vary with $K$.

\begin{theorem}
\label{thm:expansion}
Fix the offspring law and let $K\to\infty$ with $k\ge d_1 K^2$ for some $d_1>0$. Uniformly
for $0\le s\le\infty$,
\begin{equation}
  \label{eq:log-survival}
  \log(1-R_{k,K}(s))+b_s\frac{K(K-1)}k
  =\begin{cases}
    o(1), & \EE[\nu^2]<\infty,\\
    c_s K^3/k^2+o(K^{-1}), & \EE[\nu^3]<\infty,\\
    c_s K^3/k^2+O(K^{-2}), & \EE[\nu^4]<\infty .
  \end{cases}
\end{equation}
For $\log A_{k,K}$ and $\log(1-\mathcal R_{k,K})$ the same estimates hold with $b,c$ in
place of $b_s,c_s$ whenever defined.
\end{theorem}

\begin{proof}
For small $x>0$ and finite $s$ write $y=e^{-rs}$ and $w=d_s(x)/y$. By
\eqref{eq:inverse-flow},
\begin{equation*}
  \partial_s w=rw(1-H(d_s(x)))\le rbyw^2,\qquad
  x\le w\le\frac{x}{1-bx(1-y)}.
\end{equation*}
For the upper bound integrate the inequality for $1/w$. Thus $w=x+O(x^2)$. The function $H$
is continuously differentiable at zero by the finite second moment. Dividing $H(x)$ by
$H(d_s(x))$ gives $h_s(x)=1-b_sx+o(x)$ uniformly in $s$. With a third moment,
$H(x)=1-bx+cx^2+o(x^2)$ and $\partial_s w=rbyx^2+O(ryx^3)$. Integration and division give
\begin{equation*}
  d_s(x)=y\{x+b(1-y)x^2+O(x^3)\},\qquad
  h_s(x)=1-b_sx+c_sx^2+o(x^2).
\end{equation*}
A fourth moment makes the last remainder $O(x^3)$. All estimates include $s=\infty$ with
$h_\infty=H_+$. This follows also by taking limits at each small $x$.

Write $M=K-1$, $t=b_sM$ and $F_j(u)=\EE[X^j e^{-uX}]$. For fixed $j$, the beta moments
$\EE X^j=\prod_{i=0}^{j-1}(K+i)/(k+1+i)$ are $O(K^{-j})$. Thus
$\EE[X^j\epsilon(X)]=o(K^{-j})$ for bounded $\epsilon$ tending to zero at zero, by splitting
at a fixed small value and using the next moment above it. Since both $h_s(x)$ and
$e^{-b_sx}$ lie in $[0,1]$, we have
\begin{equation*}
  |U_s-F_0(t)|\le M\EE|h_s(X)-e^{-b_s X}|=o(1).
\end{equation*}
With a third moment, $h_s(x)-e^{-b_sx}=e^{-b_sx}(c_s-b_s^2/2)x^2+o(x^2)$. Taylor's formula
for the $M$th power gives
\begin{equation*}
  U_s=F_0(t)+(c_s-b_s^2/2)M F_2(t)+o(K^{-1}).
\end{equation*}
The quadratic error is $O(M^2\EE X^4)$. A fourth moment bounds the error in the linear term
by $O(M\EE X^3)$ as well, giving a total error $O(K^{-2})$. Integrating the derivative of
$x^{K+j}(1-x)^{k-K+1}e^{-ux}$ over $(0,1)$ yields
\begin{equation}
  \label{eq:beta-central}
  (k+1+j+u)F_{j+1}(u)=(K+j)F_j(u)+uF_{j+2}(u).
\end{equation}
For $0\le u\le bM$, $F_j(u)=O(K^{-j})$ for fixed $j$, and $F_0(u)\ge e^{-u\EE X}$ is bounded
away from zero. Iteration at $j=0,1$ gives $F_2/F_0=(K/k)^2+O(K^{-3})$. Using
\eqref{eq:beta-central} again at $j=0$ and integrating $-F_1/F_0$ gives
\begin{equation*}
  \log F_0(t)=-K\log\left(1+\frac{t}{k+1}\right)+O(K^{-2})
  =-\frac{Kt}{k}+\frac{Kt^2}{2k^2}+O(K^{-2}).
\end{equation*}
This proves the leading term for $\log U_s$. With a third moment the contribution from $F_2$
to this logarithm is $(c_s-b_s^2/2)MK^2/k^2+o(K^{-1})$, with error $O(K^{-2})$ under a
fourth moment. The two $b_s^2$ terms cancel to within $O(K^{-2})$. Uniformly in $s$, $1-v_s$
is exponentially small by \eqref{eq:lower-tail}, so the same expansion holds for
$\log(U_s/v_s)$. At infinity use $U_\infty=A_{k,K}$ and then \eqref{eq:risk-bracket}.
\end{proof}

The collision tolerance $\delta$ determines the threshold $n_*$. For storage, choose a
target upper bound $\eta$ on the probability of exceeding capacity. For $0<\eta<1$, write
$Q_{1-\eta}(K)$ for the lower $(1-\eta)$-quantile of $P_{n_*}$ given $\tau_{n_*}<\infty$ and
$z_{1-\eta}$ for the standard normal quantile.
\begin{corollary}
\label{cor:design}
For a fixed law and fixed $\delta,\eta$, put $d=b/[-\log(1-\delta)]$. Then $n_*/K^2\to d$.
If $\EE[\nu^3]<\infty$, write $a_\delta=d+c/b$. Then
\begin{equation}
  \label{eq:nstar}
  n_*=dK^2-a_\delta K+o(K).
\end{equation}
The remainder is $O(1)$ if $\EE[\nu^4]<\infty$. Under the third moment assumption,
conditionally on a finite crossing, as $K\to\infty$,
\begin{equation*}
  \frac{P_{n_*}-\kappa_NdK^2}{K}
  \xrightarrow{d}
  \mathcal N\bigl(-\kappa_N a_\delta,d\sigma_N^2\bigr),
\end{equation*}
and
\begin{equation}
  \label{eq:quant}
  Q_{1-\eta}(K)
  =\kappa_NdK^2+
  \{\sigma_N\sqrt d\,z_{1-\eta}-\kappa_N a_\delta\}K+o(K).
\end{equation}
The same conclusions hold for $N(\tau_{n_*})$ or under survival.
\end{corollary}

\begin{proof}
Apply Theorem~\ref{thm:expansion} at multiples of $K^2$ on either side of $dK^2$.
Monotonicity of $\mathcal R_{n,K}$ gives $n_*/K^2\to d$. With a third moment put
$F_K(x)=-bK(K-1)/x+cK^3/x^2$. The risk at $n_*-1$ exceeds $\delta$ and that at $n_*$ is at
most $\delta$. Since $F_K$ changes by $O(K^{-2})$ between these integers, the expansion
implies
\begin{equation*}
  F_K(n_*)=\log(1-\delta)+o(K^{-1}),
\end{equation*}
with error $O(K^{-2})$ under a fourth moment. Substitution of $dK^2-(d+c/b)K$ for $n_*$
gives the same identity with error $O(K^{-2})$. Between these two arguments
$F_K'(x)\sim b/(d^2K^2)$, proving \eqref{eq:nstar}. Apply Corollary~\ref{cor:crossing} at
the deterministic levels $n_*$. Quantile convergence follows from strict increase of the
normal distribution function, or from convergence in probability to a constant if
$\sigma_N^2=0$.
\end{proof}

The two terms multiplying $K$ in \eqref{eq:quant} have different origins. One allows for
random variation in peak storage. The other accounts for the change in the stopping level
when the risk is calibrated to second order. Using $dK^2$ alone drops a term of the same
order as the random fluctuations whenever $\sigma_N>0$. The next proposition shows exactly
which offspring moments justify the correction.

\begin{proposition}
\label{prop:sharp-moments}
With $d$ as in Corollary~\ref{cor:design}, the following limits hold.
\begin{align*}
  \EE[\nu^3]=\infty &\quad\Longrightarrow\quad (n_*-dK^2)/K\longrightarrow-\infty,\\
  \EE[\nu^3]<\infty,\quad\EE[\nu^4]=\infty
  &\quad\Longrightarrow\quad n_*-dK^2+(d+c/b)K\longrightarrow+\infty .
\end{align*}
\end{proposition}

\begin{proof}
In the two cases take $i=1,2$, respectively. Let $T_i$ be the degree-$i$ Taylor polynomial
of $H$ at zero, clipped to $[0,1]$. Thus $T_1=(1-bx)_+$ and $T_2$ agrees with $1-bx+cx^2$
near zero. We have $H_+\ge T_1$ and $H_+\le T_2$ in the respective cases, with
\begin{equation*}
  \frac{|H_+(x)-T_i(x)|}{x^{i+1}}\longrightarrow\infty\qquad (x\downarrow0).
\end{equation*}
Indeed, $(m_1-1)H(x)+1$ is the expectation of $\sum_{\ell=0}^{\nu-1}(1-x)^\ell$. Each Taylor
remainder has sign $(-1)^{i+1}$ or is zero. After division by $x^{i+1}$ the sum of their
absolute values tends to $\sum_{\ell<\nu}\binom{\ell}{i+1}=\binom{\nu}{i+2}$, of infinite
expectation. Apply Fatou's lemma. Clipping preserves the order and is inactive near zero.

Let $B_i=\EE[T_i^{\,K-1}(X)]$ with $X$ as in Theorem~\ref{thm:beta}. If $k\sim dK^2$, the
beta moments imply $KX\to1/d$ in probability. On $1/(2d)\le KX\le2/d$ the $(K-2)$nd powers
of both bases are bounded away from zero. Factoring the difference of powers and using the
common sign gives
\begin{equation*}
  K^i|A_{k,K}-B_i|\longrightarrow\infty .
\end{equation*}
For $c_1=0$ and $c_2=c$ when defined, the beta calculation in Theorem~\ref{thm:expansion}
applied to the clipped polynomials gives
\begin{equation*}
  \log B_i=-bK(K-1)/k+c_iK^3/k^2+O(K^{-2}).
\end{equation*}
For any fixed $M>0$ take
\begin{equation*}
  k_1=\lfloor dK^2-MK\rfloor,\qquad
  k_2=\lceil dK^2-(d+c/b)K+M\rceil
\end{equation*}
in the respective cases. Substitution of $k=k_i$ gives $B_i=1-\delta+O_M(K^{-i})$. Thus
$A_{k_1,K}>1-\delta$ in the first case, whereas $A_{k_2,K}/(1-q^{k_2})<1-\delta$ in the
second. By \eqref{eq:risk-bracket}, $n_*\le k_1$ and $n_*>k_2$, respectively. Let $M$
increase.
\end{proof}

Section~\ref{supp:sec:tail-equivalent} of the supplement quantifies both divergences without
a regular variation assumption. In particular, when $\EE[\nu^3]=\infty$ the peak centred at
$\kappa_NdK^2$ and divided by $K$ tends to $-\infty$ in probability on survival. Indeed
$n_*\sim dK^2$ and the fluctuations about $\kappa_N n_*$ are still of order at most $K$ by
Corollary~\ref{cor:crossing}.

The threshold must meet \eqref{eq:design-definition} at the actual sample size.
Section~\ref{supp:sec:integer-check} of the supplement gives a finite-sample test of a
proposed integer. Theorem~\ref{supp:thm:uniform-extra} and Corollary~\ref{supp:cor:round}
refine the risk expansion uniformly over durations and classes of laws with controlled
factorial moments. For each fixed law in these classes they locate the integer threshold up
to rounding. The storage quantile \eqref{eq:quant} remains an asymptotic approximation for a
fixed law.

If observation at $T_K$ can precede the crossing, Corollary~\ref{cor:calendar} applies with
$n=n_*$. For $e^{rT_K}/K^2\to z\in(0,\infty]$, the first assertion of
Corollary~\ref{cor:design} gives $e^{rT_K}/n_*\to z/d$, and hence on survival
\begin{equation*}
  \frac{1}{K^2}\sup_{0\le t\le T_K\wedge\tau_{n_*}}N(t)
  \longrightarrow\kappa_N\min\{zW,d\}\qquad\text{almost surely}.
\end{equation*}
Thus the sampling date can itself limit storage. For finite $z$ the duration available to
the descendant families remains random in the limit. We next study how this affects the
observations.

\section{Sampled observations and inference}
\label{sec:threshold-ABC}

What information does the simulator lose by sampling at the threshold? We first measure the
error in the law of the exact chronological record, then consider discrepancies used for
inference. Throughout, $n\ge K\ge2$.

\subsection{A coupling that preserves the population observation}
For $s\ge0$, let $\mathfrak T_{n,s}^{(K)}$ be the reduced tree of the sample in
Definition~\ref{def:late-coalescence-event} at $\tau_n+s$. To generate
$\widetilde{\mathfrak T}_{n,s}^{(K)}$, draw an ordered uniform $K$-sample without
replacement at $\tau_n$ and extend its terminal branches by $s$. Given the crossing history,
draw this sample independently of the future families and observation randomness. Both trees
use the chronological convention of Section~\ref{sec:preliminaries}. Put
\begin{equation*}
  \mathcal G_{n,s,K}=\{\tau_n<\infty,\ C(\tau_n+s)\ge K\}.
\end{equation*}
Let $A$ take values in a standard Borel space and be determined by the crossing history,
future family records and auxiliary randomness. Given the history, assume that simultaneous
permutations of family labels in the records and auxiliary variables preserve their joint
law and leave $A$ unchanged. Variables shared by all families are fixed under the
permutation. The final sample remains uniform given the history, records and auxiliary
variables.

For instance, $A$ may record the population path or a clonal fraction measured with error.
The observation can depend on the terminal count, provided it does not distinguish family
labels.
Write $\|\mu-\widetilde\mu\|_{\mathrm{TV}}=\sup_B|\mu(B)-\widetilde\mu(B)|$.
\begin{theorem}
\label{thm:threshold-to-LTT}
For fixed $s\ge0$, condition on $\mathcal G_{n,s,K}$. The procedures admit a coupling with a
common $A$ such that
\begin{equation}
  \label{eq:tree-coupling}
  \mathfrak T_{n,s}^{(K)}=\widetilde{\mathfrak T}_{n,s}^{(K)}
  \quad\text{on }E_{V_n,s,K}^{\,c}.
\end{equation}
The total variation distance between the two tree laws, between their joint laws with $A$,
and between the two exact LTT laws is in each case
\begin{equation}
  \label{eq:TV-tree-threshold-bound}
  \PP(E_{V_n,s,K}\mid\mathcal G_{n,s,K}).
\end{equation}
For a duration measurable with respect to the crossing history the same coupling gives
\eqref{eq:TV-tree-threshold-bound} as an upper bound.
\end{theorem}

\begin{proof}
Fix a crossing history with $V_n=k$ and put $F=\{S_k(s)\ge K\}$. On $F$ let $I$ list the
crossing ancestors of the final sample in sample order. Keep the first occurrence of each
label. Fill the duplicate positions uniformly without replacement from the unused labels,
independently of the records given $I$. Denote the completed tuple by $\widetilde I$. On
$F^{\,c}$ use an independent ordered uniform $K$-sample from the $k$ labels.

Relabelling the future families preserves $F$, $A$ and the equality pattern of $I$. Both
sampling and completion commute in law with relabelling. The permutations act transitively
on ordered distinct tuples, so given the history, $F$, $A$ and the pattern, each tuple has
probability $1/(k)_K$ of being $\widetilde I$. Completion is measurable since the choices
are finite. Dropping the pattern gives the prescribed joint law of the threshold tree and
$A$, even though $\widetilde I$ can depend on the labelled future in this coupling.

Off a collision, $\widetilde I=I$. Each selected family contributes one terminal path of
length $s$ after unary suppression. This gives \eqref{eq:tree-coupling} and the upper
bounds, also for a history-dependent $s$. For fixed $s>0$, test the exact LTT curve for a
split at backward depth strictly less than $s$. This excludes splits at the crossing itself.
The test detects precisely the collisions in the full experiment and never succeeds in the
thresholded experiment. It gives the matching lower bound for all three distances. At $s=0$
the experiments coincide.
\end{proof}

Thus a collision tolerance controls the joint observation law even when population size and
genealogy are dependent. Applying a common measurement kernel to the tree and $A$ can only
reduce the distance. Mutations that depend on the numbers of suppressed divisions would
require these counts as additional marks.

\subsection{An unobserved crossing at a fixed sampling time}
Suppose now that sampling takes place at a prescribed age $T>0$. Put
$\mathcal H_{T,K}=\{C(T)\ge K\}$ and write the full observation as
\begin{equation*}
  Y_T^{(K)}=\bigl(L(\overline{\SampleTree}^{(K)}_T),\eta_T\bigr),
\end{equation*}
where $\eta_T$ satisfies the assumptions on $A$. The simulator records the genealogy up to
$T\wedge\tau_n$. If $\tau_n\ge T$, it samples from the full tree at $T$. Otherwise it
samples at $\tau_n$, extends the terminal branches to $T$ and continues the population to
generate the same $\eta_T$. Write $\widetilde Y_{T,n}^{(K)}$ for its output. Both procedures
reject infeasible paths, assigning them a common cemetery value.
Let $\mathcal E_{n,T,K}$ be the event of a collision on a feasible path with $\tau_n<T$. The
coupled observations agree outside this event. Although the crossing time is hidden, the
exact LTT curve alone asymptotically detects the loss of a split.

\begin{theorem}
\label{thm:hidden}
Fix the offspring law and lifetime rate. Let $K\to\infty$ with deterministic $T=T_K$ and
levels $n=n(K)$ such that $n/K^2\to d_0\in(0,\infty)$ and $e^{rT}/K^2\to z\in(0,\infty]$.
Let $\mathsf P_K$ and $\widetilde{\mathsf P}_K$ be the full and thresholded chronological
LTT laws given $\mathcal H_{T,K}$. Then
\begin{equation}
  \label{eq:TV}
  \lim_{K\to\infty}\|\mathsf P_K-\widetilde{\mathsf P}_K\|_{\mathrm{TV}}
  =\EE\left[1-\exp\left\{-\frac b{d_0}\left(1-\frac{d_0}{zW}\right)_+\right\}
  \,\middle|\,\SurvEvent\right],
\end{equation}
where $d_0/(zW)=0$ for $z=\infty$ on survival. The same limit holds for the chronological
sampled tree, and for either observation jointly with $\eta_T$.
\end{theorem}

\begin{proof}
Put $s=(T-\tau_n)_+$, with $s=0$ on a missed crossing. Given the crossing history on
$\{\tau_n<T\}$, the probability of $\mathcal E_{n,T,K}$ is $v_{k,K}(s)R_{k,K}(s)$ with
$k=V_n$. By \eqref{eq:log-survival} and \eqref{eq:lower-tail}, uniformly on these histories,
\begin{equation*}
  v_{k,K}(s)R_{k,K}(s)=1-\exp\{-b(1-e^{-rs})K(K-1)/k\}+o(1).
\end{equation*}
On survival, $V_n/n\to1$ and $1-e^{-rs}=(1-e^{r\tau_n-rT})_+\to(1-d_0/(zW))_+$ by
\eqref{eq:hitting-time-limits}. On extinction, crossings eventually cease. Since
$\1_{\mathcal H_{T,K}}\to\1_{\SurvEvent}$ almost surely, bounded convergence gives the
right-hand side of \eqref{eq:TV} as the limit of
$\PP(\mathcal E_{n,T,K}\mid\mathcal H_{T,K})$. This proves the upper bound by
Theorem~\ref{thm:threshold-to-LTT}.

For the reverse inequality, let $\widehat{s}$ estimate $s$ from either curve by the same
rule, possibly using the common population observation. Write $D$ for the total variation
distance between the two laws of this record given feasibility. For $\eta>0$ let $F_\eta$ be
the event of a feasible crossing before $T$ with at least one estimation error exceeding
$\eta$ in absolute value. For $0<\eta\le\infty$ on feasible crossings before $T$, let
$J_\eta$ count unordered pairs in the full sample whose lines split in
$(\tau_n,\tau_n+(2\eta\wedge s)]$. Set $J_\eta=0$ otherwise.

For each curve use the indicator of a split at a backward depth below
$(\widehat{s}-\eta)_+$. The indicators agree off $\mathcal E_{n,T,K}$. On
$\mathcal E_{n,T,K}\setminus F_\eta$, the thresholded curve fails the test and the full
curve passes unless $J_\eta>0$. On $F_\eta$, subtracting the indicator for the thresholded
curve from that for the full curve gives at least $-1$. Hence
\begin{equation}
  \label{eq:test-gap}
  0\le \PP(\mathcal E_{n,T,K}\mid\mathcal H_{T,K})-D
  \le \frac{2\PP(F_\eta)+\EE J_\eta}{\PP(\mathcal H_{T,K})}.
\end{equation}
For $n\ge4$ we have, also for $\eta=\infty$,
\begin{equation}
  \label{eq:dated-sample-bound}
  \EE J_\eta\le \frac{4\Gamma K(K-1)}n(1-e^{-2r\eta})
  +\binom K2 e^{-n/(8\Gamma)}.
\end{equation}
Indeed, given the crossing history, \eqref{eq:dated-pairs} gives
$k\Gamma e^{2rs}(1-e^{-r(2\eta\wedge s)})$ ordered population pairs in expectation. On
$S_k(s)\ge ke^{rs}/2$ their weight $\binom K2/(S_k(s))_2$ in the expected sample count is at
most $8\binom K2/(ke^{rs})^2$. On the complement use $J_\eta\le\binom K2$ and
\eqref{eq:lower-tail}.

An early lineage count estimates the growth factor $W$. Take $t=(\log K)/(2r)$ and put
$h=T-t$, which tends to infinity. For either curve $L$ on the coupled space, conditionally
on feasibility,
\begin{equation}
  \label{eq:estimate}
  \widehat{W}=\frac{L(T-t)}{(1-q)\sqrt K}
  \xrightarrow{\PP} W .
\end{equation}
Indeed, given $\Fil_t$, the number of individuals at $t$ with descendants at $T$ is binomial
with parameters $C(t),u(h)$. Its conditional variance divided by $K$ has expectation at most
$1/\sqrt K$. Also $C(t)/\sqrt K\to W$ and $u(h)\to1-q$.

An individual at $t$ with $D_i>0$ descendants at $T$ is absent from the sample ancestry with
probability at most $\exp\{-KD_i/C(T)\}$. Let $M_K$ count such omissions, with $M_K=0$ on
infeasibility. On $\{C(T)\le Be^{rT}\}$ replace the denominator by $Be^{rT}$. Dropping the
restriction after this substitution and using $\EE C(t)=\sqrt K$ gives
\begin{equation*}
  \frac{\EE[M_K\1_{\{K\le C(T)\le Be^{rT}\}}]}{\sqrt K}
  \le\EE\left[\1_{\{C(h)>0\}}\exp\{-\sqrt K e^{-rh}C(h)/B\}\right]\longrightarrow0 .
\end{equation*}
Dominated convergence applies since extinction is eventually realised and the martingale
limit is positive otherwise. The discarded upper-tail probability is at most $1/B$. Letting
$B\to\infty$ proves \eqref{eq:estimate} for the full curve.

The martingale maximal inequality gives $\PP(\tau_n\le t)\le e^{rt}/n$. On $\{\tau_n>t\}$,
completion adds at most one lineage at $t$ per replaced duplicate, hence at most $J_\infty$
in all. By \eqref{eq:dated-sample-bound}, $\EE J_\infty=O(1)$, proving \eqref{eq:estimate}
for the thresholded curve.

For each curve estimate $s$ by projecting $r^{-1}\log(e^{rT}\widehat{W}/n)$ onto $[0,T]$. On
survival we have $ne^{-r\tau_n}\to W>0$. Replacing $\widehat{W}$ by $ne^{-r\tau_n}$ in the
projection gives $s$ exactly. Since projection is non-expansive, \eqref{eq:estimate} implies
$\PP(F_\eta)\to0$ for every $\eta>0$. In \eqref{eq:test-gap} and
\eqref{eq:dated-sample-bound} let $K\to\infty$ and then $\eta\downarrow0$. This gives the
lower bound for the LTT curve alone. Projection onto that curve gives the other lower
bounds.
\end{proof}

For the threshold in Corollary~\ref{cor:design}, $d_0=d$. The limiting distance reaches the
design tolerance $\delta$ if $z=\infty$ and is strictly smaller for finite $z$. The split
test uses model parameters and exact dates. With bounded offspring and an observed terminal
count, Proposition~\ref{supp:prop:count-observation} in
Section~\ref{supp:sec:observation-details} bounds the gap between collision probability and
total variation by $O(n^{-1/2})$.

\subsection{How far apart are the lineage counts?}

Each additional lineage changes the normalised count by $1/K$. For two LTT curves
$L,L^\prime$ on the same interval, put
\begin{equation*}
  d_T(L,L')=\frac1{KT}\int_0^T |L(a)-L'(a)|\,da .
\end{equation*}
For a tree with $K$ tips let $b_L$ be the backward time to their most recent common
ancestor. The normalised LTT discrepancy of \citet[equation~(1)]{Janzen2015} rescales each
tree by its own depth,
\begin{equation*}
  d_{\rm nLTT}(L,L')=\frac1K\int_0^1 |L(ub_L)-L'(ub_{L'})|\,du .
\end{equation*}
Write $L,\widetilde L$ for the full and thresholded curves. On a feasible crossing before
observation, let $J_{\rm dup}$ count the duplicate positions in the tuple $I$ from the proof
of Theorem~\ref{thm:threshold-to-LTT}, so that the full sample has $K-J_{\rm dup}$ distinct
ancestors at the crossing. Set $J_{\rm dup}=0$ otherwise.

\begin{proposition}
\label{prop:area}
For fixed $T$, conditional on $\mathcal H_{T,K}$, the coupling of
Theorem~\ref{thm:threshold-to-LTT} minimises the expected $d_T$ over all couplings of the
curves. Under this coupling,
\begin{equation}
  \label{eq:area}
  \EE[d_T(L,\widetilde L)\mid\mathcal H_{T,K}]
  \le \frac{\EE[J_{\rm dup}\mid\mathcal H_{T,K}]}K,\qquad
  \EE[d_{\rm nLTT}(L,\widetilde L)\mid\mathcal H_{T,K}]
  \le \frac{2\EE[J_{\rm dup}\mid\mathcal H_{T,K}]}K .
\end{equation}
Both bounds are $O(K^{-1})$ under the assumptions of Theorem~\ref{thm:hidden}.
\end{proposition}

\begin{proof}
Before the crossing the completed genealogy contains all the original ancestral lines and
adds at most $J_{\rm dup}$ at any date. After the crossing the full count lies between
$K-J_{\rm dup}$ and $K$, and the thresholded count equals $K$. With the same convention at
jumps,
\begin{equation*}
  0\le\widetilde L(a)-L(a)\le J_{\rm dup},\qquad 0\le a\le T .
\end{equation*}
Integration gives the first bound. Under any coupling the expected area between the curves
is at least the expected signed area, which depends only on the marginals. Our coupling
attains this lower bound.

For $d_{\rm nLTT}$ consider a crossing before observation, since otherwise the curves
coincide. Given the history, feasibility, the equality pattern and the unordered completed
set, the original $m=K-J_{\rm dup}$ distinct ancestors form a uniform $m$-subset of that set
by the proof of Theorem~\ref{thm:threshold-to-LTT}. If $m\ge2$, let $k_i$ count completed
tips in the daughter subtrees at their earliest split. The depths agree unless the subset
lies in one such subtree. The conditional probability of this exception is at most
\begin{equation*}
  \frac{\sum_i\binom{k_i}m}{\binom Km}
  \le\frac{\binom{K-1}m}{\binom Km}=\frac{J_{\rm dup}}K .
\end{equation*}
Moving a tip from a smaller to a larger group cannot decrease this sum by Pascal's identity.
Retaining two non-empty groups gives the bound. For equal depths the discrepancy is at most
$J_{\rm dup}/K$, and otherwise at most one. For $m=1$ use $2J_{\rm dup}/K\ge1$. Finally
$J_{\rm dup}\le J_\infty$, so \eqref{eq:dated-sample-bound} and
$\PP(\mathcal H_{T,K})\to1-q$ give the rate.
\end{proof}

For fixed remaining duration $s>0$ the coupling also minimises the expected supremum
distance given $\mathcal G_{n,s,K}$. The left limits at backward age $s$ are $K-J_{\rm dup}$
and $K$. The difference of their expectations gives a lower bound attained by the pointwise
ordering above.

\subsection{Approximate Bayesian computation}
\citet{HeHautphenneChan2026} use ABC to infer diversification rates from the shapes of
phylogenetic trees under a multitype Markovian binary tree model. Here we ask how stopping
the genealogical record affects the probability of accepting a simulated sample.

Each particle population in sequential Monte Carlo ABC
\citep{Beaumont_adaptive_2009,Toni_approximate_2009} has an acceptance tolerance. We compare
the targets at a common tolerance, initially rejecting each infeasible trajectory. For
observed
$y_{\mathrm{obs}}=(L_{\mathrm{obs}},\eta_{\mathrm{obs}})$, let $R_{\mathrm{LTT}}$ and
$R_{\mathrm{CF}}$ denote measurable discrepancies for the curve and clonal fraction,
respectively. For tolerances $\epsilon=(\epsilon_{\mathrm{LTT}},\epsilon_{\mathrm{CF}})$
define
\begin{equation}
  \label{eq:abc-acceptance-set}
  A_\epsilon(y_{\mathrm{obs}})=\{(L,\eta):
  R_{\mathrm{LTT}}(L,L_{\mathrm{obs}})\le\epsilon_{\mathrm{LTT}},\quad
  R_{\mathrm{CF}}(\eta,\eta_{\mathrm{obs}})\le\epsilon_{\mathrm{CF}}\}.
\end{equation}
The parameter $\theta$ may determine $T$, for example through mutation onset, but $T$ is
fixed before simulation. Write $\PP_\theta,\EE_\theta$ for probability and expectation, and
$\mathcal R_{n,K}(\theta)$ for the corresponding risk. Let
$a_{\epsilon,T}(\theta),\widetilde a_{\epsilon,T,n}(\theta)$ be the joint probabilities of
feasibility and acceptance in the full and thresholded experiments. The discrepancies may be
dependent. For the effect of the tolerance see \citet{frazier_abc_2018}.

\begin{theorem}
\label{thm:ABC-acceptance-error}
For any measurable acceptance set, with
$\delta_{n,T}(\theta)=\PP_\theta(\mathcal E_{n,T,K})$,
\begin{align}
  |a_{\epsilon,T}(\theta)-\widetilde a_{\epsilon,T,n}(\theta)|
  &\le\delta_{n,T}(\theta),\label{eq:parameter-wise-ABC-error}\\
  \delta_{n,T}(\theta)&\le\mathcal R_{n,K}(\theta)
  \PP_\theta(\mathcal H_{T,K},\tau_n<T).\label{eq:fixed-T-bound}
\end{align}
\end{theorem}

\begin{proof}
By Theorem~\ref{thm:threshold-to-LTT} the acceptance indicators agree outside
$\mathcal E_{n,T,K}$. In the conditional probability at the start of the proof of
Theorem~\ref{thm:hidden}, bound $R_{k,K}(s)$ by $\mathcal R_{n,K}$ and integrate to obtain
\eqref{eq:fixed-T-bound}.
\end{proof}

For either area discrepancy $d$ in \eqref{eq:area}, put $R=d(L,L_{\rm obs})$. By the
triangle inequality the LTT decisions agree if $|R-\epsilon_{\mathrm{LTT}}|>u$ and
$d(L,\widetilde L)\le u$. Since the CF observation is common, Markov's inequality gives, for
$u>0$,
\begin{equation*}
  |a_{\epsilon,T}(\theta)-\widetilde a_{\epsilon,T,n}(\theta)|
  \le\PP_\theta(\mathcal H_{T,K},\,|R-\epsilon_{\mathrm{LTT}}|\le u)
  +\frac{2\EE_\theta J_{\rm dup}}{Ku}.
\end{equation*}
Here $L_{\rm obs}$ has the same sample size and, for $d_T$, the same time interval. Under
the assumptions of Theorem~\ref{thm:hidden}, $\EE_\theta J_{\rm dup}=O(1)$. If the
probability of falling within $u_K$ of the LTT tolerance tends to zero for some
$u_K\downarrow0$ with $Ku_K\to\infty$, the acceptance error vanishes even when the limit in
\eqref{eq:TV} is positive.

For a prior $\pi$ and a measurable integer threshold $n=n(\theta)\ge K$, abbreviate the
acceptance probabilities to $a$ and $\widetilde a$.
\begin{proposition}
\label{prop:ABC-posterior-threshold-error}
Let $Z=\int a\,d\pi>0$, $\widetilde Z=\int\widetilde a\,d\pi>0$ and
$\overline\delta=\int\delta_{n(\theta),T}(\theta)\,\pi(d\theta)$. The ABC posteriors $\Pi$
and $\widetilde\Pi$ with respective densities $a/Z$ and $\widetilde a/\widetilde Z$ relative
to $\pi$ satisfy
\begin{equation}
  \label{eq:ABC-posterior-TV-bound}
  \|\Pi-\widetilde\Pi\|_{\mathrm{TV}}
  \le\min\{1,\overline\delta/\max(Z,\widetilde Z)\}.
\end{equation}
\end{proposition}

\begin{proof}
The normalised densities share mass at least
$\int\min(a,\widetilde a)\,d\pi/\max(Z,\widetilde Z)$. By
\eqref{eq:parameter-wise-ABC-error} the numerator is at least
$\max(Z,\widetilde Z)-\overline\delta$. The distance equals one minus the common mass.
\end{proof}

The bound can be large when acceptance is rare. If paths are redrawn at fixed $\theta$ until
sampling is feasible, divide both acceptance probabilities and their error bound by
$\PP_\theta(\mathcal H_{T,K})$ before integrating over $\theta$, as in
Section~\ref{supp:sec:observation-details}.

\section{Implications for the binary stem-cell model}
\label{sec:application}
The three possible offspring counts in the HSC model of \citet{hermange_initiation_2022}
correspond, in increasing order, to differentiation, asymmetric division and symmetric
division. The general theory therefore applies with $J=2$. It is convenient to express the
parameters in terms of the growth advantage $\Delta$ and the extinction probability $q$.
Write
\begin{equation}
  \label{eq:binary-parameters}
  \Delta=p_2-p_0>0,\qquad
  q=\frac{p_0}{p_2},\qquad
  \lambda=\alpha p_2,\qquad\mu=\alpha p_0.
\end{equation}
Then $m_1=1+\Delta$, $r=\alpha\Delta$ and $\Gamma=2/(1-q)$. The active population is a
linear birth--death process with per-capita birth and death rates $\lambda$ and $\mu$.
Asymmetric divisions leave its size unchanged, but each such division adds an individual to
the retained genealogy. Thus the retained count also records events that cannot be recovered
from the active-count path alone.

After extinct lineages are pruned and non-root unary vertices are suppressed, the
chronological genealogy has the law of a reconstructed linear birth--death tree with rates
$\lambda$ and $\mu$, retaining its origin and stem. The joint likelihood of the sampled tree
and terminal count in \citet[equation~(9)]{lambert_coalescent_2018} therefore applies up to
parameter-independent orientation and labelling factors. For the experiment conditioned on
$C(T)\ge K$, its mass on populations of size at least $K$ must be normalised. For the branch
lengths contributing to the site frequency spectrum see \citet{SchweinsbergShuai2025}. The
retained count includes the individual ancestors removed by unary suppression.

The inverse parametrisation is
\begin{equation*}
  p_2=\frac{\Delta}{1-q},\qquad
  p_0=\frac{q\Delta}{1-q},\qquad
  p_1=1-\frac{(1+q)\Delta}{1-q},
  \qquad
  0\le q<1,\quad 0<\Delta\le\frac{1-q}{1+q}.
\end{equation*}
The upper bound on $\Delta$ is equivalent to $p_1\ge0$. All parameter pairs used in the
numerical illustrations lie in the interior.

\subsection{Explicit population and retained-count formulas}
The survival probability of one family determines both the expected storage at a prescribed
age and the asymptotic number of vertices per active cell. The classical birth--death
generating function gives this probability and the law of the population amplitude $W$.
\begin{corollary}
\label{cor:binary-explicit}
For $0<q<1$ and $t\ge0$,
\begin{align}
  u(t)&=\frac{1-q}{1-qe^{-rt}},\label{eq:binary-survival}\\
  M(t)&=\frac{1-q}{1-qe^{-rt}}+
  \frac{(1+\Delta)(1-q)}{q\Delta}e^{rt}
  \log\left(\frac{1-qe^{-rt}}{1-q}\right),\label{eq:EN-explicit}\\
  \kappa_N&=\frac{(1+\Delta)(1-q)}{q\Delta}
  \log\left(\frac1{1-q}\right).\label{eq:binary-kappa}
\end{align}
For $0\le q<1$, the limiting population martingale satisfies
\begin{equation}
  \label{eq:W-binary}
  \EE[e^{-\theta W}]=\frac{(1-q)+q\theta}{(1-q)+\theta},\quad\theta\ge0,
  \qquad W\mid\SurvEvent\sim\operatorname{Exp}(1-q),
\end{equation}
where the exponential parameter is a rate. At $q=0$, the remaining formulas become
$u(t)=1$, $\kappa_N=(1+\Delta)/\Delta$ and
$M(t)=\kappa_Ne^{rt}+1-\kappa_N$.
\end{corollary}

\begin{proof}
In the binary model, the backward equation factors as
\begin{equation*}
  \partial_tg_t(z)=\lambda\{g_t(z)-1\}\{g_t(z)-q\},
  \qquad g_0(z)=z.
\end{equation*}
For $z\notin\{q,1\}$, separation of variables gives
\begin{equation*}
  \frac{g_t(z)-1}{g_t(z)-q}
  =e^{rt}\frac{z-1}{z-q}.
\end{equation*}
Solving for $g_t(z)$, and extending to $z=q$ and $z=1$ by continuity, yields
\begin{equation}
  \label{eq:C-pgf-birth-death}
  g_t(z)=\frac{\mu(z-1)-(\lambda z-\mu)e^{-rt}}
  {\lambda(z-1)-(\lambda z-\mu)e^{-rt}},\qquad 0\le z\le1.
\end{equation}
Evaluation at $z=0$ gives \eqref{eq:binary-survival}. To calculate $M(t)$, write
\eqref{eq:EN-general} as
\begin{equation*}
  M(t)=u(t)+\alpha(1+\Delta)e^{rt}\int_0^t e^{-ra}u(a)\,da.
\end{equation*}
For $q>0$, the integral equals
$(1-q)(rq)^{-1}\log\bigl((1-qe^{-rt})/(1-q)\bigr)$.
This proves \eqref{eq:EN-explicit}. Letting $t$ tend to infinity in the integral gives
\eqref{eq:binary-kappa}.

Finally, substitute $z=\exp(-\theta e^{-rt})$ into \eqref{eq:C-pgf-birth-death}. The
almost-sure convergence in \eqref{eq:W-definition} and bounded convergence yield the Laplace
transform in \eqref{eq:W-binary}. Its decomposition
\begin{equation*}
  \EE[e^{-\theta W}]=q+(1-q)\frac{1-q}{1-q+\theta}
\end{equation*}
identifies an atom of mass $q$ at zero and the stated exponential law on survival. When
$q=0$, $u\equiv1$, so direct integration gives the asserted formulas for $M$ and $\kappa_N$.
\end{proof}

Equation~\eqref{eq:binary-kappa} shows why a threshold expressed in active cells can
correspond to very different storage requirements. At fixed $q$, a small $\Delta$ means many
more retained ancestors per active cell.
Proposition~\ref{supp:prop:conditional-decomposition-N} in Section~\ref{supp:app:binary} of
the supplement gives a finer description. At a fixed time $t$, conditionally on $C(t)=n$,
the retained count is a sum of $n-1$ independent, identically distributed auxiliary
increments and an independent remainder. Proposition~\ref{supp:prop:limiting-increment-law}
identifies the variance of a limiting increment with $\sigma_N^2$.

\subsection{Continuing the population after the threshold}
After recording stops, the transition law \eqref{eq:C-pgf-birth-death} allows exact
continuation of the active population \citep{Athreya_branching_1972}.
\begin{proposition}
\label{prop:exact-binary-continuation}
For $s\ge0$, set $\rho(s)=e^{-rs}u(s)$. Let $B_{k,s}$ be binomial with parameters $k$ and
$u(s)$. Conditionally on $B_{k,s}=\ell\ge1$, let $G_{\ell,s}$ be negative binomial, counting
failures before $\ell$ successes with success probability $\rho(s)$, and set $G_{0,s}=0$.
For independent one-cell populations $C_1,\ldots,C_k$,
\begin{equation}
  \label{eq:exact-binary-continuation}
  \sum_{i=1}^k C_i(s)\stackrel d=B_{k,s}+G_{B_{k,s},s}.
\end{equation}
On $\{\tau_n<T\}$, this gives the conditional law of $C(T)$ given $\Fil_{\tau_n}$ with $k=n$
and $s=T-\tau_n$.
\end{proposition}

\begin{proof}
Rearrange \eqref{eq:C-pgf-birth-death} as
\begin{equation*}
  g_s(z)=1-u(s)+u(s)\frac{\rho(s)z}{1-\{1-\rho(s)\}z}.
\end{equation*}
The geometric series in the last denominator then gives
\begin{equation}
  \label{eq:binary-geometric-law}
  \PP(C(s)=0)=1-u(s),\qquad
  \PP(C(s)=j)=u(s)\rho(s)\{1-\rho(s)\}^{j-1},\quad j\ge1.
\end{equation}
Each family is therefore positive with probability $u(s)$ and, conditional on being
positive, has a geometric size on $\{1,2,\ldots\}$ with parameter $\rho(s)$. The number of
positive families is $B_{k,s}$. Given this number, the positive sizes are independent.
Subtracting one from each and summing gives the negative-binomial variable in
\eqref{eq:exact-binary-continuation}.

In the binary model every upward jump of $C$ has size one, so $C(\tau_n)=n$ on
$\{\tau_n<\infty\}$. The strong Markov property now gives the conclusion at the crossing
time. At $s=0$, both $u(s)$ and $\rho(s)$ equal one, and the right-hand side of
\eqref{eq:exact-binary-continuation} equals $k$ almost surely.
\end{proof}

A simulation therefore requires one binomial draw and, when it is positive, one
negative-binomial draw. For the observation model $\eta_T=C(T)/(C(T)+10^{5})$, this
continuation also preserves the clonal-fraction law. Given the crossing history, a uniform
threshold-time sample is drawn independently of the future population draw.
Theorem~\ref{thm:threshold-to-LTT} then applies to the joint tree and population summary. A
different progenitor-to-HSC observation model can be incorporated through a common
observation kernel satisfying the symmetry and sampling assumptions of that theorem.

Replacing the future population by its conditional mean would omit variation measured by
\begin{equation*}
  \frac{\VV\!\left[\sum_{i=1}^k C_i(s)\right]}
  {\left(\EE\!\left[\sum_{i=1}^k C_i(s)\right]\right)^{2}}
  =\frac{\Gamma-1}{k}(1-e^{-rs}),
\end{equation*}
as follows from \eqref{eq:population-moments}. Even a small relative variance may affect
acceptance under a narrow CF tolerance. Exact continuation retains this variability and
allows the LTT--CF bound to be used without an additional approximation to the terminal
population.

The companion HSC model uses $\alpha=1/30$ per day, equivalent to $365/30$ per year. For a
patient sampled at age $T_{\mathrm{sample}}$ and a proposed mutation-onset age
$T^{\,\mathrm{onset}}$, the elapsed time is $T=T_{\mathrm{sample}}-T^{\,\mathrm{onset}}$.
Genealogical recording ends at $T\wedge\tau_n$, and the observation is taken at $T$.

\subsection{A sharp collision bound}
Theorem~\ref{thm:optimization} gives an exact formula for large $K$. In the binary model the
linear-fractional generating function in \eqref{eq:C-pgf-birth-death} allows us to evaluate
the supremum for every $K\ge2$. For the relation between uniform and Bernoulli samples from
linear-fractional Galton--Watson trees see \citet{CardonaPalau2026}.

For integers $K\ge2$ and $\ell\ge0$, define
\begin{equation*}
  \omega_K(\ell)=
  \begin{cases}
    0,&0\le\ell<K,\\[1mm]
    \displaystyle\prod_{j=0}^{K-1}\frac{\ell-j}{\ell+j},&\ell\ge K.
  \end{cases}
\end{equation*}
The function $\omega_K$ is non-decreasing and tends to one. It is also the distribution
function of the level at which the sample lines separate in a Yule tree
\citep[Proposition~3.8 and Lemma~4.8]{EPW2006}. It will represent the limiting no-collision
probability when exactly $\ell$ threshold families survive.
\begin{theorem}
\label{thm:binary-sharp-collision}
In the binary model, let $k\ge K\ge2$. Then
\begin{equation}
  \label{eq:binary-sharp-bound}
  \begin{aligned}
    \sup_{s\ge0}R_{k,K}(s)&=R_{k,K}(\infty)=B^{\,\mathrm{bin}}_{k,K}(q),\\
    B^{\,\mathrm{bin}}_{k,K}(q)
    &:=1-\frac{\displaystyle\sum_{\ell=K}^k
    \binom{k}{\ell}(1-q)^\ell q^{k-\ell}\omega_K(\ell)}{1-q^k}.
  \end{aligned}
\end{equation}
At $q=0$, $B^{\,\mathrm{bin}}_{k,K}(0)=1-\omega_K(k)$. The bound is non-increasing in $k$
and non-decreasing in $q$. Consequently, for the binary model and any threshold $n\ge K$,
the factor $\mathcal R_{n,K}$ in \eqref{eq:fixed-T-bound} is exactly
$B^{\,\mathrm{bin}}_{n,K}(q)$.
\end{theorem}

\begin{proof}
By \eqref{eq:binary-geometric-law}, for $u=u(s)$ and $\rho=\rho(s)$, the functions of
Theorem~\ref{thm:beta} satisfy
\begin{equation*}
  \phi_s(d)=\frac{ud}{\rho+(1-\rho)d},\qquad
  h_s(x)=1-\frac{(1-\rho)x}{u}\quad(0<x<u).
\end{equation*}
Thus $h_s(x)\ge(1-x/u)_+$ for $0<x<1$. In the order statistic representation of $X$ from
Theorem~\ref{thm:beta}, write $J_u$ for the number falling below $u$. Given $J_u=\ell\ge K$,
the variable $X/u$ has the $\operatorname{Beta}(K,\ell-K+1)$ law. Hence
\begin{equation*}
  \EE[(1-X/u)_+^{K-1}\mid J_u=\ell]
  =\frac{\mathrm B(K,\ell)}{\mathrm B(K,\ell-K+1)}=\omega_K(\ell),
\end{equation*}
where $\mathrm B$ is the beta function. For $\ell<K$ both the expectation and
$\omega_K(\ell)$ vanish. Since $v_s\le\PP(J_u>0)$ and $u\ge a=1-q$, \eqref{eq:beta-flow} and
the binomial ordering in the proof of Theorem~\ref{thm:optimization} give
\begin{equation*}
  1-R_{k,K}(s)\ge \EE[\omega_K(J_u)\mid J_u>0]
  \ge \EE[\omega_K(J_a)\mid J_a>0].
\end{equation*}
At infinity $H_+(x)=(1-x/a)_+$ and $v_\infty=1-q^k$, so equality holds throughout. The last
expectation gives \eqref{eq:binary-sharp-bound}, and the same binomial ordering gives both
monotonicities.
\end{proof}

Equation~\eqref{supp:eq:binary-composition-collision} gives the probability of no collision
at a fixed duration, conditional on the numbers of surviving families and cells. For a bound
valid at every duration, Theorem~\ref{thm:binary-sharp-collision} separates two decisions.
Given $K$ and $\delta$, the threshold depends only on $q$. Storage at this level also
depends on $\Delta$ through \eqref{eq:binary-kappa} and \eqref{eq:quant}.

\subsection{Choosing the threshold in a forward simulation}
\label{sec:binary-design}

Empirical comparisons in the companion study suggested ending genealogical recording at 3000
cells. The following rule sets a threshold for each proposed parameter value. A single
threshold for all proposals uses the largest $q$ under consideration.

\begin{algorithm}
\label{alg:binary}
Given $(\alpha,\Delta,q)$, elapsed time $T$, sample size $K\ge2$ and tolerance
$\delta\in(0,1)$, proceed as follows.
\begin{enumerate}[label=\arabic*.,leftmargin=1.65em]
  \item Find the least $n$ with $B^{\,\mathrm{bin}}_{n,K}(q)\le\delta$ by integer bisection
  between $K$ and $\lceil K(K-1)/\{(1-q)\delta\}\rceil$, using \eqref{eq:binary-sharp-bound}
  and \eqref{eq:uniform-bound}.
  \item Simulate up to $t=T\wedge\tau_n$. At each replacement retain the living cells and
  their ancestors. Delete any ancestral chain that loses its last living descendant.
  \item If $t<T$, draw $C(T)$ from \eqref{eq:exact-binary-continuation} with $k=n$ and
  $s=T-t$. If $t=T$, use the simulated count.
  \item Reject if $C(T)<K$. Otherwise use independent randomisation to draw a uniform sample
  of $K$ distinct cells at $t$. Extend their terminal branches to $T$.
  \item Return the reduced chronological tree of the sample and the population observation
  generated from $C(T)$. For ABC, form the LTT curve and apply
  \eqref{eq:abc-acceptance-set}.
\end{enumerate}
\end{algorithm}

Step~1 gives a finite-sample guarantee. Equation~\eqref{eq:quant} estimates the peak storage
quantile for runs that reach the threshold. If observation can precede the crossing,
Corollary~\ref{cor:calendar} describes the peak up to $T\wedge\tau_n$.

For $K=20$, $q=0.40$ and $\delta=0.20$ the upper endpoint in step~1 is 3167. Since $c=0$ for
binary offspring, \eqref{eq:nstar} gives $dK(K-1)+O(1)$ with
$d=1/\{(1-q)[-\log(1-\delta)]\}$. The leading term is approximately $2838.2$. The exact
formula gives
\begin{equation*}
  B^{\,\mathrm{bin}}_{2839,20}(0.40)<0.20<B^{\,\mathrm{bin}}_{2838,20}(0.40).
\end{equation*}
Thus 2839 is the least admissible level and 3000 meets the tolerance throughout $q\le0.40$.

For clones with a calreticulin (CALR) mutation or the V617F substitution in Janus kinase 2
(JAK2), Table~\ref{tab:design} uses the rounded mean extinction probabilities reported by
\citet{hermange_initiation_2022} as fixed inputs. At a given sampling age the risk also
depends on whether and when the threshold is reached, as in \eqref{eq:fixed-T-bound}.
\begin{table}[!htbp]
  \centering
  \caption{%
    Worst conditional collision probability at 3000 cells and least threshold for $K=20$ and
    $\delta=0.20$. Section~\ref{supp:sec:integer-check} of the supplement verifies the three
    minima.}
  \label{tab:design}
  \begin{tabular}{@{}lrrr@{}}
    \toprule
    Parameter choice & $q$ & $B^{\,\mathrm{bin}}_{3000,20}(q)$ & $n_*$\\
    \midrule
    Illustrative value & 0.40 & 0.190 & 2\,839\\
    CALR & 0.87 & 0.623 & 13\,106\\
    JAK2V617F & 0.94 & 0.879 & 28\,397\\
    \bottomrule
  \end{tabular}
\end{table}
\FloatBarrier

\section{Numerical illustrations}
\label{sec:numerical}
We measure time in years from mutation onset in the binary HSC model. The three principal
choices of $(\Delta,q)$ are $(0.005,0.3)$, $(0.02,0.5)$ and $(0.05,0.7)$.
Figures~\ref{fig:theoretical_empirical_mean_var}--\ref{fig:K_N_threshold} concern storage.
Figures~\ref{fig:late_coalescence} and~\ref{fig:posterior_ABC} illustrate the effect of the
sampling rule.

\subsection{Moments and the retained-to-active ratio}
\begin{figure}[!htbp]
  \centering
  \includegraphics[width=0.68\linewidth]{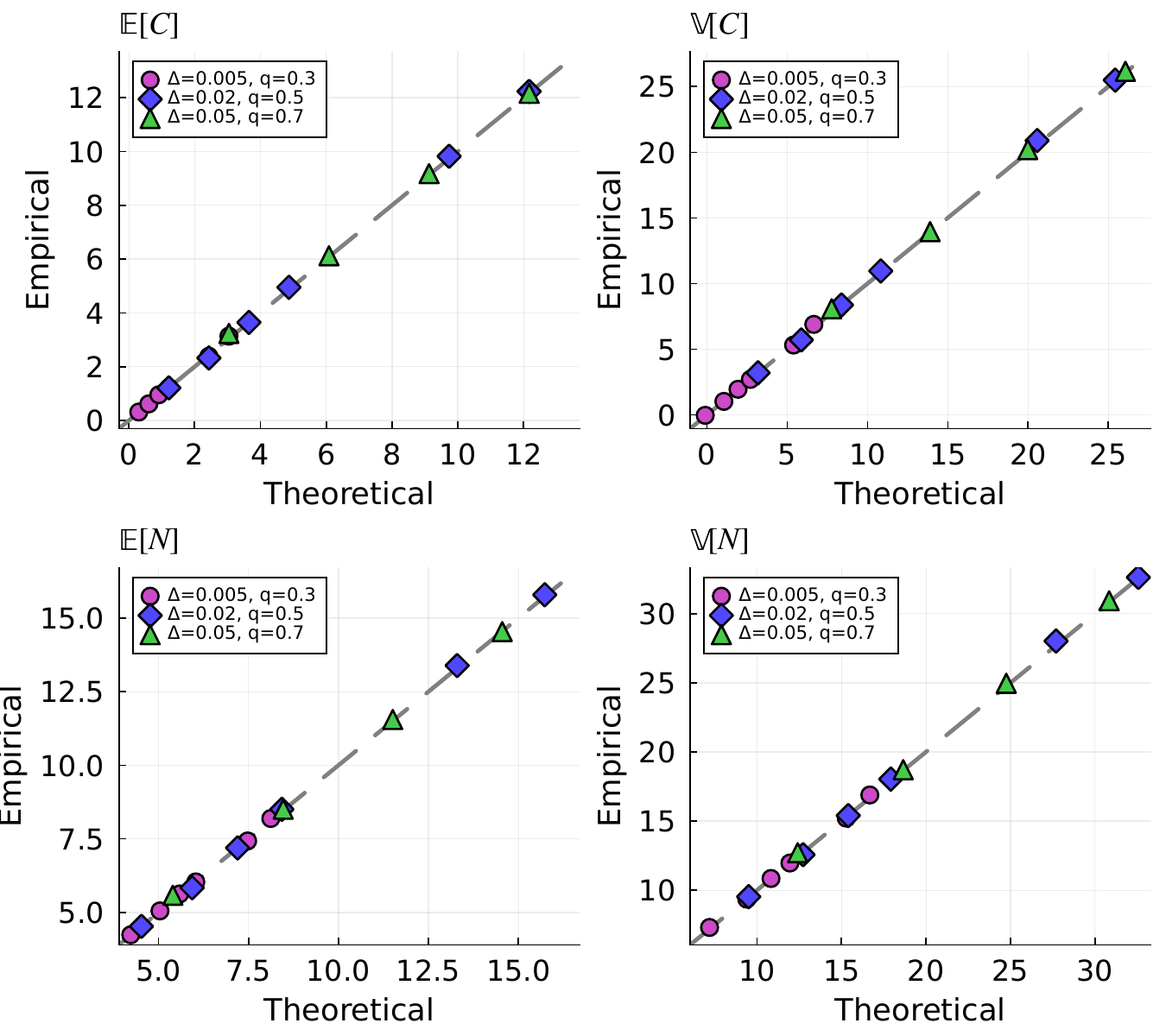}
  \caption{%
    Natural logarithms of the empirical and theoretical unconditional moments. The dashed
    lines indicate equality. Observation times are 5, 10, 15, 20, 40 and 50 years for the
    first two parameter pairs and 5, 10, 15 and 20 years for the third.}
  \label{fig:theoretical_empirical_mean_var}
\end{figure}

Figure~\ref{fig:theoretical_empirical_mean_var} compares \eqref{eq:population-moments},
\eqref{eq:EN-explicit} and \eqref{eq:AN-integral} with estimates from 1000 independent
endpoint pairs per setting, using $\alpha=365/30$ per year. We draw $C(T)$ from
\eqref{eq:binary-geometric-law} and then $N(T)$ from the conditional law in
Proposition~\ref{supp:prop:conditional-decomposition-N} of the supplement. Extinct
populations contribute zeros to both counts. We use denominator 999 for the sample
variances.

Conditioning on a non-empty population changes the moments. For either $V=C(T)$ or $V=N(T)$,
\begin{align*}
  \EE[V\mid C(T)>0]&=\frac{\EE V}{u(T)},\\
  \VV[V\mid C(T)>0]&=\frac{\VV V+(\EE V)^{2}}{u(T)}-\frac{(\EE V)^{2}}{u^{2}(T)}.
\end{align*}

\begin{figure}[!htbp]
  \centering
  \includegraphics[width=0.535\linewidth]{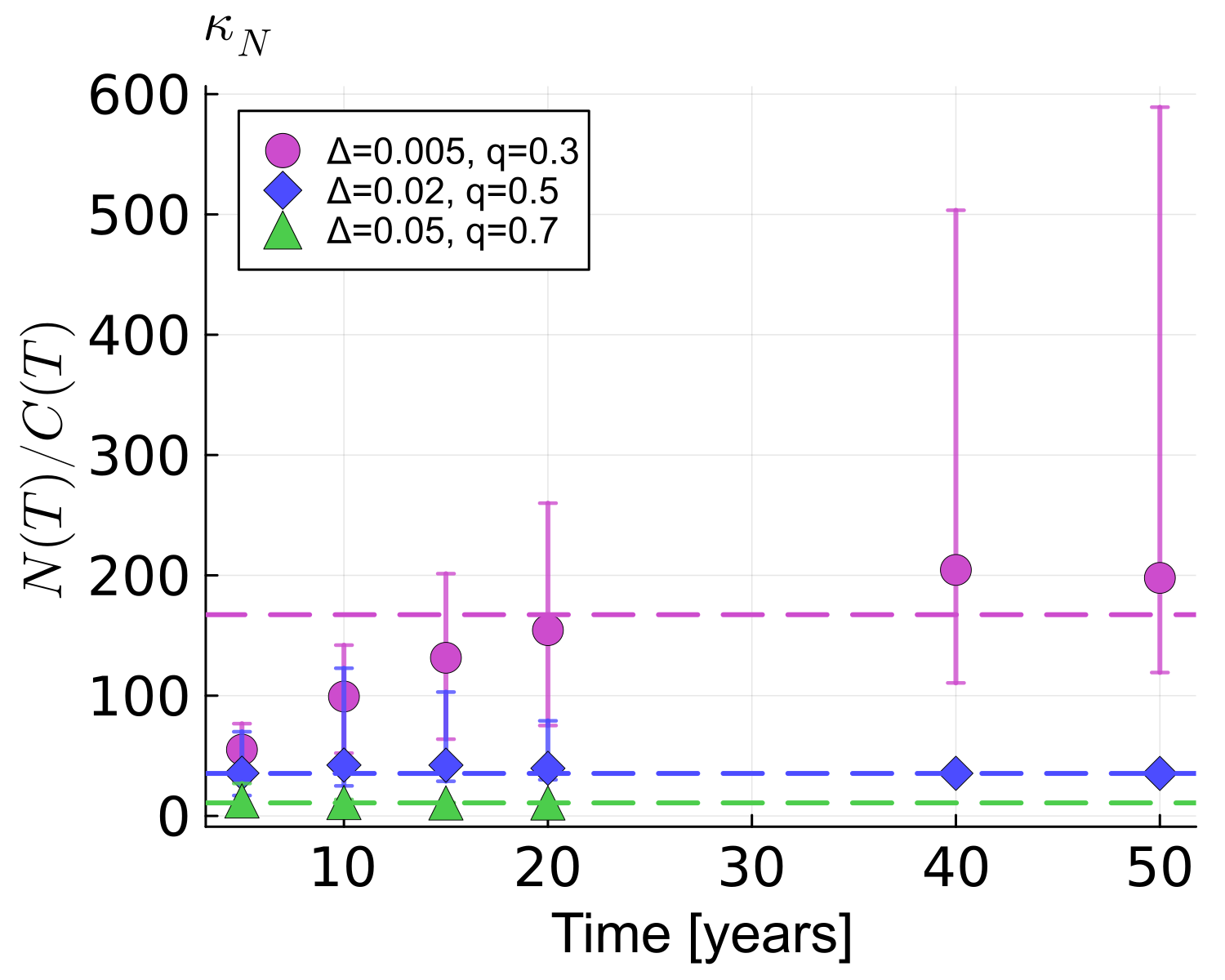}
  \caption{%
    Simulated ratios $N(T)/C(T)$ for $C(T)>0$, with the parameter pairs and times of
    Figure~\ref{fig:theoretical_empirical_mean_var}. Vertical bars show variation across
    trajectories. The dashed lines give the limits $\kappa_N$.}
  \label{fig:K_N_time}
\end{figure}

Figure~\ref{fig:K_N_time} compares $N(T)/C(T)$ on $\{C(T)>0\}$ with the limit $\kappa_N$ on
ultimate survival. Since $\SurvEvent\subseteq\{C(T)>0\}$, the binary survival formula gives
\begin{equation*}
  \left\|\PP(\,\cdot\mid C(T)>0)-\PP(\,\cdot\mid\SurvEvent)\right\|_{\mathrm{TV}}
  =\frac{u(T)-(1-q)}{u(T)}=qe^{-rT}.
\end{equation*}
The induced laws of the ratio are at most this far apart. Its conditional mean can exceed
$\kappa_N$ at finite times. For $(\Delta,q)=(0.005,0.3)$, \eqref{supp:eq:finite-ratio-mean}
in Corollary~\ref{supp:cor:finite-binary-ratio} of the supplement gives about 198 at 40
years and 200 at 50 years, compared with a limit of 167.

\FloatBarrier
\subsection{Fluctuations and population-size stopping}
\begin{figure}[!htbp]
  \centering
  \includegraphics[width=0.52\linewidth]{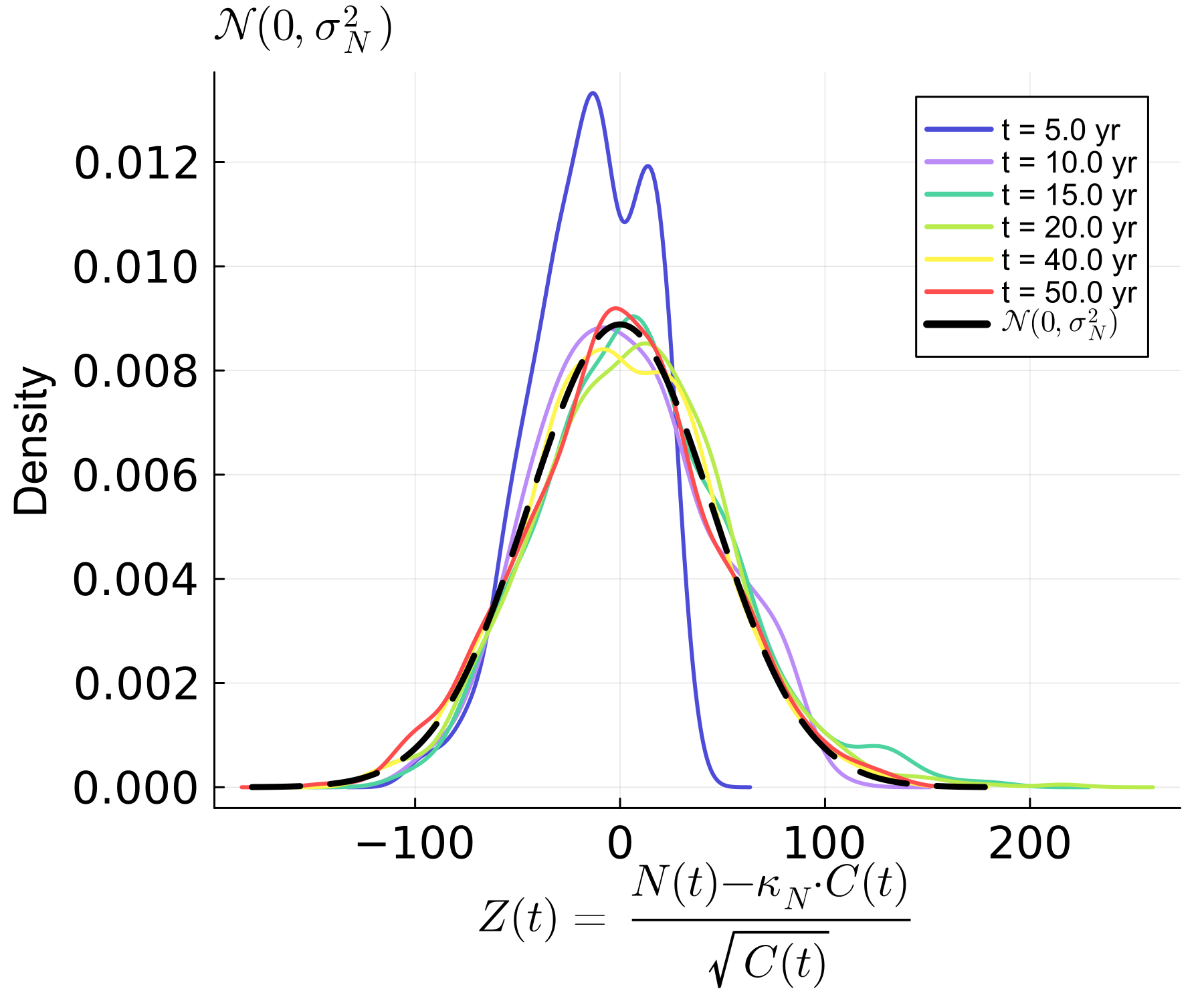}
  \caption{%
    Empirical densities of $Z(t)$ and the limiting $\mathcal N(0,\sigma_N^{2})$ density for
    $\Delta=0.02$, $q=0.3$, at $t=5,10,15,20,40,50$ years.}
  \label{fig:CLT}
\end{figure}

Figure~\ref{fig:CLT} compares kernel density estimates for
$Z(t)=\{N(t)-\kappa_N C(t)\}/\sqrt{C(t)}$ with the Gaussian limit on survival in
Corollary~\ref{cor:coupled-fluctuation}. Equation~\eqref{supp:eq:sigma-N-definition} gives
$\sigma_N\simeq44.9$ for this example. At five years the empirical density is more
concentrated than the limit. Corollary~\ref{supp:cor:finite-binary-fluctuation} of the
supplement gives the exact mean and variance of $Z(t)$ conditional on $C(t)=n$.

\begin{figure}[!htbp]
  \centering
  \includegraphics[width=0.54\linewidth]{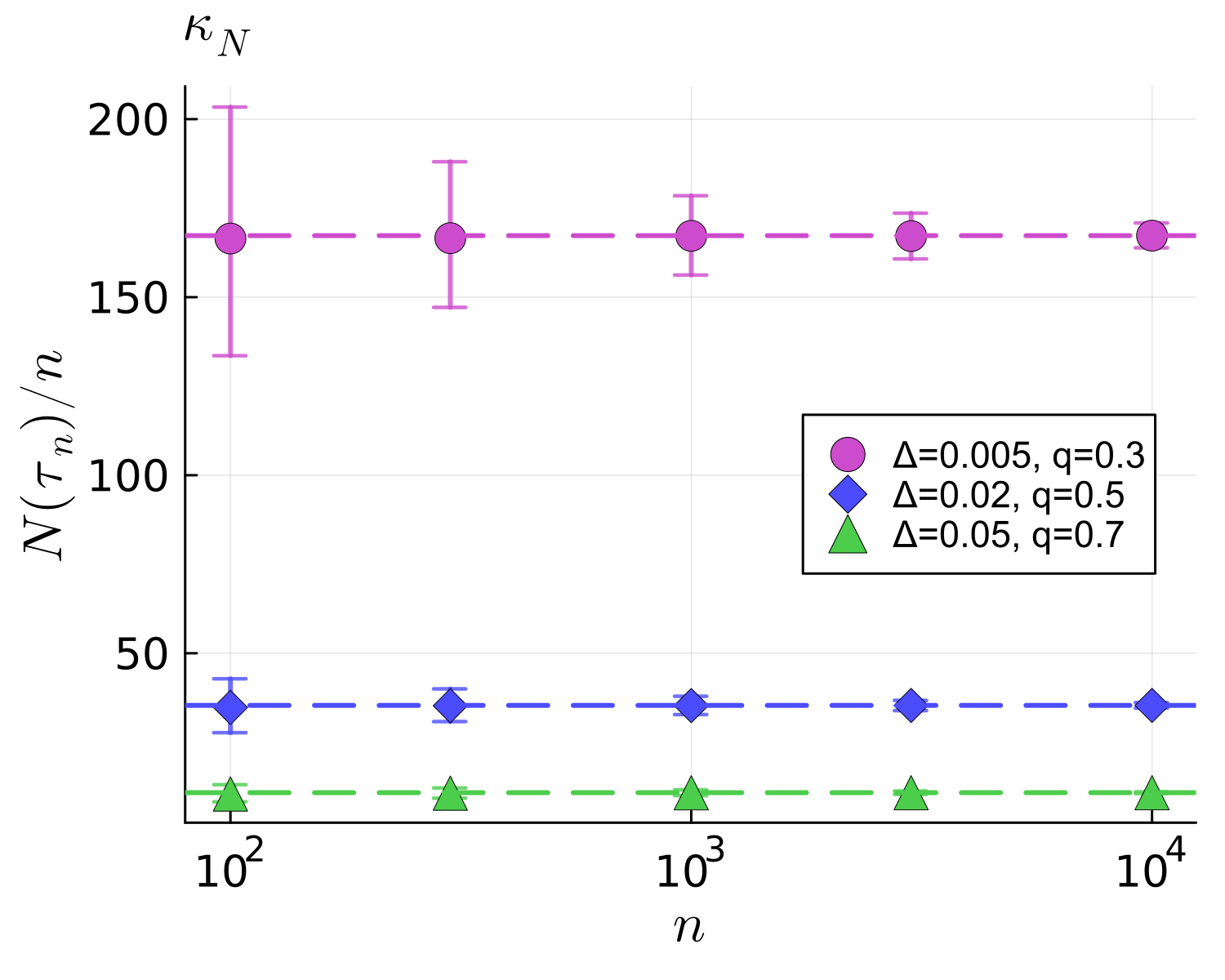}
  \caption{%
    Simulated ratios $N(\tau_n)/n$ for the three principal parameter pairs. Vertical bars
    show variation across trajectories reaching $n$. The dashed lines give the same limits
    as in Figure~\ref{fig:K_N_time}.}
  \label{fig:K_N_threshold}
\end{figure}

Figure~\ref{fig:K_N_threshold} compares storage at thresholds $n=100,300,1000,3000,10000$.
The binary population reaches $n$ without overshoot. A strict rule $C(t)>n$ would stop at
$n+1$. For each parameter pair the ratio $N(\tau_n)/n$ concentrates around the corresponding
limit in \eqref{eq:hitting-time-limits}. By Corollary~\ref{cor:crossing}, the same
first-order comparison applies to the peak up to the crossing.

\FloatBarrier
\subsection{Collisions in a sampled genealogy}
\begin{figure}[!htbp]
  \centering
  \includegraphics[width=0.59\linewidth]{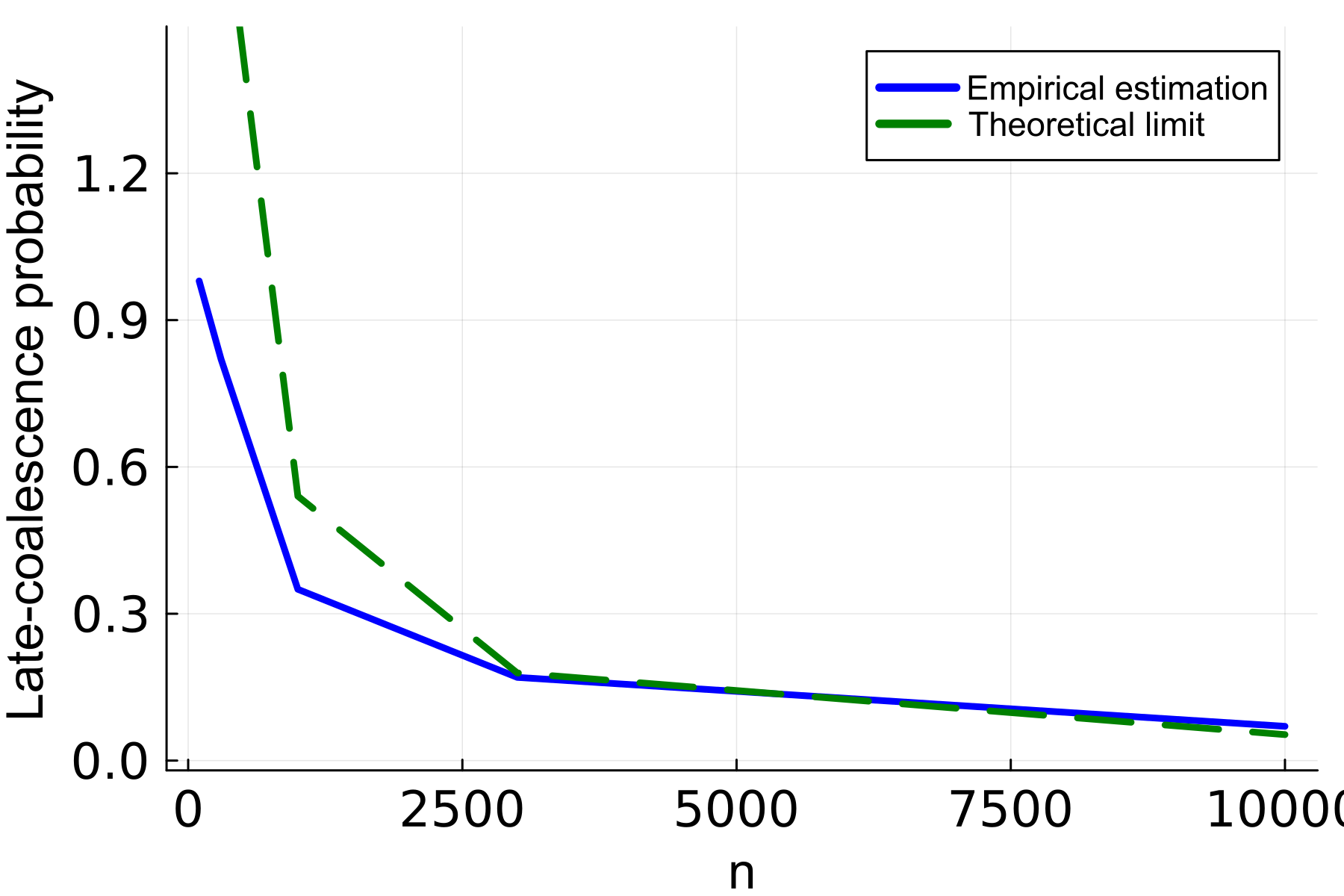}%
  \makebox[0pt][l]{\kern-0.00546\linewidth
    \includegraphics[
      viewport=1305.75 0 1335.75 112.5,clip,width=0.013111\linewidth
    ]{figures/late_coal_probability.png}}
  \caption{%
    Collision frequencies in 100 samples of $K=20$ cells from one genealogy at $T=40$ years,
    with $(\Delta,q)=(0.02,0.3)$, at the thresholds of Figure~\ref{fig:K_N_threshold} (solid
    line). The dashed curve illustrates the $1/n$ dependence in
    \eqref{eq:collision-first-order}. The first-order approximation
    $K(K-1)(1-e^{-rs})/\{(1-q)n\}$ for a delay $s$ can exceed one for small $n$.}
  \label{fig:late_coalescence}
\end{figure}

The frequencies in Figure~\ref{fig:late_coalescence} estimate the collision probability for
a single realised tree, namely one minus \eqref{eq:conditional-exact-collision}.

At $n=3000$ the observed frequency is $0.17$. The bound
$B^{\,\mathrm{bin}}_{3000,20}(0.3)\simeq0.166$ in Theorem~\ref{thm:binary-sharp-collision}
averages over future families. It need not bound the conditional probability on a particular
tree.

\FloatBarrier
\subsection{Sensitivity of ABC to the threshold}
\begin{figure}[!htbp]
  \centering
  \includegraphics[width=\linewidth]{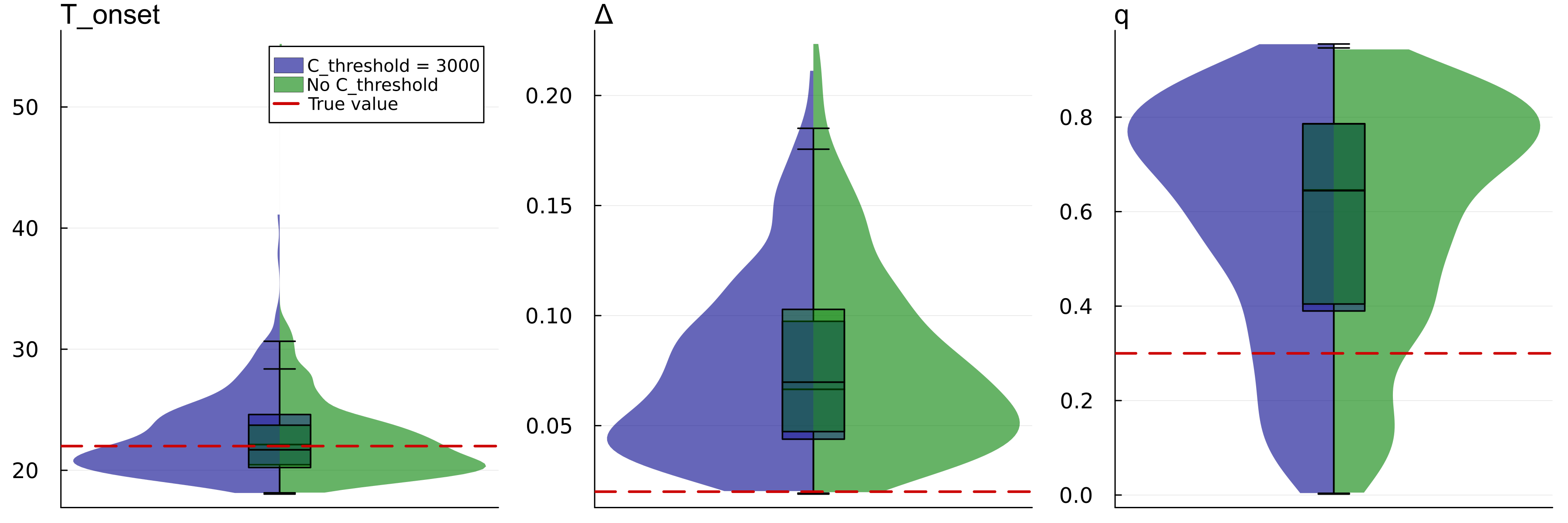}
  \caption{%
    ABC marginal distributions for onset age, growth advantage $\Delta$ and extinction
    probability $q$. Each pair compares a threshold of 3000 cells (left) with the reference
    run (right). Red dashed lines mark the generating values.}
  \label{fig:posterior_ABC}
\end{figure}

Figure~\ref{fig:posterior_ABC} shows the motivating comparison for a single synthetic sample
of $K=20$ cells. Mutation onset at age 22 and sampling at age 60 give 38 years of growth,
with $\Delta=0.02$ and $q=0.3$. The two runs compare a recording threshold of 3000 cells
with the reference labelled \textquotedblleft No $C_{\mathrm{threshold}}$\textquotedblright.
Both use only the LTT discrepancy, with $\epsilon_{\mathrm{LTT}}=28.98$ set at the first
percentile of the distances for $30\,000$ reference particles.
\FloatBarrier
Both runs concentrate near the generating onset age and place appreciable mass above the
generating values of $\Delta$ and $q$. Thus similar marginal distributions under the two
recording rules can coexist with considerable uncertainty about clonal growth.

The tolerance is specific to the original LTT discrepancy and cannot be transferred directly
to the normalised areas in \eqref{eq:area}. Theorem~\ref{thm:ABC-acceptance-error} compares
acceptance probabilities at a common tolerance and also covers joint LTT and CF observations
when the coupling preserves the CF.
\FloatBarrier

\section{Discussion}
\label{sec:discussion}

In the binary stem-cell model, two clones with the same extinction probability $q$ have the
same least threshold for a given sample size and tolerance. Yet their storage requirements
can differ substantially. At fixed $q$ the limiting number of retained vertices per living
cell in \eqref{eq:binary-kappa} grows without bound as the growth advantage $\Delta$
decreases to zero. A slowly growing clone can undergo many divisions in which only one line
survives.

For a sample of 20 cells and a threshold of 3000, the worst conditional risk rises from
$0.190$ at $q=0.40$ to $0.879$ at $q=0.94$ (Table~\ref{tab:design}). The largest $q$ among
the proposals therefore determines a common threshold by
Theorem~\ref{thm:binary-sharp-collision}. To allocate storage one must also specify the
probability of exceeding capacity. With a finite third offspring moment, \eqref{eq:quant}
shows that the correction to the threshold and the allowance for fluctuations of the peak
both enter at order $K$.

This approximation concerns trajectories that reach the threshold. When observation can
occur first, \eqref{eq:calendar} describes the peak up to the earlier date. The same random
variable $W$ appears there and in the limiting sampling error \eqref{eq:TV}. Early growth
affects both how much genealogy is stored and how long the population can grow after
recording ends. These storage limits hold for a fixed offspring law. The uniform expansion
over classes of laws in Section~\ref{supp:sec:uniform-expansion} of the supplement concerns
the sampling risk. Converting a vertex count into bytes or computing time depends on the
implementation.

The distinction between exact dates and integrated discrepancies matters for inference.
Under the assumptions of Theorem~\ref{thm:hidden}, the expected area between the normalised
LTT curves tends to zero even when the probability of losing a split stays positive. For ABC
based on that area, a small perturbation can alter acceptance only near the tolerance
boundary. The probability of falling near this boundary therefore matters alongside the area
bound in Proposition~\ref{prop:area}. When acceptance is rare, a small change in acceptance
probability can affect the normalised posterior appreciably
(Proposition~\ref{prop:ABC-posterior-threshold-error}).

For joint LTT and CF observations, the exact continuation in
Proposition~\ref{prop:exact-binary-continuation} preserves the conditional distribution of
the terminal count after recording ends. Deterministic extrapolation of the population, as
in the motivating implementation, introduces a separate error in the CF observation that the
collision bound does not cover. Coalescence times alone can also inform growth rates
\citep{Johnson_cloneRate_2023,Heinzel_growth_2026}.

For age-dependent reproduction, the residual lifetime of an individual at the crossing
depends on its age. Even conditional on distinct ancestry, a uniform sample at the crossing
can then give the wrong law. An extension would require determining whether the observed
ages suffice to restore the coupling. Differences in reproduction across types raise a
similar question for B-cell repertoires \citep{Hyrien_branching_2024} and cancer evolution
\citep{Bozic_accumulation_2010,Villa_reducing_2025}. For a supercritical multitype
Galton--Watson process, \citet{Krasnowska2026} study the most recent common ancestor of the
entire sample. A collision depends on the most recent split of any pair. Its effect on the
sample law also depends on how descendant counts vary across types.

\medskip
\noindent\textbf{Supplementary material.} The online supplement contains the calculations
for Sections~\ref{sec:first-order}--\ref{sec:hitting-times}, a finer analysis of peak
storage (Section~\ref{supp:sec:local-peak}), uniform estimates for the sampling threshold
(Sections~\ref{supp:sec:sign}--\ref{supp:sec:uniform-expansion}) and further results on the
observation and binary models
(Sections~\ref{supp:sec:observation-details}--\ref{supp:app:binary}).

\medskip
\noindent\textbf{Acknowledgements.} This work was performed using computational resources
from the M\'esocentre computing centre of Universit\'e Paris-Saclay, CentraleSup\'elec and
\'Ecole Normale Sup\'erieure Paris-Saclay, supported by CNRS and R\'egion \^Ile-de-France.

\medskip
\noindent\textbf{Funding information.} Margherita Bruno received support from the
\textit{OI--New Frontiers in Cancer} grant. Gurvan Hermange received support from the Agence
Nationale de la Recherche under grant ANR-23-IAHU-0002.

\medskip
\noindent\textbf{Data and code availability.} Code for the companion model-comparison study
is available at \url{https://github.com/MICS-Lab/Model-comparison-with-phylogenetic-data}.
Further code and data are available from the corresponding author on request.

\medskip
\noindent\textbf{Competing interests.} The authors declare no competing interests.

\medskip
\noindent\textbf{A note on the use of AI.} In revising and extending an earlier draft of
this paper, the authors used ChatGPT (OpenAI, GPT-6.2~Astra and GPT-6.3~Astra, December
2026, \mbox{\url{https://chatgpt.com}}) to assist with proofreading, the exposition and the
literature review.

The authors also used feedback from ChatGPT to check and refine some of the
\mbox{mathematical arguments}. They take full responsibility for the final content of the
paper and its supplementary~material.

\begingroup
  \interlinepenalty=10000

\endgroup

\clearpage
\pagenumbering{arabic}
\renewcommand{\shorttitle}{Retained genealogies \textnormal{---} supplementary material}
\pdfbookmark[0]{Supplementary material}{supplement}

\setcounter{section}{0}
\setcounter{equation}{0}
\setcounter{theorem}{0}
\setcounter{proposition}{0}
\setcounter{lemma}{0}
\setcounter{corollary}{0}
\setcounter{remark}{0}
\setcounter{definition}{0}

\renewcommand{\thesection}{S.\arabic{section}}
\renewcommand{\theequation}{S.\arabic{equation}}
\renewcommand{\thetheorem}{S.\arabic{theorem}}
\renewcommand{\theproposition}{S.\arabic{proposition}}
\renewcommand{\thelemma}{S.\arabic{lemma}}
\renewcommand{\thecorollary}{S.\arabic{corollary}}
\renewcommand{\theremark}{S.\arabic{remark}}
\renewcommand{\thedefinition}{S.\arabic{definition}}

\thispagestyle{plain}
\begin{center}
  {\large\scshape Supplementary material for\par}
  \vspace{5pt}
  {\LARGE\bfseries\papertitle\par}
  \vspace{10pt}
  {\large\scshape\authorline\par}
\end{center}
\noindent We use the notation of the main paper. Numbers without the prefix S refer to its
sections, equations and results. The population and genealogy counts are defined in
\eqref{eq:retained-vertices}. Section~\ref{sec:fluctuations} introduces the centred counts.
Expectations from a single founder are unconditional unless specified otherwise.

\addtocontents{toc}{\protect\setcounter{tocdepth}{1}}
\begingroup
  \makeatletter
  \renewcommand*{\l@section}{\@dottedtocline{1}{0pt}{2.6em}}
  \makeatother
  \tableofcontents
\endgroup

\section{Mixed moments of the two counts}
\label{supp:sec:moment-details}

The two counts in Propositions~\ref{prop:population-moments} and~\ref{prop:EN} share the
same source of growth. Their mixed moment explains why the error $D(t)$ fluctuates on a
smaller scale than either count.

\begin{proposition}
\label{supp:prop:mixed}
With $M(t)=\EE[N(t)]$ as in \eqref{eq:EN-general}, for $t\ge0$,
\begin{equation}
  \label{supp:eq:mixed}
  e^{-rt}\EE[N(t)C(t)]
  =1+\alpha m_1t+\alpha m_{[2]}\int_0^tM(a)\,da .
\end{equation}
For $h\ge0$ we also have
\begin{equation*}
  \EE[D(t) C(t+h)]=e^{rh}\EE[D(t)C(t)],\qquad
  \EE[D(t)W]=e^{-rt}\EE[D(t)C(t)].
\end{equation*}
\end{proposition}

\begin{proof}
Set $M_{NC}(t)=\EE[N(t)C(t)]$. Multiplying \eqref{eq:retained-first-generation} by $C(t)$
gives the root contribution $C(t)$. For a replacement at age $s\le t$, the remaining terms
are $N_i(t-s)C_j(t-s)$ over pairs of children. These have mean $M_{NC}(t-s)$ for $i=j$ and
$M(t-s)e^{r(t-s)}$ otherwise. Thus
\begin{equation*}
  e^{\alpha t}M_{NC}(t)=e^{(\alpha+r)t}
  +\alpha\int_0^t e^{\alpha a}
  \{m_1 M_{NC}(a)+m_{[2]}M(a)e^{ra}\}\,da .
\end{equation*}
The birth bound in Section~\ref{sec:preliminaries} gives local integrability, so the
equation gives continuity and then differentiability. Since $\alpha+r=\alpha m_1$, the
derivative of $e^{-rt}M_{NC}(t)$ is $\alpha m_1+\alpha m_{[2]}M(t)$, proving
\eqref{supp:eq:mixed}. The two remaining assertions follow by conditioning on $\Fil_t$ and
using Proposition~\ref{prop:W-law}.
\end{proof}

Combining \eqref{eq:population-moments} and \eqref{supp:eq:mixed} with the definition of
$d_N$ in \eqref{eq:D-moments} gives
\begin{equation*}
  e^{-rt}\EE[D(t)C(t)]=
  1-\kappa_N+\alpha m_1 t+\alpha m_{[2]}\int_0^t d_N(a)\,da .
\end{equation*}
The right-hand side is $O(1+t)$ since $d_N$ is bounded. In terms of the mixed moment
$M_{NC}$,
\begin{equation*}
  \VV[D(t)]=\VV[N(t)]+\kappa_N^2\VV[C(t)]-2\kappa_N\{M_{NC}(t)-e^{rt}M(t)\}.
\end{equation*}
Equations \eqref{eq:AN-integral}, \eqref{eq:population-moments} and \eqref{supp:eq:mixed}
determine all three terms. Their contributions of order $e^{2rt}$ cancel. For numerical
evaluation at large $t$, the non-negative integral in
Proposition~\ref{prop:reduced-martingale} avoids this subtraction.

\section{The variance coefficient and covariance functions}
\label{supp:sec:kernels}
The variance coefficient in \eqref{eq:sigma-N-general} determines the Gaussian allowance for
peak storage at one threshold. Comparing thresholds on the same trajectory also requires the
positive-lag covariances in Theorem~\ref{thm:retained-node-fluctuation}. We give a pathwise
interpretation at lag zero and reduce the other entries to scalar integrals and differential
equations.

\subsection{Accumulated variance at the observation time}
For each terminal date $t$, \eqref{eq:reduced-bracket} defines a functional of the
historical tree. Its martingale interpretation uses a filtration depending on $t$.

\begin{corollary}
\label{supp:cor:bracket-ratio}
On $\SurvEvent$,
\begin{equation*}
  \frac{\langle M^{(t)}\rangle_t}{C(t)}
  \longrightarrow\sigma_N^2
  \qquad\text{almost surely}.
\end{equation*}
\end{corollary}

\begin{proof}
An individual contributes to the bracket for the part of its lifetime before $t$ provided
that its family is represented at $t$. Thus the bracket is the sum of the marks
\begin{equation*}
  \chi(a)=\1_{\{C(a)>0\}}\int_0^{a\wedge\zeta}v(a-s)\,ds,
  \quad a\ge0,
\end{equation*}
evaluated on the respective descendant trees, with the mark zero at negative ages. Replacing
a count by its left limit in the time integral has no effect. This non-negative c\`adl\`ag
characteristic is bounded by $a\|v\|_\infty$. Since
$\PP(\zeta>s,C(a)>0)=e^{-\alpha s}u(a-s)$ for $0\le s\le a$, Tonelli's theorem gives
\begin{equation*}
  \int_0^\infty e^{-ra}\EE[\chi(a)]\,da
  =\frac{1}{r+\alpha}\int_0^\infty e^{-ry}u(y)v(y)\,dy
  =\frac{\sigma_N^2}{\alpha m_1}.
\end{equation*}
The result follows from \eqref{eq:Nerman-specialization}.
\end{proof}

\subsection{Comparison with central limit theorems for random characteristics}
\label{supp:sec:cmj-comparison}

For bounded offspring the one-time Gaussian mixture for $D$ follows directly from
\citet[Theorem~2.8]{supp-Charmoy_central_2017}. Extend $d_N$ by zero to negative ages. With
the characteristics in \eqref{eq:characteristics}, take
\begin{equation*}
  \chi^\circ(a)=\phi(a)-\kappa_N\psi(a)-d_N(a)
  +\nu\1_{\{\zeta\le a\}}d_N(a-\zeta).
\end{equation*}
The sum of these marks is $D(t)-d_N(t)$, since each non-root term $-d_N(t-\sigma_u)$ cancels
a child contribution in its parent's characteristic. The marks are bounded by
\eqref{eq:D-moments} and the offspring bound. For $0<\varepsilon<1/2$, the expected absolute
contribution from individuals born by $\varepsilon t$, scaled by $e^{-rt/2}$, is
$O(e^{-rt/2+r\varepsilon t})$ by integration of the mean birth rate $\alpha m_1e^{rs}$.
Equations \eqref{eq:D-moments} and \eqref{eq:sigma-N-general} give the scaled variance
limit, and Lemma~\ref{lem:desc-moment} bounds the scaled fourth moment. This verifies the
hypotheses. The discounted integral of the mean active characteristic equals
$1/(\alpha m_1)$, giving the normalisation of $W$ used in the main paper.

The skeleton decomposition also yields the finite-dimensional limits under finite offspring
variance. Conditional on survival, keep the skeleton of individuals with infinite descent
\citep[Chapter~I, Section~12]{supp-Athreya_branching_1972}. At each skeleton parent let
$J_{\rm s}$ count the children with infinite descent and $J_f$ the other children. With
$p=1-q$ their joint law is
\begin{equation*}
  \PP(J_{\rm s}=j,J_f=b\mid\SurvEvent)
  =p_{j+b}\binom{j+b}{j}p^{j-1}q^b,\qquad j\ge1,\quad b\ge0 .
\end{equation*}
The mean of $J_{\rm s}$ is $m_1$ and the lifetime law is unchanged. For $q>0$ attach the
$J_f$ independent finite trees to the parent's life, keeping the child labels. Their
offspring generating function $f(qz)/q$ has mean $f'(q)<1$. If $q=0$ there are no
attachments. For $a\ge0$ use the two individual marks
\begin{equation*}
  \phi_N(a)=1+\1_{\{\zeta\le a\}}\sum_{i=1}^{J_f}N_i(a-\zeta),\qquad
  \phi_C(a)=\1_{\{a<\zeta\}}+\1_{\{\zeta\le a\}}\sum_{i=1}^{J_f}C_i(a-\zeta),
\end{equation*}
with both zero at negative ages. Here the subscripts refer to the attached trees. Summing
the marks on the skeleton recovers $N$ and $C$ exactly. The total progeny $T_i$ of each
attachment has finite second moment by the subcritical first-generation recursion. Each mark
and its total variation are bounded by $2(1+\sum_{i=1}^{J_f}T_i)$, which is square
integrable.

Apply \citet[Theorem~2.8 and Remark~2.14]{supp-Iksanov_asymptotic_2024} to linear
combinations of marks delayed from the latest observation date. The reproduction transform
in \eqref{eq:CMJ-measure} has just one root of $\widehat{\mu}_\xi(z)=1$, namely $r$. The
exponential reproduction age and $\EE[J_{\rm s}^2\mid\SurvEvent]<\infty$ give their
(A1)--(A3). The square-integrable envelope gives (A5)--(A6), and bounded expected total
variation gives their (2.19) for any exponent in $(0,r/2)$. The leading mean coefficients
for $C,N$ under survival are $1/p,\kappa_N/p$, respectively, by
\eqref{eq:population-moments} and \eqref{eq:EN-general}, since the means on extinction are
bounded. Applying the theorem first to $\phi_C$ and comparing with \eqref{eq:W-definition}
identifies the skeleton martingale limit as $pW$. The Cram\'er--Wold argument now gives
stable finite-dimensional convergence. This is the time-shift construction of
\citet[Remark~2.19 and Corollary~2.20]{supp-Iksanov_asymptotic_2024} applied to the two
marks on the skeleton. On extinction both errors eventually vanish. For the multitype theory
see \citet{supp-Kolesko_multitype_2026}. The oscillation estimate in Lemma~\ref{lem:osc} is
the additional step needed to evaluate the process at a range of random crossing dates and
to control the intervening peak.

\subsection{Computing the covariance at a positive lag}
Alongside the generating function $g_t$ in \eqref{eq:population-pgf}, introduce
\begin{equation*}
  A_t(z)=\EE[D(t)z^{C(t)}],\qquad 0\le z\le1.
\end{equation*}
Conditioning on the first replacement gives
\begin{equation}
  \label{supp:eq:mixed-pgf}
  \partial_t A_t(z)
  =\alpha\{[f'(g_t(z))-1]A_t(z)+f(g_t(z))-f(Q(t))\},
  \qquad A_0(z)=(1-\kappa_N)z.
\end{equation}
Indeed, for a replacement at age $s\le t$ the parent contributes one if any child has active
descendants. Its contribution after averaging with the power of $z$ is
$f(g_{t-s}(z))-f(Q(t-s))$. The sum of the child errors contributes
$f'(g_{t-s}(z))A_{t-s}(z)$. Integrating against the exponential density, adding the
no-replacement term and differentiating yields \eqref{supp:eq:mixed-pgf}.

For lag $v\ge0$, set $z=Q(v)$. The entries left implicit in \eqref{eq:window-kernel} are
\begin{align}
  \mathcal K_{11}(v)
  &=\alpha m_1 e^{-rv/2}\int_0^\infty e^{-rt}L_{v,11}(t)\,dt,\label{supp:eq:K11}\\
  \mathcal K_{21}(v)
  &=e^{-rv/2}\left(e^{-rv}\partial_z A_v(1)-d_N(v)
  +\alpha m_1\int_0^\infty e^{-rt}z g_t'(z)\,dt-z\right),\label{supp:eq:K21}
\end{align}
where the root contribution $R_v$ and the contribution from distinct children give
\begin{align*}
  R_v(t)&=d_N(t+v)-u(t+v)-\kappa_N e^{-\alpha t}\{d_N(v)-u(v)\}+d_N(t)-A_t(z),\\
  L_{v,11}(t)&=R_v(t)+\alpha m_{[2]}\int_0^t e^{-\alpha s}d_N(t-s)d_N(t+v-s)\,ds .
\end{align*}
To check \eqref{supp:eq:K11}, let $\xi(t)=\1_{\{C(t)>0\}}-\kappa_N\1_{\{\zeta>t\}}$. The
root terms in \eqref{eq:kernel-resolvent} are
\begin{equation*}
  R_v(t)=\EE[\xi(t)D(t+v)+D(t)\xi(t+v)-\xi(t)\xi(t+v)].
\end{equation*}
Use $\PP(C(t+v)=0\mid\Fil_t)=z^{C(t)}$ and restart at $t$ on $\{\zeta>t\}$ to obtain the
stated expression.

For \eqref{supp:eq:K21}, restart the families at $t$ as in
\eqref{eq:early-cut-decomposition}. In $\EE[U(t)D(t+v)\mid\Fil_t]$ the new families
contribute
\begin{equation*}
  C(t)\EE[(W-1)D(v)]
  =C(t)\{e^{-rv}\partial_z A_v(1)-d_N(v)\},
\end{equation*}
using $\EE[W\mid\Fil_v]=e^{-rv}C(v)$. The derivative $\partial_z A_v(1)=\EE[D(v)C(v)]$ can
be computed from Proposition~\ref{supp:prop:mixed}. Each inactive ancestor with $d$ active
descendants at $t$ contributes $d z^d$. Indeed, the sum of $W_{t,i}-1$ over its descendants
is conditionally centred and equals $-d$ when all $d$ families die out by $t+v$. Apply the
mean identity in Lemma~\ref{lem:desc-moment} to the bounded mark $C(a)z^{C(a)}$ at age $a$.
Subtract $z C(t)$ for the current leaves. Dividing the expectation by $e^{rt+rv/2}$ gives
\eqref{supp:eq:K21} in the limit.

For example, if $p_0=0$ and the offspring law is nonconstant, $D$ is a martingale and $z=0$.
At a replacement its jump is $(m_1-\nu)/(m_1-1)$. Taking the expected covariation with
$e^{-rt}C(t)$ gives
\begin{equation*}
  \EE[(W-1)D(v)]
  =\alpha\int_0^v e^{-rt}\EE[C(t)]
  \frac{\EE[(\nu-1)(m_1-\nu)]}{m_1-1}\,dt
  =-\frac{\alpha v\VV[\nu]}{m_1-1}.
\end{equation*}
Hence $\mathcal K_{21}(v)<0$ for $v>0$, whereas $\mathcal K_{12}(v)=0$. In
Theorem~\ref{thm:functional} the passage-time and storage errors are independent at a common
level, but the earlier passage-time error can be correlated with the later storage error.

\section{Convergence of moments at a crossing}
\label{supp:sec:stopped-moments}
A late crossing can involve an unusually large tree. To pass from
Corollary~\ref{cor:crossing} to moments we bound this contribution by restarting at a
smaller population level.

\begin{proposition}
\label{supp:prop:stopped-moments}
Assume $\EE[\nu^4]<\infty$ and let $A_n=N(\tau_n)$ or $P_n$. Then
\begin{equation}
  \label{supp:eq:stopped-four}
  \EE\bigl[|A_n-\kappa_N n|^4\1_{\{\tau_n<\infty\}}\bigr]=O(n^2),
\end{equation}
with the integrand taken as zero on a missed crossing. Conditional on either $\SurvEvent$ or
$\{\tau_n<\infty\}$, the mean and variance of $A_n$ are $\kappa_N n+o(\sqrt n)$ and
$n\sigma_N^2+o(n)$, respectively.
\end{proposition}

\begin{proof}
Enumerate the successive offspring numbers in replacement order, extending them
independently after extinction. These are independent with the law of $\nu$, since the
individual chosen at each event is uniform among the active individuals and its offspring
have yet to be revealed. Let $T_j$ count replacements through the first crossing of $j$ or
absorption at zero, whichever occurs first. For integers $h\ge2j/(m_1-1)$,
\begin{equation*}
  \PP(T_j>h)\le\PP\left(\sum_{i=1}^h(\nu_i-1)<j\right)\le e^{-c_0 h}
\end{equation*}
for some $c_0>0$ by the exponential Markov inequality, since the increments have positive
mean and are bounded below. Thus $\|T_j\|_p=O(j)$ for each fixed $p\ge1$. Write $O_j=V_j-j$
on a hit and zero otherwise. Then
\begin{equation*}
  \EE[O_j^4]\le\EE\sum_{i=1}^{T_j}\nu_i^4=\EE[T_j]\EE[\nu^4]=O(j).
\end{equation*}
The number born by this exit is at most $T_j+j+O_j$, since each replacement removes one
active individual. In particular we need no upper bound on the last offspring number.

Cut at $\ell=\lfloor\sqrt n\rfloor$. On a hit of $\ell$ put $m=V_\ell$. When $m\ge n$ both
crossings coincide and $P_n\le T_\ell+m$. On this event $n\le m=\ell+O_\ell$, so the fourth
moment contribution in \eqref{supp:eq:stopped-four} is $O(\ell^4)$. Suppose $m<n$ and put
$a=r^{-1}\log(2n/m)$. Given $\Fil_{\tau_\ell}$ restart $m$ independent families under the
original law. Let $Z(v)$ and $B_Z(v)$ sum their errors $D(v)$ and drifts $B_D(v)$ from
\eqref{eq:forward-drift}. In the next two displays the norms and means are conditional on
this history and a bar denotes subtraction of the mean. Expanding fourth moments of
independent centred sums and applying Lemma~\ref{lem:desc-moment} gives
\begin{equation*}
  \|\overline Z(v)\|_4+\|\overline B_Z(v)\|_4\le B\sqrt{m e^{rv}}.
\end{equation*}
Since $\overline Z(0)=0$, subtracting the integrated centred drift from $\overline Z$ gives
a martingale. Doob's and Minkowski's inequalities yield
\begin{equation*}
  \left\|\sup_{0\le v\le a}|\overline Z(v)|\right\|_4
  \le B\left\{\|\overline Z(a)\|_4+\int_0^a\|\overline B_Z(v)\|_4\,dv\right\}
  \le B\sqrt{m e^{ra}}=O(\sqrt n).
\end{equation*}
The mean $m d_N(v)$ is bounded in absolute value by $Bm$. On $\tau_n\le\tau_\ell+a<\infty$
we have
\begin{equation*}
  |A_n-\kappa_N n|\le\sup_{0\le v\le a}|\overline Z(v)|+Bm+T_\ell+m+\kappa_N O_n .
\end{equation*}
Indeed, the pre-cut genealogy contributes at most $T_\ell+m$ vertices by
\eqref{eq:early-cut-decomposition}, $C\le n+O_n$ throughout recording and
$P_n\ge N(\tau_n)$. Each term on the right contributes at most $O(n^2)$ to the fourth
moment, using $\EE[m^4\1_{\{\tau_\ell<\infty\}}]=O(\ell^4)$.

On $\tau_\ell+a<\tau_n<\infty$ the restarted population at age $a$ is less than $n$, half
its conditional mean. By \eqref{eq:lower-tail} this has probability at most
$e^{-\ell/(8\Gamma)}$. Use $P_n\le T_n+n+O_n$. By Cauchy--Schwarz the contribution of
$(T_n+n)^4$ on these late hits is $O(n^4 e^{-\ell/(16\Gamma)})$, while $\EE[O_n^4]=O(n)$.
Both conditioning events have probability at least $1-q$. Uniform integrability of the
squares of the normalised errors now gives the moment limits.
\end{proof}

The fourth moment assumption is necessary for \eqref{supp:eq:stopped-four}. If the first
replacement gives $\nu\ge n$, both counts equal $1+\nu$ at the crossing. An infinite fourth
moment therefore makes the left-hand side infinite for every $n$.

\section{The overshoot and the excess of the peak over the terminal count}
\label{supp:sec:local-peak}
At the scale of a single vertex, the storage needed at the crossing can differ from peak
storage. If $p_0=0$ no vertex is ever deleted and $P_n=N(\tau_n)$. Even then the overshoot
need not converge, as deterministic reproduction with three children shows. For $p_0>0$ the
two integer errors have a joint limit described by the last few replacements in reverse
order.

\subsection{The limiting walk}
Put $\mu_*=m_1-1$ and let $\boldsymbol\nu=(\nu_i)_{i\ge1}$ be a sequence of independent
offspring counts with law $(p_j)$ under $\PP$. Set $S_0=0$ and $S_j=\sum_{i=1}^j(\nu_i-1)$.
For integers $o\ge0$ define
\begin{equation}
  \label{supp:eq:reversed-law}
  \mathbb Q(\{o\},d\boldsymbol\nu)
  =\mu_*^{-1}\1_{\{S_j>o\ \text{for all }j\ge1\}}\PP(d\boldsymbol\nu).
\end{equation}
The strict inequality reflects the first crossing rule. Independently of this pair take
independent, identically distributed positive integer marks $H_i^*$ with tails
\begin{equation}
  \label{supp:eq:cut-tail}
  \pi_h=\PP(H_i^*\ge h)=
  \alpha m_1\int_0^\infty e^{-ra}
  \PP(C(a)=1,G_a=h-1)\,da,\qquad h\ge1,
\end{equation}
where $G_a$ is as in \eqref{eq:unique-depth}. We continue to write $\mathbb Q$ for the
extension by these marks.

\begin{proposition}
\label{supp:prop:local-peak}
Suppose $p_0>0$. Equations \eqref{supp:eq:reversed-law} and \eqref{supp:eq:cut-tail} define
probability laws. On survival,
\begin{equation}
  \label{supp:eq:local-limit}
  (V_n-n,P_n-N(\tau_n))
  \xrightarrow{\mathrm{st}}
  \left(o,\sup_{j\ge0}\left\{-\sum_{i=1}^j
  (\nu_i-\1_{\{\nu_i=0\}}H_i^*)\right\}\right)
\end{equation}
with the law on the right given by $\mathbb Q$. The second coordinate of the limit has
positive mass at zero, unbounded support and an exponentially decreasing upper bound on its
tail. This convergence holds jointly with \eqref{eq:crossing}, the limiting pair being
independent of the Gaussian vector and of the original history. The distributional limit in
\eqref{supp:eq:local-limit} is unchanged under conditioning on $\tau_n<\infty$.
\end{proposition}

\subsection{Distribution of the terminal replacements}
We prove Proposition~\ref{supp:prop:local-peak} by first computing the law of a fixed block
of offspring at the end of recording. Under the unrestricted walk let
$R(x)=\sum_{j\ge0}\PP(S_j=x)$ for integer $x$. Positive drift and the exponential bound for
the lower tail give $R(0)<\infty$. The strong Markov property gives $R(x)\le R(0)$ and
$R(-d)=q^d R(0)$ for $d\ge0$, since downward steps have size one and the probability of
absorption from $d$ individuals is $q^d$.

The step distribution has positive mean $\mu_*$ and its support has greatest common divisor
one, since the step $-1$ has probability $p_0>0$. The lattice renewal theorem of
\citet{supp-ChungWolfowitz1952}, also given in \citet[Theorem~1]{supp-Blackwell1953},
therefore yields $R(x)\to1/\mu_*$ as $x\to+\infty$.

From $M$ initial individuals, $1\le M<n$, let $a_{M,n}$ be the probability of reaching zero
before crossing $n$. Before either exit the expected number of visits to $n-d$ for
$1\le d<n$ equals
\begin{equation}
  \label{supp:eq:killed-visits}
  R(n-d-M)-a_{M,n}R(n-d)
  -q^d\{R(n-M)-a_{M,n}R(n)\}.
\end{equation}
To check this, subtract from the unrestricted visits the expected visits from each exit
position onwards. For an upper exit at $n+o$, $R(-d-o)=q^dR(-o)$. Hence its contribution,
averaged over upper exits, is $q^d$ times the upper exit contribution at $n$, where there
are no visits before exit. This gives the last term of \eqref{supp:eq:killed-visits}.

Take a prescribed block of $j$ offspring numbers in reverse order ending in overshoot $o$.
Let $S_i$ now be the partial sums associated with that block. All earlier positions in it
are below $n$ exactly when $\min_{1\le i\le j}S_i>o$. They are positive for large $n$. For
an allowed block the distance from $n$ at its beginning is $d=S_j-o$. The probability of
this terminal block and overshoot, conditional on crossing, is its unrestricted product
probability multiplied by \eqref{supp:eq:killed-visits} divided by $1-a_{M,n}$. Indeed, each
visit to $n-d$ gives one opportunity to realise the prescribed block, and at most one can
succeed.

As $n-M\to\infty$, the factor tends to $(1-q^d)/\mu_*$ by \eqref{supp:eq:killed-visits},
since $1-a_{M,n}\ge1-q^M\ge1-q$. This covers $M=1$ and holds uniformly for
\begin{equation}
  \label{supp:eq:short-cut}
  j_n=n-\lfloor\sqrt n\rfloor,\qquad j_n\le M\le n-\tfrac12\sqrt n .
\end{equation}
Starting the unrestricted reversed walk at $S_j$, the probability of staying strictly above
$o$ thereafter is $1-q^d$. Thus the limit on each fixed block is precisely
\eqref{supp:eq:reversed-law}. For fixed $j$, the block probabilities are dominated by their
product probabilities times $R(0)/(1-q)$, with at most $\nu_1$ possible overshoots per
block. This bound is summable. The probability of crossing in fewer than $j$ steps tends to
zero uniformly as $n-M\to\infty$. Dominated convergence therefore proves normalisation and
convergence in total variation of every fixed block together with the overshoot.

\subsection{Deletion lengths and the location of the peak}
Order active leaves by increasing deletion length, breaking ties by genealogical label.
Memorylessness allows the next leaf to be chosen using an independent uniform variable at
each replacement. Take these variables independent of both offspring counts and the
exponentials generating the waiting times. The crossing index depends on the offspring
counts alone.

Immediately before a replacement, leaves with $H_t(\ell)\ge h$ correspond bijectively to
vertices that have just one active descendant, at relative depth $h-1$. By
\eqref{eq:Nerman-specialization} the empirical proportion converges almost surely on
survival to $\pi_h$, also along left limits at replacement times. For $\theta$ chosen as in
the derivation of \eqref{eq:pendant}, the same ratio theorem applies to the exponential mark
there. Its discounted supremum is bounded by $e^\theta\sup_u e^{\theta|u|-r\sigma_u/2}$,
where $|u|$ is the generation. The fourth moment of the latter supremum is bounded by
\begin{equation*}
  \EE\sum_u e^{4\theta|u|-2r\sigma_u}
  =\sum_{i\ge0}\{e^{4\theta}\widehat{\mu}_\xi(2r)\}^i<\infty .
\end{equation*}
Here the sum runs over the entire tree. In particular $\pi_1=1$, the tails decrease, and
$\sum_h\pi_h=\kappa_1$ by summation in \eqref{supp:eq:cut-tail}. The empirical tails are
eventually bounded by $B e^{-\theta h}$ for all $h$, with deterministic $B$.

Use the selection uniforms in a fixed terminal block to draw quantiles of the limiting
deletion law. The probability of changing any selected length tends to zero on survival.
Indeed, the last finitely many replacement times tend to infinity and their selection
uniforms remain independent uniforms given the offspring sequence. Truncate at a fixed
length and exclude small neighbourhoods of the finitely many limiting quantile boundaries.
Empirical convergence gives agreement elsewhere, and the discarded probabilities can be made
arbitrarily small.

For a bound independent of the block length, take the decreasing tails
\begin{equation*}
  \widehat{\pi}_h=\min\{1,\pi_h+\eta,B e^{-\theta h}\},\qquad h\ge1 .
\end{equation*}
For any $\eta>0$ these eventually dominate the empirical tails almost surely on survival.
Only finitely many indices have $B e^{-\theta h}>\eta$. By dominated convergence
$\sum_h\widehat{\pi}_h\to\kappa_1$ as $\eta\downarrow0$. Since
$m_1-p_0\kappa_1=\mu_*\kappa_N>0$, choose $\eta$ so that a variable $\widehat{H}$ with these
tails satisfies $p_0\EE[\widehat{H}]<m_1$.

Using the same uniforms to form independent copies $\widehat{H}_i$, the forward increments
of the retained count therefore eventually dominate
$L_i=\nu_i-\1_{\{\nu_i=0\}}\widehat{H}_i$.
Under the unrestricted law these variables are independent with positive mean and
$\gamma=\EE[e^{-\lambda L_i}]<1$ for some $\lambda>0$. The unconditional probability of a
hit at $n$ with the last $j$ increments of this comparison walk summing to at most zero is
bounded by
\begin{equation*}
  R(0)\EE\left[\nu_1\1_{\{\sum_{i=1}^j L_i\le0\}}\right]
  \le R(0)\EE[\nu_1 e^{-\lambda L_1}]\gamma^{j-1} .
\end{equation*}
Indeed, index the block in reverse order. There are at most $\nu_1$ possible overshoots, and
each determines the starting population of the block. The expected number of earlier visits
to that population can be bounded by unrestricted visits, independently of the following
block. This estimate is made before any restriction to paths on which domination holds.

On survival discard the event that domination fails after a deterministic index $i_0$, with
probability tending to zero as $i_0\to\infty$. The peak before $i_0$ is eventually less than
$N(\tau_n)$ by Proposition~\ref{prop:hitting-time-active}. For later peaks, sum the
preceding bound over $j$ beyond a fixed truncation level. Thus the number of steps needed to
recover the peak from the endpoint is tight. The walk in \eqref{supp:eq:local-limit} also
has strictly positive limiting mean increment before the minus sign, by the strong law and
absolute continuity in \eqref{supp:eq:reversed-law}. Since $P_n-N(\tau_n)$ is the maximum of
the negatives of the reversed partial sums of the actual increments, finite-block
convergence and truncation give the distributional limit in \eqref{supp:eq:local-limit}.

\subsection{Independence of the local and Gaussian limits}
Stop first at $j_n$ in \eqref{supp:eq:short-cut}. By Theorem~\ref{thm:functional} and
continuity of the limiting paths, the first two coordinates of \eqref{eq:crossing} may both
be replaced by
\begin{equation*}
  \frac{N(\tau_{j_n})-\kappa_N j_n}{\sqrt{j_n}}
\end{equation*}
with error tending to zero in probability on survival. Approximate a bounded history test
$Y$ in $L^1$ by $\EE[Y\mid\Fil_{\tau_{j_n}}]$. This follows by first approximating $Y$ with
$\EE[Y\mid\Fil_t]$ for fixed large $t$, then using $\tau_{j_n}\uparrow\infty$ almost surely.
For bounded tests we may replace survival by a finite crossing of $j_n$ at cost
$O(q^{j_n})$, assigning arbitrary values to local statistics if $n$ is missed.

Conditional on a finite crossing of $j_n$, the event $V_{j_n}\le n-\sqrt n/2$ has
probability tending to one by Proposition~\ref{prop:hitting-time-active}. On this event
condition on $\Fil_{\tau_{j_n}}$ and take $M=V_{j_n}$ in \eqref{supp:eq:short-cut}. For each
fixed block, the conditional probability of its occurrence converges uniformly in $M$ to its
probability under \eqref{supp:eq:reversed-law}, and the probability of missing $n$ is at
most $q^M$. With probability tending to one the terminal block of fixed length $j$ lies
wholly after the cut. On this event the uniforms used for its limiting marks have their
product law given the early history and the subsequent offspring sequence. Factoring
conditional expectations for each such block and then removing the truncation proves
independence from the Gaussian count and stability relative to the history.

Finally, given $\Fil_{\tau_n}$ on a hit, the future-family identity \eqref{eq:future-W}
gives
\begin{equation*}
  \sqrt n\left(\frac{e^{r\tau_n}W}n-1\right)
  =\frac{1}{\sqrt n}\sum_{i=1}^{V_n}(W_{\tau_n,i}-1)
  +\frac{V_n-n}{\sqrt n}.
\end{equation*}
Its conditional characteristic function converges in probability on survival to that of $G$
by the independent central limit theorem and $(V_n-n)/\sqrt n\to0$. Both local statistics
are measurable at $\tau_n$, as are the two count errors. Using the approximated history test
again, changing back to survival and expanding the logarithm at one gives the last Gaussian
coordinate independently of the others. Equation \eqref{eq:hitting-conditioned} transfers
the local distributional assertion to conditioning on a finite crossing.

\subsection{The scale of the peak excess}
Denote the supremum in \eqref{supp:eq:local-limit} by $E^*$ and the increments before the
minus sign by $L_i^*$. Under the product law of offspring and independent marks these
increments are independent and have mean $\mu_*\kappa_N>0$. Extracting a coefficient in
\eqref{eq:unique-depth} and using $f'(Q(a))\le f'(q)$ gives
\begin{equation*}
  0<\pi_h\le \alpha m_1\int_0^\infty e^{-\alpha m_1a}
  \frac{(\alpha a f'(q))^{h-1}}{(h-1)!}\,da
  =\left(\frac{f'(q)}{m_1}\right)^{h-1}.
\end{equation*}
Strict positivity follows from $f'(Q(a))>0$ for $a>0$. Thus
$\gamma_*=\EE[\exp(-\lambda L_1^*)]<1$ for some $\lambda>0$. Summing over at most $\nu_1$
overshoots in \eqref{supp:eq:reversed-law} and over the possible lengths of the reversed
block gives
\begin{equation*}
  \mathbb Q(E^*\ge x)\le \frac{\EE[\nu_1 e^{-\lambda L_1^*}]}{\mu_*(1-\gamma_*)}\,e^{-\lambda x},
  \qquad x>0.
\end{equation*}
Choose $d\ge2$ with $p_d>0$ and take $o=0$. The initial block $(d,d,0)$ has positive
probability under \eqref{supp:eq:reversed-law}, since the last partial sum is $2d-3>0$ and
the chance of avoiding zero thereafter is $1-q^{2d-3}$. On this block $E^*\ge H_3^*-2d$,
proving unboundedness. Conversely, sufficiently many consecutive offspring counts equal to
$d$ give both $S_j$ and $\sum_{i\le j}L_i^*$ an arbitrarily large positive starting value
for the remaining walk. Under the product law both future walks have almost surely finite
infima by positive drift. Thus for a sufficiently long run there is positive probability
that both walks stay strictly positive for all $j\ge1$. By \eqref{supp:eq:reversed-law} this
gives $\mathbb Q(E^*=0)>0$, completing the proof of Proposition~\ref{supp:prop:local-peak}.

\section{Comparisons of sampling probabilities}
\label{supp:sec:sign}

\subsection{Sampling from distinct parents}
\label{supp:sec:three-children}

The pair bound in Proposition~\ref{prop:threshold} gives the distinct-parent limit and rate
in the multitype setting of \citet{supp-Contador2025}, including the single-type case in
\citet{supp-Maki1989}. Let $Z_j$ denote the total size of generation $j$ and $Y\ge1$ a
parent's total offspring. With $i$ indexing the parental type, put
$M_2=\max_i\EE_i[(Y)_2]<\infty$ and $h=\max_i\EE_i[1/Y]<1$. Let $\mathcal D_j$ be the event
that a sample of size $r_j\ge2$ exists and has distinct parents. Given $Z_{j-1}=k\ge r_j$,
each parental type contributes at most $M_2$ in expectation per parent to the number of
ordered sibling pairs. Since $Z_j\ge k$,
\begin{equation*}
  \PP(\mathcal D_j^{\,c}\mid Z_{j-1}=k)\le\binom{r_j}{2}\frac{M_2}{k-1}.
\end{equation*}
Thus $\min\{1,C r_j^2/k\}$ is an upper bound for every $k\ge1$ with $C=\max\{1,M_2\}$. Under
the positive regularity and moment assumptions of \citet{supp-Contador2025}, $Z_j/\rho^j$
converges almost surely to a positive limit, with $\rho$ the population growth factor. If
$r_j^2\rho^{-j}\to0$, bounded convergence gives $\PP(\mathcal D_j)\to1$. For the rate, let
$Y_\ell$ be the offspring count of parent $\ell$. Cauchy--Schwarz gives
$1/Z_j\le k^{-2}\sum_{\ell=1}^k 1/Y_\ell$. Iteration from fixed $Z_0$ yields
$\EE[1/Z_{j-1}]\le h^{j-1}/Z_0$, whence
\begin{equation*}
  \PP(\mathcal D_j^{\,c})\le C r_j^2 h^{j-1}/Z_0,\qquad
  \rho^{\eta j}r_j^{-2}\PP(\mathcal D_j^{\,c})\to0\quad(0<\eta<-\log_\rho h).
\end{equation*}
For the comparison in Remark~\ref{rem:families}, fix the sample size at three. Put
$G(z)=(2z+z^2+7z^3)/10$, $v(z)=G^{1/3}(z)$ and $G_0(z)=z^3$. Let $P_k(G)$ be the probability
of distinct parents under $G$ with $k\ge3$ parents. In \eqref{eq:pgf-exact-collision}
substitute $u=v(z)$ for $G$ and $u=z$ for $G_0$. With $z=v^{-1}(u)$ in the integrand, we
obtain
\begin{equation*}
  \frac{2\{P_k(G)-P_k(G_0)\}}{27(k)_3}
  =\int_0^1 u^{3(k-1)}\left\{(1-z)^2(v')^2(z)-(1-u)^2\right\}\,du .
\end{equation*}
At zero the integrand is $O(u^{3k-7})$. Its sign is that of $A(z)=(1-z)v'(z)+v(z)-1$. Since
\begin{equation*}
  450v^5(z) A'(z)=(1-z)(41z^2-2z-4),
\end{equation*}
$A$ first decreases and then increases, with $A(0+)=+\infty$ and $A(1)=0$. Thus the
integrand changes sign just once, from positive to negative, say at $u_0$. The integral for
$k=3$ is negative by Remark~\ref{rem:families}. For $k>3$, replacing the extra factor
$u^{3(k-3)}$ by $u_0^{3(k-3)}$ increases the integral and leaves a strictly negative upper
bound. This proves the claim.

\subsection{Maximisation over the remaining duration}

The proof of Theorem~\ref{thm:optimization} first requires a sufficiently large $K$, then an
estimate uniform in $k\ge n$. Increasing $n$ at fixed $K$ can help only with the second
step. We retain the notation of Section~\ref{sec:families}, in particular
$\lambda_q,\rho_0,B$ from that proof, and put $L_q=-\log q$ for $0<q<1$.

\begin{proposition}
\label{supp:prop:finite-opt}
For $0<q<1$ and fixed $n\ge K\ge2$ the conclusion \eqref{eq:optimization} holds if
\begin{align*}
  B(q+aK)&\le aK^2,\qquad nL_q\ge1+\rho_0,\\
  K(K-1)(q^{-n}-1)&\ge a(n+1+2bK)n^{\rho_0}.
\end{align*}
\end{proposition}

\begin{proof}
The first inequality is equivalent to $(a/q)(1-B/K)-B/K^2\ge0$. This gives $v_s\le v_\infty$
when $ke^{-\lambda_q s}\le1$. In the complementary range it suffices to check
\begin{equation*}
  \frac{(q^{-k}-1)k^{-\rho_0}}{k+1+2bK}\ge \frac{a}{K(K-1)}
  \qquad(k\ge n).
\end{equation*}
For real $k\ge n$ the logarithmic derivative of the left-hand side is
\begin{equation*}
  \frac{L_q}{1-q^k}-\frac{\rho_0}{k}-\frac{1}{k+1+2bK}
  \ge L_q-\frac{\rho_0+1}{k}\ge0 .
\end{equation*}
It therefore suffices to check the inequality at $n$. The comparison of initial counts in
the last part of the proof of Theorem~\ref{thm:optimization} holds for every $K\ge2$.
\end{proof}

\subsection{A sign criterion at long durations}
\label{supp:sec:sign-duration}

Assume $p_0>0$ and $\PP(\nu\ge3)>0$. We first prove \eqref{eq:numerator-decay}. For the
quantity $w_s$ in Section~\ref{sec:families}, convexity of $f$ gives
$w_s'\le-\lambda_q w_s$. Thus $w_s$ is integrable, and $(\log w_s)'=-\lambda_q+O(w_s)$ gives
$w_s\sim c_0e^{-\lambda_q s}$ for some $c_0>0$.

Write $rH(x)=(a-x)L_0(x)$ on $[0,a]$. By strict convexity of $H$, the function $L_0$ is
positive and strictly decreasing, with $aL_0(a)=\lambda_q$ by continuity. For $0<x<a$ write
$d_s=d_s(x)$. By \eqref{eq:inverse-flow} and $1-H(d_s)\le bd_s$,
\begin{align*}
  \partial_s\log\frac{d_s}{a-d_s}
  &=-aL_0(d_s)\le-aL_0(x)<-\lambda_q,\\
  0\le h_s(x)-H(x)
  &\le C\frac{(a-x)d_s}{a-d_s}\le Cxe^{-aL_0(x)s}.
\end{align*}
After division by $w_s$, the last bound tends to zero and is dominated by a constant times
$x$ for large $s$. On $(a,u(s))$, $h_s(x)\le g_s'(q)/a=e^{-\lambda_q s}/a$ since $d_s(x)>a$.
This interval has length $w_s$. As the beta density is bounded for fixed $k,K$ and the
$(K-1)$st power is Lipschitz on $[0,1]$, dominated convergence on $(0,a)$ and the bound on
$(a,u(s))$ in \eqref{eq:beta-flow} prove \eqref{eq:numerator-decay}.

Thus the leading correction to $U_s/v_s$ comes from feasibility. Its sign can be tested
using only $K$ and the offspring law. Define, for $z$ near zero,
\begin{equation*}
  T_0(z)=\int_0^z\frac{dv}{\alpha(f(v)-v)},\qquad
  \chi_K=[z^{K-1}]\frac{\exp\{-\lambda_q T_0(z)\}}{1-z}.
\end{equation*}
The integral is analytic near zero since $f(0)=p_0>0$ and is defined on the entire real
interval $[0,q)$.
\begin{proposition}
\label{supp:prop:sign}
For fixed $k\ge K\ge2$, as $s\to\infty$,
\begin{equation*}
  R_{k,K}(s)-R_{k,K}(\infty)
  =\frac{kq^{k-1}A_{k,K}}{(1-q^k)^2}\,\chi_K w_s+o(w_s).
\end{equation*}
For each law, $\chi_K$ decreases strictly with $K$ and is eventually negative. For each
fixed $K\ge2$ there is a law with $\chi_K>0$, so that for every fixed $k\ge K$ the limiting
risk is strictly exceeded for all sufficiently large finite $s$.
\end{proposition}

\begin{proof}
The relevant coefficients are those of a subcritical Yaglom law. Under the extinction law of
Theorem~\ref{thm:optimization}, the generating function of $C(s)$ given $C(s)>0$ is
\begin{equation*}
  \frac{g_s(qz)-g_s(0)}{w_s}
  =1-\frac{w_{s+T_0(qz)}}{w_s}
  \longrightarrow 1-\exp\{-\lambda_q T_0(qz)\},\qquad 0\le z<1 .
\end{equation*}
Indeed $g_s(q)=q$, and separation of variables in \eqref{eq:population-pgf} gives
$g_{T_0(qz)}(0)=qz$. The asymptotic formula for $w_s$ then yields the limit. As
$T_0(q-)=\infty$, the limit tends to one as $z\uparrow1$. The continuity theorem for
probability generating functions therefore gives coefficientwise convergence. For the
subcritical limit see also \citet[Section~3]{supp-Le2014}.

In particular, for $j\ge1$,
\begin{equation*}
  \frac{\PP(C(s)=j)}{w_s}\longrightarrow
  \beta_j=-[z^j]\exp\{-\lambda_q T_0(z)\},\qquad \sum_{j\ge1}q^j\beta_j=1.
\end{equation*}
Now $\beta_1=\lambda_q/(\alpha p_0)>0$. For fixed $t>0$, starting from one, any positive
size $j$ can be reached by successive births followed by childless deaths. Thus
$\PP(C(s+t)=j)\ge\PP(C(s)=1)\PP(C(t)=j)$ gives $\beta_j>0$. Consequently
$\chi_K=1-\sum_{j=1}^{K-1}\beta_j$ decreases strictly and is eventually negative since
$\sum_{j\ge1}\beta_j\ge1/q>1$.

Expanding the first $K$ coefficients of $g_s^{\,k}(z)$ about the constant $q$ now gives
\begin{equation*}
  1-v_s=[z^{K-1}]\frac{g_s^{\,k}(z)}{1-z}
  =q^k-kq^{k-1}\chi_Kw_s+o(w_s).
\end{equation*}
Substitute \eqref{eq:numerator-decay} in $1-U_s/v_s$ to obtain the assertion.

For the last assertion take $p_3=1/3+\epsilon$, $p_0=2/3-\epsilon$ and let
$\epsilon\downarrow0$. At $\epsilon=0$ the only fixed point of $f$ in $[0,1]$ is $1$, so
$q\to1$ and $\lambda_q\to0$. Each fixed Taylor coefficient of $T_0$ stays bounded, as
$p_0\to2/3$. Thus $\chi_K\to1$. Fixing a sufficiently small positive $\epsilon$ gives the
assertion. The duration after which the strict inequality holds may depend on $k$.
\end{proof}

For a given law the first-order term can vanish for at most one $K$, in which case the sign
remains undetermined. Even with offspring supported on $\{0,3\}$, the sample size required
in Theorem~\ref{thm:optimization} can depend on the law.

\section{A uniform expansion and the integer threshold}
\label{supp:sec:uniform-expansion}

The same threshold may have to apply over a range of parameter values. We refine
Theorem~\ref{thm:expansion} by one order, uniformly in the remaining duration and the law
under the bounds below. The fluctuation results for the retained count are stated for a
fixed law.

\subsection{Dependence on the offspring law}

Allow the offspring law to vary with $K$. In addition to \eqref{eq:general-parameters},
suppose that for a common constant $L$,
\begin{equation*}
  f^{(j+1)}(1)\le L(m_1-1)b^j,\qquad j=2,3,4.
\end{equation*}
This includes any fixed law with a finite fifth moment. It also includes all supercritical
laws on $\{0,\ldots,J\}$ for fixed $J$, since $b\ge1$ and $f^{(j+1)}(1)\le J^{j-1}f''(1)$.
The value of $b$ may tend to infinity. Recall $b_s=b(1-y)$ and $c_s=c(1-y^2)$, where
$y=e^{-rs}$, and write
\begin{equation*}
  g=\frac{f^{(4)}(1)}{24(m_1-1)},\qquad
  \gamma(s)=g(1-y^3)-\tfrac12bc\,y(1-y)^2,\qquad
  T_{f,s}=-\gamma(s)-b_sc_s+\frac{b_s^3}3-\frac{b_s^2}2.
\end{equation*}
Set $T_f=T_{f,\infty}=-g-bc+b^3/3-b^2/2$. The four terms below are of orders at most
$1,K^{-1},K^{-2},K^{-2}$. The last two determine the rounding correction in
\eqref{supp:eq:x-round}.
\begin{theorem}
\label{supp:thm:uniform-extra}
As $K\to\infty$ with $k/(bK^2)$ in a fixed compact subset of $(0,\infty)$, uniformly over
the above laws and $0\le s\le\infty$,
\begin{equation}
  \label{supp:eq:third-extra}
  \log(1-R_{k,K}(s))
  =-b_s\frac{K(K-1)}k+c_s\frac{K^3}{k^2}
  +(b_s-b_s^2)\frac{K^2}{k^2}+T_{f,s}\frac{K^4}{k^3}
  +O(K^{-3}).
\end{equation}
For $\log A_{k,K}$ and $\log(1-\mathcal R_{k,K})$ the same expansion holds with $s=\infty$
on the right.
\end{theorem}

\begin{proof}
By \eqref{eq:H-risk}, $\sup_{[0,1]}|H^{(j)}|\le L b^j/(j+1)$ for $2\le j\le4$ and
$|H'|\le b$. Thus $c=O_L(b^2)$ and $g=O_L(b^3)$. To make the expansion of $h_s$ uniform, set
$\xi=bx$, $\overline{H}(z)=H(z/b)$ and $p(y)=b d_s(x)/y$ for $0<\xi\le1/4$ and $0<y\le1$.
The upper bound for $d_s(x)/y$ in the proof of Theorem~\ref{thm:expansion} gives
$p\le \xi/(1-\xi)$. By \eqref{eq:inverse-flow},
\begin{equation*}
  p'(y)=p(y)\frac{\overline{H}(yp(y))-1}{y}
  =-p^2(y)+\frac{c}{b^2}yp^3(y)+O_L(\xi^4),\qquad p(1)=\xi .
\end{equation*}
Integration gives $p=\xi+O_L(\xi^2)$. Substituting twice into the integral yields
\begin{equation*}
  p(y)=\xi+(1-y)\xi^2+
  \left((1-y)^2-\frac{c}{2b^2}(1-y^2)\right)\xi^3+O_L(\xi^4).
\end{equation*}
Divide $\overline{H}(\xi)$ by $\overline{H}(yp(y))\ge1-yp(y)\ge 1/2$ to obtain
\begin{equation*}
  h_s(x)=1-b_sx+c_sx^2-\gamma(s)x^3+O_L((bx)^4).
\end{equation*}
Taking limits gives the same formula at $s=\infty$. For $bx>1/4$ the error remains
$O_L((bx)^4)$ by the coefficient bounds and $0\le h_s\le1$.

Use $X,M,t,F_j$ from the proof of Theorem~\ref{thm:expansion} and put $h=K/k$. For each
fixed $j$, the beta moments and Jensen's inequality yield $F_j(u)=O(h^j)$ and
$F_0(u)\ge e^{-th}$ uniformly on $[0,t]$, where $th$ is bounded. In \eqref{eq:beta-central}
we have $u/k=O(K^{-1})$ and $h=O(K^{-1})$. The term $uF_{j+2}(u)/(k+1+j+u)$ is therefore
$O(h^{j+1}K^{-2})$. Iterating the recurrence for fixed $j$ gives
\begin{equation*}
  \frac{F_j(u)}{F_0(u)}
  =h^j\left(1+\frac{j(j-1)}{2K}-\frac{ju}{k}+O(K^{-2})\right).
\end{equation*}
In particular, integrating $F_0'/F_0=-F_1/F_0$ using the recurrence at $j=0$ yields
\begin{equation*}
  \log F_0(t)=-K\log\left(1+\frac{t}{k+1}\right)
  -\int_0^t\frac{u F_2(u)}{(k+1+u)F_0(u)}\,du.
\end{equation*}
The integral equals $t^2 h^2/(2k)+O(K^{-3})$, since $F_2/F_0=h^2(1+O(K^{-1}))$ uniformly and
$t^2h^2/k=O(K^{-2})$.

To pass from $F_0(t)$ to $U_s$, set $v=c_s-b_s^2/2$ and $w=-\gamma(s)+b_sc_s-b_s^3/3$. For
$0<x<1$ we have
\begin{equation*}
  \Delta(x)=h_s(x)-e^{-b_sx}=e^{-b_sx}(vx^2+wx^3)+O((bx)^4).
\end{equation*}
Use Taylor expansion for $bx\le1$ and $v=O(b^2)$, $w=O(b^3)$ elsewhere. In particular
$|\Delta(x)|\le C\,b^2x^2$. Expand the $M$th power about $e^{-b_sx}$ to second order. Both
bases lie in $[0,1]$, so
\begin{equation*}
  U_s=F_0(t)+Mv F_2(t)+Mw F_3(t)+\binom M2 v^2 F_4(t)+O(K^{-3}).
\end{equation*}
The sum of the errors in the linear and quadratic terms and the Taylor remainder is bounded
by a constant times $\sum_{i=1}^3 M^i\EE[(bX)^{i+3}]$, with $bh=O(K^{-1})$. Since
$F_4/F_0=(F_2/F_0)^2(1+O(K^{-1}))$, the quadratic term cancels in the logarithm up to
$O(K^{-3})$. At $u=t$, the two remaining ratios satisfy
\begin{equation*}
  M F_2/F_0=K h^2-2b_s h^3 K+O(K^{-3}/b^2),\qquad
  M F_3/F_0=K h^3(1+O(K^{-1})).
\end{equation*}
Consequently,
\begin{equation*}
  \log U_s=\log F_0(t)+v\frac{K^3}{k^2}+(w-2b_sv)\frac{K^4}{k^3}+O(K^{-3}).
\end{equation*}
Expanding the first term of $\log F_0(t)$ to third order gives the coefficient of $K^4/k^3$
as
\begin{equation*}
  w-2b_sv-b_s^3/3-b_s^2/2=T_{f,s}.
\end{equation*}
Since eventually $k\ge2K$, \eqref{eq:lower-tail} gives $1-v_s\le e^{-k/(16b)}$, uniformly
exponentially small in $K^2$. Thus $\log(U_s/v_s)$ has the same expansion, proving
\eqref{supp:eq:third-extra}. At infinity $U_\infty=A_{k,K}$. Finally, by
\eqref{eq:risk-bracket},
\begin{equation*}
  0\le \log(1-\mathcal R_{k,K})-\log A_{k,K}\le-\log(1-q^k).
\end{equation*}
The right-hand side is exponentially small uniformly, because $q^k\le e^{-ka}\le e^{-k/b}$.
\end{proof}

\subsection{Inverting the expansion}

Rounding matters when the approximation is close to an integer. In the refinement of
Corollary~\ref{cor:design} below, the error is inside the ceiling.
\begin{corollary}
\label{supp:cor:round}
Fix $0<\delta<1$ and take $d$ as in Corollary~\ref{cor:design}. Define
\begin{equation}
  \label{supp:eq:x-round}
  x_K=dK(K-1)-\frac cb K+
  b-1-\frac cb-\frac{(c/b)^2+T_f/b}{d}.
\end{equation}
Uniformly over the laws in Theorem~\ref{supp:thm:uniform-extra}, there are real $e_K$ with
$|e_K|\le C_{L,\delta}\,b/K$ for all sufficiently large $K$, such that the minimum in
\eqref{eq:design-definition} satisfies $n_*=\lceil x_K+e_K\rceil$.
\end{corollary}

\begin{proof}
Write $\Phi_K(x)$ for the sum of the four explicit terms of \eqref{supp:eq:third-extra} with
$s=\infty$ and $k=x$. For $h=c/b$ and $z=O(b)$, substitute $x=dK^2-(d+h)K+z$. Expansion of
$1/x$ about $1/(dK^2)$ gives
\begin{equation*}
  \Phi_K(x)=-\frac bd+\frac{b}{d^2K^2}
  \left\{z-b+1+h+\frac{h^2+T_f/b}{d}\right\}+O(K^{-3}).
\end{equation*}
The $K^{-1}$ terms cancel. The error is uniform for bounded $|z|/b$, since $h=O_L(b)$,
$T_f=O_L(b^3)$ and $d/b$ is fixed. Thus $\Phi_K(x_K)=\log(1-\delta)+O(K^{-3})$. On
$[x_K/2,2x_K]$ the leading derivative $bK(K-1)/x^2$ is of order $1/(bK^2)$, with the other
derivatives smaller by at least a factor of order $K^{-1}$. Hence, for a sufficiently large
$C$, every integer in this interval below $x_K-Cb/K$ fails the risk test and every integer
above $x_K+Cb/K$ passes it. Monotonicity extends the conclusions to all admissible integers.
Applying them to $n_*$ and $n_*-1$ shows that $(n_*-1,n_*]$ intersects $[x_K-Cb/K,x_K+Cb/K]$
after enlarging $C$ if needed. This is the asserted ceiling representation.
\end{proof}

\subsection{Size of the correction when a moment is infinite}
\label{supp:sec:tail-equivalent}

We quantify the two divergences in Proposition~\ref{prop:sharp-moments} without assuming
regular variation. We use $T_i,B_i,c_i$ from its proof. In the two cases, indexed by $i=1,2$
respectively, let $P_i$ be the Taylor polynomial of $H$ of degree $i$ before clipping. Write
$r_i(x)=|H(x)-P_i(x)|$, $y_K=1/(dK)$, $a_1=dK^2$ and $a_2=dK^2-(d+c/b)K$ when $c$ is finite.
Then
\begin{equation*}
  n_*-a_i\sim (-1)^i\frac{d^2}{b}K^3r_i(y_K).
\end{equation*}
To prove this, note that $r_i(x)/x^i$ is increasing and $r_i(x)/x^{i+1}$ decreasing on
$(0,1)$. Indeed Taylor's integral formula gives
\begin{equation*}
  \frac{r_i(x)}{x^i}=\int_0^1\frac{(1-t)^{i-1}}{(i-1)!}
  |H^{(i)}(tx)-H^{(i)}(0)|\,dt.
\end{equation*}
By the power series in the proof of Proposition~\ref{prop:sharp-moments}, the absolute
difference is a non-negative linear combination of terms $1-(1-tx)^j$ with $j\ge1$. It is
therefore increasing and concave in $x$ and vanishes at zero. This proves both assertions.

For $k\sim dK^2$, $r_i(X)/r_i(y_K)$ lies between the powers $i$ and $i+1$ of $X/y_K$, both
converging to one in $L^1$ by the beta moments. Clipping both functions to $[0,1]$ shortens
their difference and has no effect with probability tending to one. In the factorisation of
$H_+^{\,K-1}(X)-T_i^{\,K-1}(X)$, the average of the $K-1$ products multiplying
$H_+(X)-T_i(X)$ converges in probability to $e^{-b/d}$ and is bounded by one. Indeed both
extreme powers have this limit. It follows that
\begin{equation*}
  \log A_{k,K}-\log B_i\sim(-1)^{i+1}K r_i(y_K).
\end{equation*}
This difference dominates $K^{-i}$, since $r_i(x)/x^{i+1}\to\infty$. Put
$\Psi_i(x)=-bK(K-1)/x+c_iK^3/x^2$. The clipped polynomial estimate gives
$\log B_i=\Psi_i(k)+O(K^{-2})$. At $k=n_*$ and $k=n_*-1$ apply \eqref{eq:risk-bracket}. The
signed differences above have the same equivalent at these two integers, while $\Psi_i$
changes by $O(K^{-2})$. The defining inequalities for $n_*$ therefore give
\begin{equation*}
  \Psi_i(n_*)-\log(1-\delta)\sim(-1)^i K r_i(y_K).
\end{equation*}
Now $\Psi_i(a_i)=\log(1-\delta)+O(K^{-i})$ and $\Psi_i'(x)\sim b/(d^2K^2)$ for $x\sim dK^2$.
The mean value theorem proves the claim.

\subsection{Checking a proposed integer}
\label{supp:sec:integer-check}

For a law of finite support with rational probabilities, \eqref{eq:risk-bracket} yields
bounds using rational operations alone, without computing $q$ or maximising over durations.
Expand the ordinary polynomial $H^{K-1}(x)=\sum_i h_i x^i$ and use the beta moments to
obtain
\begin{equation*}
  B_{k,K}=\EE[H^{K-1}(X)]
  =\sum_i h_i\prod_{j=0}^{i-1}\frac{K+j}{k+1+j}.
\end{equation*}
The contribution of $X>a$ to $B_{k,K}$ has absolute value at most $b^{K-1}\PP(X>a)$, since
$1-bx\le H(x)\le 1$ on $[0,1]$ and $b\ge1$. The order statistic representation gives
$\{X>a\}=\{J_a<K\}$ up to null sets with $J_a\sim\operatorname{Bin}(k,a)$. By Markov's
inequality for $2^{-J_a}$,
\begin{equation*}
  \PP(X>a)\le2^{K-1}(1-a/2)^k
  \le 2^{K-1-\lfloor k/(2b)\rfloor}.
\end{equation*}
Set $E=(2b)^{K-1}2^{-\lfloor k/(2b)\rfloor}$ and $Q_0=2^{-\lfloor k/b\rfloor}$. Then
$|B_{k,K}-A_{k,K}|\le E$ and $q^k\le Q_0$. If $Q_0<1$, we obtain
\begin{equation*}
  1-\frac{B_{k,K}+E}{1-Q_0}\le\mathcal R_{k,K}\le1-B_{k,K}+E.
\end{equation*}
Intersect the interval with $[0,1]$. If $Q_0=1$, the upper bound still holds and we use zero
for the lower bound. An upper bound at most $\delta$ at $k$ and a lower bound strictly
greater than $\delta$ at $k-1$ prove $n_*=k$ by monotonicity. At $k=K$ the upper bound
suffices. If the inequalities are inconclusive, \eqref{supp:eq:x-round} alone does not
determine the minimum.

Let $m$ be the proposed minimum in any row of Table~\ref{tab:design}. For binary offspring
$H(x)=1-bx$, so at $K=20$ the coefficients are $h_i=\binom{19}{i}(-b)^i$ for $0\le i\le19$.
Using the tabulated values of $q$ as exact inputs, rational arithmetic in the bounds above
gives
\begin{equation*}
  \mathcal R_{m,20}<\frac15-10^{-7},
  \qquad
  \mathcal R_{m-1,20}>\frac15+10^{-7}
\end{equation*}
for all three rows. This verifies step~1 of Algorithm~\ref{alg:binary} at tolerance $1/5$,
independently of the binomial sum in \eqref{eq:binary-sharp-bound}.

\section{The terminal count and sampling feasibility}
\label{supp:sec:observation-details}

\subsection{Observing the terminal count}
Theorem~\ref{thm:hidden} recovers the time left after crossing from an early lineage count.
If the simulator also reports $C(T)$, its ratio to the threshold gives a simpler estimate.
For bounded offspring we can then quantify how accurately the collision probability measures
the error in the joint law.

\begin{proposition}
\label{supp:prop:count-observation}
Under the hypotheses of Theorem~\ref{thm:hidden}, assume also that $\nu\le J$ almost surely.
Let $D_{K,T}$ be the total variation distance between the full and thresholded laws of the
exact lineage-through-time curve jointly with $C(T)$, conditional on $\mathcal H_{T,K}$.
With $\mathcal E_{n,T,K}$ as in Section~\ref{sec:threshold-ABC},
\begin{equation*}
  0\le \PP(\mathcal E_{n,T,K}\mid\mathcal H_{T,K})-D_{K,T}=O(n^{-1/2}).
\end{equation*}
The same bound holds with the chronological sampled tree in place of its lineage count.
\end{proposition}

\begin{proof}
The upper bound on $D_{K,T}$ follows from Theorem~\ref{thm:threshold-to-LTT}. For the lower
bound project $r^{-1}\log(C(T)/n)$ onto $[0,T]$ on feasible paths. The estimate
$\widehat{s}$ is common to both records. On $\{\tau_n<T\}$ put $s=T-\tau_n$ and $k=V_n$.
Given $\Fil_{\tau_n}$, the ratio $C(T)/(ke^{rs})$ has mean one and variance at most
$(\Gamma-1)/n$ by \eqref{eq:population-moments} and conditional independence of the
families.

Set $\Delta_s=|\widehat{s}-s|$ on feasible crossings and zero otherwise. For any fixed $A>0$
and $0<x\le A$,
\begin{equation}
  \label{supp:eq:clock-error}
  \PP(\Delta_s\ge x)\le \min\{1,B_A/(nx^2)\}.
\end{equation}
Indeed $0\le r^{-1}\log(k/n)\le(J-2)/(rn)$. If $x$ exceeds twice this bound,
non-expansiveness of projection implies that $\Delta_s\ge x$ requires
$|C(T)/(ke^{rs})-1|\ge1-e^{-rx/2}$. Apply Chebyshev's inequality with
$1-e^{-rx/2}\ge c_A x$. For smaller $x$ use the bound one.

Use the split test from \eqref{eq:test-gap} with zero margin. Off a collision the indicators
agree. On a collision, only the full tree can pass if $\widehat{s}\le s$, and it necessarily
passes if $\widehat{s}>s$. Thus the full indicator minus the thresholded one is nonnegative.
It equals one on a collision unless a split recorded in either curve falls within $\Delta_s$
of $\tau_n$ in calendar time. We bound the probability of such a split.

Condition on the list of replacement times and offspring numbers up to $T$, omitting
parental labels. This list determines whether a feasible crossing occurred and, if so, its
time and $\Delta_s$. For an event leaving $c$ active individuals, $d$ of them newborn, the
probability that a given sample records a split at this event is at most
\begin{equation*}
  \binom K2\frac{(d)_2}{(c)_2},\qquad c\ge2.
\end{equation*}
After the event, the ancestral lines of a uniform sample occupy a uniform subset of the $c$
positions given their number, by exchangeability of subsequent parental choices. A split
requires at least two newborn positions in the subset. The argument applies to the full
sample and, up to the crossing, to the threshold sample. Indeed the future event list is
invariant under relabelling the crossing families, so completion preserves uniformity given
this list by Theorem~\ref{thm:threshold-to-LTT}. After crossing the thresholded tree has no
splits.

Take $m=\lfloor n/(4J)\rfloor$. At the crossing and the closest $m$ events on either side
the population lies between $n/2$ and $2n$ for large $n$. Thus the split probability per
event is $O(n^{-1})$ since $K^2=O(n)$. Let $D_j$ be the time from the crossing to the $j$th
event on one specified side, continuing beyond $T$ if necessary. Conditional on the
offspring sequence alone, the crossing index is fixed on a hit. For $1\le j\le m$, $D_j$
then dominates a sum of $j$ independent exponentials of rate $2\alpha n$. Put
$x_j=j/(4\alpha n)$. Without assuming independence of the clock error and the event times,
\begin{equation*}
  \PP(\tau_n<T,\ D_j\le\Delta_s)
  \le \PP(\Delta_s\ge x_j)+\PP(\tau_n<\infty,\ D_j\le x_j).
\end{equation*}
By \eqref{supp:eq:clock-error} the first term is at most $\min\{1,Bn/j^2\}$. Applying
Markov's inequality to $e^{-2\alpha nD_j}$ given the offspring sequence bounds the second by
$(\sqrt e/2)^j$. Summation to $m$ gives $O(\sqrt n)$ candidate events in expectation. At
$j=m$ the bound is $O(n^{-1})$ and covers any more distant event on that side. Including the
crossing itself, a union bound gives $O(n^{-1/2})$ for the probability of recording a split
in the interval. Divide by $\PP(\mathcal H_{T,K})\to1-q$. Projection gives the same
conclusion for the chronological tree.
\end{proof}

\subsection{Two sampling conventions in approximate Bayesian computation}
Write $h_\theta=\PP_\theta(\mathcal H_{T,K})>0$ and use $a,\widetilde a$ from
Proposition~\ref{prop:ABC-posterior-threshold-error}. For a proposal drawn from $\pi$,
discarding the proposal after an infeasible path gives unnormalised measure
$a(\theta)\pi(d\theta)$. Keeping the proposal and regenerating the path independently until
feasible gives acceptance probabilities
\begin{equation*}
  a^+(\theta)=\sum_{j\ge0}(1-h_\theta)^j a(\theta)=a(\theta)/h_\theta,\qquad \widetilde a^+(\theta)=\widetilde a(\theta)/h_\theta.
\end{equation*}
The full and thresholded experiments have the same feasibility probability $h_\theta$
because they use the same terminal population law. By \eqref{eq:fixed-T-bound},
\begin{equation*}
  |a^+(\theta)-\widetilde a^+(\theta)|
  \le\delta_{n,T}(\theta)/h_\theta
  \le\mathcal R_{n,K}(\theta)\PP_\theta(\tau_n<T\mid\mathcal H_{T,K}).
\end{equation*}
In \eqref{eq:ABC-posterior-TV-bound} the normalising constants now become $\int a^+\,d\pi$
and $\int\widetilde a^+\,d\pi$, assumed positive, and the numerator becomes
$\int\delta_{n,T}(\theta)h_\theta^{-1}\,\pi(d\theta)$. A common collision tolerance over the
prior support bounds the numerator under either convention. The denominator depends on which
proposals the simulator retains.

\section{Explicit conditional distribution for binary offspring}
\label{supp:app:binary}
Figure~\ref{fig:theoretical_empirical_mean_var} uses draws of $N(t)$ given $C(t)=n$. The
simulator can generate this endpoint without building the genealogy. At a fixed date the
population may have visited $n$ earlier, so the resulting law differs in general from the
law at first passage.

\subsection{The conditional retained count}
In the reduced process of Lemma~\ref{lem:reduced-rates}, a binary split adds a line. Each
division leaving a single retained child adds a vertex without changing the line count. We
need both kinds of events to simulate storage.

Throughout this section assume \eqref{eq:binary-parameters} with $0\le q<1$. Put
\begin{align}
  \mathcal A(t)&=\int_0^t\{p_1+2p_2Q(s)\}\,ds
  =(1-\Delta)t+\frac{2}{\alpha}\log\left(\frac{1-q}{1-qe^{-rt}}\right),\label{supp:eq:A-explicit}\\
  J_t(y)&=\int_0^t\exp\{-\alpha s+\alpha y\mathcal A(s)\}\,ds.\notag
\end{align}
At remaining time $s$ the split rate per lineage is $\beta(s)=\alpha p_2u(s)$, the
reconstructed birth rate of \citet[equation~(10)]{supp-Nee1994}. Unary events occur at rate
$\alpha\mathcal A'(s)$. This combines one-child divisions at rate $\alpha p_1$ and binary
divisions with one surviving line at rate $2\alpha p_2Q(s)$
\citep{supp-Bokma2012,supp-DieselhorstStadler2026}. Integrating with
\eqref{eq:binary-survival} gives \eqref{supp:eq:A-explicit}, including $\mathcal A(t)=p_1t$
at $q=0$.

Separate one line spanning the full duration from the lines added at successive splits.
\begin{proposition}
\label{supp:prop:conditional-decomposition-N}
For $t>0$ and every integer $n\ge1$,
\begin{equation}
  \label{supp:eq:N-conditional-sum-representation}
  \mathcal L(N(t)\mid C(t)=n)
  =\mathcal L\left(R_t+\sum_{j=1}^{n-1}X_{t,j}\right),
\end{equation}
where $R_t,X_{t,1},X_{t,2},\ldots$ are independent, the $X_{t,j}$ have a common law, and
\begin{equation}
  \label{supp:eq:G0-Gt}
  \EE[y^{R_t}]=y\exp\{\alpha(y-1)\mathcal A(t)\},\qquad
  \EE[y^{X_{t,j}}]=y^{2}\frac{J_t(y)}{J_t(1)},\qquad 0\le y\le1.
\end{equation}
Thus $R_t\stackrel d=1+\operatorname{Poisson}(\alpha\mathcal A(t))$.
To generate $X_{t,j}$, first draw $S_{t,j}$ with density
\begin{equation*}
  \frac{e^{-\alpha s+\alpha\mathcal A(s)}}{J_t(1)}\1_{[0,t]}(s)
\end{equation*}
and then draw $X_{t,j}-2$ from the Poisson law with mean
$\alpha\mathcal A(S_{t,j})$. Use independent pairs of draws across $j$, independently of
$R_t$.
\end{proposition}

\begin{proof}
Condition on $C(t)>0$. The rates in Lemma~\ref{lem:reduced-rates} depend only on the
remaining time and the number of lines. Unary events leave this number unchanged. We may
therefore generate the splitting process first, then place independent Poisson marks along
its branches at rate $\alpha\mathcal A'(s)$.

Write $\Lambda(s)=\int_0^s\beta(v)\,dv$. For $t>s_1>\cdots>s_{n-1}>0$, the density of
exactly $n-1$ splits at these depths is
\begin{equation*}
  (n-1)!\,e^{-\Lambda(t)}\prod_{i=1}^{n-1}\beta(s_i)e^{-\Lambda(s_i)}.
\end{equation*}
Indeed the $i$th split occurs at rate $i\beta(s_i)$, and each new line adds $\Lambda(s_i)$
to the integrated rate $\Lambda(t)$ of the initial line. Thus given $C(t)=n$ the depths are
the order statistics of independent draws with density proportional to
$\beta(s)e^{-\Lambda(s)}$ on $(0,t)$, as in \citet{supp-Gernhard2008}. By
\eqref{eq:reduced-identities} and \eqref{supp:eq:A-explicit},
\begin{equation}
  \label{supp:eq:split-integrand}
  e^{-\Lambda(s)}=e^{-rs}u(s),\qquad
  \beta(s)e^{-\Lambda(s)}=\alpha p_2 e^{-rs}u^2(s)
  =\alpha p_2 e^{-\alpha s+\alpha\mathcal A(s)} .
\end{equation}
This identifies the mixing density.

The founder and the two children of each split account for $2n-1$ vertices. Given the
depths, the number of unary marks is Poisson with mean
\begin{equation*}
  \alpha\mathcal A(t)+\sum_{i=1}^{n-1}\alpha\mathcal A(s_i).
\end{equation*}
This mean is invariant under reordering. Using the unsorted depths and splitting the Poisson
count into independent contributions gives \eqref{supp:eq:N-conditional-sum-representation}
and \eqref{supp:eq:G0-Gt}, with an empty sum for $n=1$.
\end{proof}

Alternatively, put $K_t(x,y)=\EE[x^{C(t)}y^{N(t)}\1_{\{C(t)>0\}}]$. Conditioning on the
first replacement gives
\begin{equation}
  \label{supp:eq:K-ODE}
  \partial_t K_t=\alpha K_t\{-1+y\mathcal A'(t)+p_2yK_t\},\qquad K_0=xy .
\end{equation}
The surviving child families contribute $p_1K_t+p_2(2Q(t)K_t+K_t^{\,2})$ and the retained
parent contributes a factor $y$. For $0<x,y\le1$ the equation for $1/K_t$ is linear with
integrating factor $e^{-\alpha t+\alpha y\mathcal A(t)}$, giving
\begin{equation*}
  K_t(x,y)=\frac{xy e^{-\alpha t+\alpha y\mathcal A(t)}}{1-\alpha p_2xy^2 J_t(y)} .
\end{equation*}
Dividing the coefficient of $x^n$ by its value at $y=1$ recovers the product in
\eqref{supp:eq:G0-Gt}.

\subsection{Limiting and finite-time moments}
The mean of $R_t$ grows at most linearly, whereas on survival the active population grows
exponentially. The limiting increment law gives both storage coefficients in
Corollary~\ref{cor:design}. For $t>0$, set $m_t=\EE[X_{t,1}]$, $v_t=\VV[X_{t,1}]$ and
$a_t=\alpha\mathcal A(t)$.
\begin{proposition}
\label{supp:prop:limiting-increment-law}
The integral
\begin{equation*}
  J(y)=\int_0^\infty e^{-\alpha s+\alpha y\mathcal A(s)}\,ds
\end{equation*}
is finite on an open interval containing $1$, and $J(1)=(1-q)/r$. As $t\to\infty$, $X_{t,1}$
converges in distribution and in its first two moments to the shifted mixed-Poisson variable
$X_\infty$ with generating function
$G(y)=y^{2}J(y)/J(1)$. Its mean is $\kappa_N$, and its variance is
\begin{equation}
  \label{supp:eq:sigma-N-definition}
  \VV[X_\infty]=\frac{J'(1)}{J(1)}+\frac{J''(1)}{J(1)}-
  \left(\frac{J'(1)}{J(1)}\right)^{2}=\sigma_N^{2}.
\end{equation}
\end{proposition}

\begin{proof}
By \eqref{supp:eq:split-integrand}, $\alpha p_2J_t(1)=1-e^{-\Lambda(t)}$, so
$J(1)=1/(\alpha p_2)=(1-q)/r$. Since $0\le\alpha\mathcal A(s)\le\alpha s$ and
$e^{-\alpha s+\alpha\mathcal A(s)}\le e^{-rs}$, the integral and its first two derivatives
converge absolutely and uniformly for $|y-1|\le r/(2\alpha)$.

Let $S_\infty$ have density $e^{-\alpha s+\alpha\mathcal A(s)}/J(1)$ on the positive
half-line and, given $S_\infty$, let $X_\infty-2$ be Poisson with mean
$\alpha\mathcal A(S_\infty)$. The pair $(S_{t,1},X_{t,1})$ has this joint law conditioned on
$S_\infty<t$. This proves convergence in law and of the moments. Total variance gives the
expression in \eqref{supp:eq:sigma-N-definition} involving $J$.

Set $c_t=1+a_t-m_t$. Then $c_t=O(1+t)$ and \eqref{supp:eq:N-conditional-sum-representation}
gives
\begin{align*}
  \EE[D(t)\mid C(t)]&=c_t\1_{\{C(t)>0\}}+(m_t-\kappa_N)C(t),\\
  \EE[\VV(D(t)\mid C(t))]&=u(t)a_t+(e^{rt}-u(t))v_t .
\end{align*}
Taking expectations in the first identity gives
\begin{equation*}
  m_t-\kappa_N=e^{-rt}\{d_N(t)-u(t)c_t\}=O((1+t)e^{-rt}),
\end{equation*}
since $d_N$ is bounded by \eqref{eq:D-moments}. Thus $\EE[X_\infty]=\kappa_N$. As
$e^{-rt}C(t)$ is bounded in $L^2$, the conditional mean of $D(t)$ has $L^2$ norm $O(1+t)$.
Total variance now yields
\begin{equation*}
  \sigma_N^2=\lim_{t\to\infty} e^{-rt}\VV[D(t)]
  =\lim_{t\to\infty}v_t=\VV[X_\infty]
\end{equation*}
by \eqref{eq:sigma-N-general}.
\end{proof}

In the pure binary case $p_2=1$, $\mathcal A=0$, $R_t=1$ and $X_{t,j}=2$. Thus
$N(t)=2C(t)-1$ and the limiting increment variance is zero, in agreement with
Corollary~\ref{cor:degeneracy}. For $\PP(\nu\ge3)>0$, a split can add several lines at once.
Correspondingly, powers above two in \eqref{supp:eq:K-ODE} would make the reciprocal
equation nonlinear.

Equation~\eqref{supp:eq:sigma-N-definition} gives the variance of the Gaussian limit in
Figure~\ref{fig:CLT} and, by Corollary~\ref{cor:crossing}, the asymptotic variance on the
square-root scale at the crossings in Figure~\ref{fig:K_N_threshold}. For the finite-time
comparison we need
\begin{equation*}
  m_t=2+\frac{J_t'(1)}{J_t(1)},\qquad
  v_t=\frac{J_t'(1)}{J_t(1)}+\frac{J_t''(1)}{J_t(1)}
  -\left(\frac{J_t'(1)}{J_t(1)}\right)^{2}.
\end{equation*}

\begin{corollary}
\label{supp:cor:finite-binary-fluctuation}
For the statistic $Z(t)$ plotted in Figure~\ref{fig:CLT}, $t>0$ and $n\ge1$,
\begin{align}
  \EE[Z(t)\mid C(t)=n]
  &=\frac{1+a_t-m_t}{\sqrt n}+(m_t-\kappa_N)\sqrt n,\notag\\
  \VV[Z(t)\mid C(t)=n]
  &=\frac{a_t+(n-1)v_t}{n}.
  \label{supp:eq:finite-binary-Z}
\end{align}
The mixing law of $C(t)$ given $C(t)>0$ is geometric on the positive integers with parameter
$\rho(t)$ from \eqref{eq:binary-geometric-law}.
\end{corollary}

\begin{proof}
In \eqref{supp:eq:N-conditional-sum-representation} the independent remainder $R_t$ has mean
$1+a_t$ and variance $a_t$. The conditional moments in \eqref{supp:eq:finite-binary-Z}
follow by centring and scaling. Dividing \eqref{eq:binary-geometric-law} by $u(t)$ gives the
mixing law. To obtain the variance on non-empty populations, average the conditional
variance and add the variance of the conditional mean. The geometric tail makes both terms
finite.
\end{proof}

The mean of the ratio plotted in Figure~\ref{fig:K_N_time} depends on the geometric law of
$C(t)$ given $C(t)>0$ only through its reciprocal moment.
\begin{corollary}
\label{supp:cor:finite-binary-ratio}
For $t>0$,
\begin{equation}
  \label{supp:eq:finite-ratio-mean}
  \EE\left[\frac{N(t)}{C(t)}\,\middle|\,C(t)>0\right]
  =m_t+(1+a_t-m_t)\frac{-\rho(t)\log\rho(t)}{1-\rho(t)}.
\end{equation}
\end{corollary}

\begin{proof}
Proposition~\ref{supp:prop:conditional-decomposition-N} gives
$\EE[N(t)/C(t)\mid C(t)=n]=m_t+(1+a_t-m_t)/n$.
Since $0<\rho(t)<1$ for $t>0$, the geometric series identity implies
\begin{equation*}
  \EE[C^{-1}(t)\mid C(t)>0]
  =\sum_{n\ge1}\frac{\rho(t)\{1-\rho(t)\}^{n-1}}{n}
  =\frac{-\rho(t)\log\rho(t)}{1-\rho(t)}.
\end{equation*}
Averaging the conditional mean proves \eqref{supp:eq:finite-ratio-mean}.
\end{proof}

At $t=0$ we have $C(0)=N(0)=1$. Although $J_0(1)=0$, \eqref{supp:eq:finite-ratio-mean}
extends continuously to $t=0$ with value one, since $a_t\to0$, $m_t\to2$ and
$-\rho(t)\log\rho(t)/(1-\rho(t))\to1$ as $t\downarrow0$.

\subsection{Conditioning on the number of positive families}
\label{supp:sec:compositions}
Theorem~\ref{thm:binary-sharp-collision} gives the largest risk over all durations. At a
specified duration, the simulator already generates the number of positive families
$B_{k,s}$ and their total size $S_k(s)$ in \eqref{eq:exact-binary-continuation}. These two
draws suffice to evaluate the conditional collision probability using $\omega_K$ from
Section~\ref{sec:application}.

Fix $s>0$ and consider only conditioning events of positive probability. Given
$B_{k,s}=\ell\ge1$, the positive family sizes are independent geometric variables. Their
joint probability depends only on their sum. Given also $S_k(s)=m$, all positive
compositions of $m$ into $\ell$ parts are therefore equally likely. For $m\ge\ell\ge K$,
\eqref{eq:conditional-exact-collision} gives
\begin{equation}
  \label{supp:eq:binary-composition-collision}
  \PP_k(E_{k,s,K}^{\,c}\mid B_{k,s}=\ell,S_k(s)=m)
  =\frac{(\ell)_K}{(m)_K}
  \frac{\binom{m+K-1}{\ell+K-1}}{\binom{m-1}{\ell-1}}
  =\frac{\omega_K(\ell)}{\omega_K(m)}.
\end{equation}
For $K$ specified distinct families the sum of the products of their sizes over all positive
compositions is the coefficient of $z^m$ in
\begin{equation*}
  \left(\frac{z}{(1-z)^{2}}\right)^K
  \left(\frac{z}{1-z}\right)^{\ell-K}
  =\frac{z^\ell}{(1-z)^{\ell+K}}.
\end{equation*}
This coefficient is $\binom{m+K-1}{\ell+K-1}$. There are $(\ell)_K$ ordered choices of
families and $\binom{m-1}{\ell-1}$ compositions, giving the first expression in
\eqref{supp:eq:binary-composition-collision}. Cancelling factorials gives the second. For
$1\le\ell<K\le m$ every feasible sample has a collision and $\omega_K(\ell)/\omega_K(m)=0$.

\renewcommand{\bibsection}{\section*{References}\pdfbookmark[1]{References}{supplement-bib}}


\begin{thebibliography}{80}

\bibitem[Abraham and Delmas(2012)]{Abraham_continuum-tree-valued_2012}
R.~Abraham and J.-F. Delmas.
\newblock A continuum-tree-valued {M}arkov process.
\newblock \emph{The Annals of Probability}, 40\penalty0 (3):\penalty0
  1167--1211, 2012.
\newblock \doi{10.1214/11-AOP644}.

\bibitem[Abraham et~al.(2012)Abraham, Delmas, and He]{Abraham_pruning_2012}
R.~Abraham, J.-F. Delmas, and H.~He.
\newblock Pruning {G}alton--{W}atson trees and tree-valued {M}arkov processes.
\newblock \emph{Annales de l'Institut Henri Poincar\'e, Probabilit\'es et
  Statistiques}, 48\penalty0 (3):\penalty0 688--705, 2012.
\newblock \doi{10.1214/11-AIHP423}.

\bibitem[Ahmed et~al.(2026)Ahmed, Foo, and Leder]{Ahmed2026}
A.~Ahmed, J.~Foo, and K.~Leder.
\newblock A central limit theorem for the driver site frequency spectrum, 2026.
\newblock Preprint, \href{https://arxiv.org/abs/2610.32942}{arXiv:2610.32942}.

\bibitem[{Angtuncio Hern{\'a}ndez} et~al.(2026){Angtuncio Hern{\'a}ndez},
  Harris, and Pardo]{Angtuncio2026}
O.~{Angtuncio Hern{\'a}ndez}, S.~C. Harris, and J.~C. Pardo.
\newblock Uniform sampling of multitype continuous-time
  {B}ienaym{\'e}--{G}alton--{W}atson trees, 2026.
\newblock Preprint, \href{https://arxiv.org/abs/2605.11264}{arXiv:2605.11264}.

\bibitem[Athreya and Ney(1972)]{Athreya_branching_1972}
K.~B. Athreya and P.~E. Ney.
\newblock \emph{Branching Processes}, volume 196 of \emph{Die Grundlehren der
  mathematischen Wissenschaften}.
\newblock Springer, Berlin, 1972.
\newblock \doi{10.1007/978-3-642-65371-1}.

\bibitem[Beaumont et~al.(2009)Beaumont, Cornuet, Marin, and
  Robert]{Beaumont_adaptive_2009}
M.~A. Beaumont, J.-M. Cornuet, J.-M. Marin, and C.~P. Robert.
\newblock Adaptive approximate {B}ayesian computation.
\newblock \emph{Biometrika}, 96\penalty0 (4):\penalty0 983--990, 2009.
\newblock \doi{10.1093/biomet/asp052}.

\bibitem[{Berzunza Ojeda} and Connor(2025)]{Berzunza_central_2025}
G.~{Berzunza Ojeda} and H.~Connor.
\newblock Central limit theorem for supercritical {C}rump--{M}ode--{J}agers
  processes counted with non-individual random characteristics, 2025.
\newblock Preprint, \href{https://arxiv.org/abs/2511.19391}{arXiv:2511.19391}.

\bibitem[Bozic et~al.(2010)Bozic, Antal, Ohtsuki, Carter, Kim, Chen, Karchin,
  Kinzler, Vogelstein, and Nowak]{Bozic_accumulation_2010}
I.~Bozic, T.~Antal, H.~Ohtsuki, H.~Carter, D.~Kim, S.~Chen, R.~Karchin, K.~W.
  Kinzler, B.~Vogelstein, and M.~A. Nowak.
\newblock Accumulation of driver and passenger mutations during tumor
  progression.
\newblock \emph{Proceedings of the National Academy of Sciences of the United
  States of America}, 107\penalty0 (43):\penalty0 18545--18550, 2010.
\newblock \doi{10.1073/pnas.1010978107}.

\bibitem[Burkholder(1973)]{Burkholder_distribution_1973}
D.~L. Burkholder.
\newblock Distribution function inequalities for martingales.
\newblock \emph{The Annals of Probability}, 1\penalty0 (1):\penalty0 19--42,
  1973.
\newblock \doi{10.1214/aop/1176997023}.

\bibitem[Cardona-Tob{\'o}n and Palau(2026)]{CardonaPalau2026}
N.~Cardona-Tob{\'o}n and S.~Palau.
\newblock The coalescent of a sample from a linear-fractional branching
  process.
\newblock \emph{Theoretical Population Biology}, 171:\penalty0 22--28, 2026.
\newblock \doi{10.1016/j.tpb.2026.05.001}.

\bibitem[Celentano et~al.(2025)Celentano, DeWitt, Prillo, and
  Song]{Celentano_exact_2025}
M.~Celentano, W.~S. DeWitt, S.~Prillo, and Y.~S. Song.
\newblock Exact and efficient phylodynamic simulation from arbitrarily large
  populations.
\newblock \emph{Proceedings of the National Academy of Sciences of the United
  States of America}, 122\penalty0 (20), 2025.
\newblock \doi{10.1073/pnas.2412978122}.
\newblock Article e2412978122.

\bibitem[Charmoy et~al.(2017)Charmoy, Croydon, and
  Hambly]{Charmoy_central_2017}
P.~H.~A. Charmoy, D.~A. Croydon, and B.~M. Hambly.
\newblock Central limit theorems for the spectra of classes of random fractals.
\newblock \emph{Transactions of the American Mathematical Society},
  369\penalty0 (12):\penalty0 8967--9013, 2017.
\newblock \doi{10.1090/tran/7147}.

\bibitem[Cheek(2022)]{Cheek2022}
D.~Cheek.
\newblock The coalescent tree of a {M}arkov branching process with generalised
  logistic growth.
\newblock \emph{Journal of Mathematical Biology}, 84\penalty0 (5):\penalty0 33,
  2022.
\newblock \doi{10.1007/s00285-022-01735-1}.

\bibitem[Chen and Chen(2013)]{chen_asymptotic_2013}
H.~Chen and K.~Chen.
\newblock Asymptotic distributions of coalescence times and ancestral lineage
  numbers for populations with temporally varying size.
\newblock \emph{Genetics}, 194\penalty0 (3):\penalty0 721--736, 2013.
\newblock \doi{10.1534/genetics.113.151522}.

\bibitem[Contador and Hanlon(2025)]{Contador2025}
G.~Contador and B.~M. Hanlon.
\newblock Sampling distributions and estimation for multi-type branching
  processes.
\newblock \emph{Communications in Statistics---Theory and Methods}, 54\penalty0
  (23):\penalty0 7527--7552, 2025.
\newblock \doi{10.1080/03610926.2025.2477291}.

\bibitem[Dean and Horton(2025)]{DeanHorton}
C.~B.~C. Dean and E.~Horton.
\newblock Functional central limit theorems for non-local branching {M}arkov
  processes, 2025.
\newblock Preprint,
  \href{https://arxiv.org/abs/2502.19382v2}{arXiv:2502.19382v2}, revised June
  2026.

\bibitem[Dieselhorst and Berg(2026)]{dieselhorst_information_2026}
T.~Dieselhorst and J.~Berg.
\newblock Phylodynamics of somatic evolution: A likelihood-based approach for
  cellular reproduction.
\newblock \emph{Molecular Biology and Evolution}, 43\penalty0 (2), 2026.
\newblock \doi{10.1093/molbev/msag002}.
\newblock Article msag002.

\bibitem[Dram{\'e} and Pardoux(2026)]{DramePardoux2026}
I.~Dram{\'e} and E.~Pardoux.
\newblock Functional law of large numbers and central limit theorem for
  {C}rump--{M}ode--{J}agers branching processes.
\newblock \emph{Statistics \& Probability Letters}, 239:\penalty0 110916, 2026.
\newblock \doi{10.1016/j.spl.2026.110916}.

\bibitem[Durrett(1978)]{Durrett1978}
R.~T. Durrett.
\newblock The genealogy of critical branching processes.
\newblock \emph{Stochastic Processes and their Applications}, 8\penalty0
  (1):\penalty0 101--116, 1978.
\newblock \doi{10.1016/0304-4149(78)90071-6}.

\bibitem[Etheridge et~al.(2006)Etheridge, Pfaffelhuber, and
  Wakolbinger]{EPW2006}
A.~Etheridge, P.~Pfaffelhuber, and A.~Wakolbinger.
\newblock An approximate sampling formula under genetic hitchhiking.
\newblock \emph{The Annals of Applied Probability}, 16\penalty0 (2):\penalty0
  685--729, 2006.
\newblock \doi{10.1214/105051606000000114}.

\bibitem[Fleischmann and Siegmund-Schultze(1977)]{Fleischmann_structure_1977}
K.~Fleischmann and R.~Siegmund-Schultze.
\newblock The structure of reduced critical {G}alton--{W}atson processes.
\newblock \emph{Mathematische Nachrichten}, 79\penalty0 (1):\penalty0 233--241,
  1977.
\newblock \doi{10.1002/mana.19770790121}.

\bibitem[Frazier et~al.(2018)Frazier, Martin, Robert, and
  Rousseau]{frazier_abc_2018}
D.~T. Frazier, G.~M. Martin, C.~P. Robert, and J.~Rousseau.
\newblock Asymptotic properties of approximate {B}ayesian computation.
\newblock \emph{Biometrika}, 105\penalty0 (3):\penalty0 593--607, 2018.
\newblock \doi{10.1093/biomet/asy027}.

\bibitem[Grosjean and Huillet(2018)]{GrosjeanHuillet2018}
N.~Grosjean and T.~Huillet.
\newblock On the genealogy and coalescence times of
  {B}ienaym\'e--{G}alton--{W}atson branching processes.
\newblock \emph{Stochastic Models}, 34\penalty0 (1):\penalty0 1--24, 2018.
\newblock \doi{10.1080/15326349.2017.1375958}.

\bibitem[Gunnarsson et~al.(2025)Gunnarsson, Leder, and Zhang]{Gunnarsson2025}
E.~B. Gunnarsson, K.~Leder, and X.~Zhang.
\newblock Limit theorems for the site frequency spectrum of neutral mutations
  in an exponentially growing population.
\newblock \emph{Stochastic Processes and their Applications}, 182:\penalty0
  104565, 2025.
\newblock \doi{10.1016/j.spa.2025.104565}.

\bibitem[Harris et~al.(2020)Harris, Johnston, and
  Roberts]{harris_coalescent_2020}
S.~C. Harris, S.~G.~G. Johnston, and M.~I. Roberts.
\newblock The coalescent structure of continuous-time {G}alton--{W}atson trees.
\newblock \emph{The Annals of Applied Probability}, 30\penalty0 (3):\penalty0
  1368--1414, 2020.
\newblock \doi{10.1214/19-AAP1532}.

\bibitem[Harris et~al.(2024)Harris, Johnston, and Pardo]{HarrisPardo2024}
S.~C. Harris, S.~G.~G. Johnston, and J.~C. Pardo.
\newblock Universality classes for the coalescent structure of heavy-tailed
  {G}alton--{W}atson trees.
\newblock \emph{The Annals of Probability}, 52\penalty0 (2):\penalty0 387--433,
  2024.
\newblock \doi{10.1214/23-AOP1664}.

\bibitem[Harris et~al.(2026)Harris, Kagan, and Pardo]{HarrisKagan2026}
S.~C. Harris, A.~Kagan, and J.~C. Pardo.
\newblock Individuals sampled at constant rate along branches of
  {G}alton--{W}atson trees, 2026.
\newblock Preprint, \href{https://arxiv.org/abs/2612.27801}{arXiv:2612.27801}.

\bibitem[He and Ottolini(2023)]{HeOttolini2023}
J.~He and A.~Ottolini.
\newblock Card guessing and the birthday problem for sampling without
  replacement.
\newblock \emph{The Annals of Applied Probability}, 33\penalty0 (6B):\penalty0
  5208--5232, 2023.
\newblock \doi{10.1214/23-AAP1946}.

\bibitem[He et~al.(2026)He, Hautphenne, and Chan]{HeHautphenneChan2026}
M.~He, S.~Hautphenne, and Y.-B. Chan.
\newblock Approximate {B}ayesian computation for {M}arkovian binary trees in
  phylogenetics.
\newblock \emph{Journal of Theoretical Biology}, 616:\penalty0 112246, 2026.
\newblock \doi{10.1016/j.jtbi.2025.112246}.

\bibitem[Heinzel and Schweinsberg(2026)]{Heinzel_growth_2026}
C.~S. Heinzel and J.~Schweinsberg.
\newblock Estimating the growth rate of a birth and death process using data
  from a small sample.
\newblock \emph{Bulletin of Mathematical Biology}, 88\penalty0 (5), 2026.
\newblock \doi{10.1007/s11538-026-01626-2}.
\newblock Article 72.

\bibitem[Henry(2017)]{Henry2017}
B.~Henry.
\newblock Central limit theorem for supercritical binary homogeneous
  {C}rump--{M}ode--{J}agers processes.
\newblock \emph{ESAIM: Probability and Statistics}, 21:\penalty0 113--137,
  2017.
\newblock \doi{10.1051/ps/2016029}.

\bibitem[Hermange et~al.(2022)Hermange, Rakotonirainy, Bentriou, Tisserand,
  El-Khoury, Girodon, Marzac, Vainchenker, Plo, and
  Courn\`ede]{hermange_initiation_2022}
G.~Hermange, A.~Rakotonirainy, M.~Bentriou, A.~Tisserand, M.~El-Khoury,
  F.~Girodon, C.~Marzac, W.~Vainchenker, I.~Plo, and P.-H. Courn\`ede.
\newblock Inferring the initiation and development of myeloproliferative
  neoplasms.
\newblock \emph{Proceedings of the National Academy of Sciences of the United
  States of America}, 119\penalty0 (37), 2022.
\newblock \doi{10.1073/pnas.2120374119}.
\newblock Article e2120374119.

\bibitem[Hermange et~al.(2023)Hermange, Courn\`ede, and
  Plo]{Hermange_optimizing_2023}
G.~Hermange, P.-H. Courn\`ede, and I.~Plo.
\newblock Optimizing {IFN} alpha therapy against myeloproliferative neoplasms.
\newblock \emph{Journal of Pharmacology and Experimental Therapeutics},
  387\penalty0 (1):\penalty0 31--43, 2023.
\newblock \doi{10.1124/jpet.122.001561}.

\bibitem[Hermange et~al.(2024)Hermange, Vainchenker, Plo, and
  Courn\`ede]{hermange_minimal_dose_2024}
G.~Hermange, W.~Vainchenker, I.~Plo, and P.-H. Courn\`ede.
\newblock Mathematical modelling, selection and hierarchical inference to
  determine the minimal dose in {IFN}$\alpha$ therapy against
  myeloproliferative neoplasms.
\newblock \emph{Mathematical Medicine and Biology: A Journal of the IMA},
  41\penalty0 (2):\penalty0 110--134, 2024.
\newblock \doi{10.1093/imammb/dqae006}.

\bibitem[Holmgren and Janson(2017)]{HolmgrenJanson2017}
C.~Holmgren and S.~Janson.
\newblock Fringe trees, {C}rump--{M}ode--{J}agers branching processes and
  $m$-ary search trees.
\newblock \emph{Probability Surveys}, 14:\penalty0 53--154, 2017.
\newblock \doi{10.1214/16-PS272}.

\bibitem[Hyrien and Yanev(2024)]{Hyrien_branching_2024}
O.~Hyrien and N.~M. Yanev.
\newblock A branching stochastic evolutionary model of the {B}-cell repertoire.
\newblock \emph{Journal of Mathematical Biology}, 89\penalty0 (1):\penalty0 10,
  2024.
\newblock \doi{10.1007/s00285-024-02102-y}.

\bibitem[Igelbrink and Ischebeck(2024)]{Igelbrink_ancestral_2024}
J.~L. Igelbrink and J.~Ischebeck.
\newblock Ancestral reproductive bias in continuous-time branching trees under
  various sampling schemes.
\newblock \emph{Journal of Mathematical Biology}, 89\penalty0 (1):\penalty0 11,
  2024.
\newblock \doi{10.1007/s00285-024-02105-9}.

\bibitem[Iksanov et~al.(2021)Iksanov, Kolesko, and Meiners]{IKMmart}
A.~Iksanov, K.~Kolesko, and M.~Meiners.
\newblock Gaussian fluctuations and a law of the iterated logarithm for
  {N}erman's martingale in the supercritical general branching process.
\newblock \emph{Electronic Journal of Probability}, 26:\penalty0 1--22, 2021.
\newblock \doi{10.1214/21-EJP727}.
\newblock Article 160.

\bibitem[Iksanov et~al.(2024)Iksanov, Kolesko, and
  Meiners]{Iksanov_asymptotic_2024}
A.~Iksanov, K.~Kolesko, and M.~Meiners.
\newblock Asymptotic fluctuations in supercritical {C}rump--{M}ode--{J}agers
  processes.
\newblock \emph{The Annals of Probability}, 52\penalty0 (4):\penalty0
  1538--1606, 2024.
\newblock \doi{10.1214/24-AOP1697}.

\bibitem[Jacod and Shiryaev(2003)]{Jacod_limit_2003}
J.~Jacod and A.~N. Shiryaev.
\newblock \emph{Limit Theorems for Stochastic Processes}, volume 288 of
  \emph{Grundlehren der mathematischen Wissenschaften}.
\newblock Springer, Berlin, second edition, 2003.
\newblock \doi{10.1007/978-3-662-05265-5}.

\bibitem[Jagers and Nerman(1984{\natexlab{a}})]{JNcomposition1984}
P.~Jagers and O.~Nerman.
\newblock The growth and composition of branching populations.
\newblock \emph{Advances in Applied Probability}, 16\penalty0 (2):\penalty0
  221--259, 1984{\natexlab{a}}.
\newblock \doi{10.2307/1427068}.

\bibitem[Jagers and Nerman(1984{\natexlab{b}})]{Jagers_growth_1984}
P.~Jagers and O.~Nerman.
\newblock Limit theorems for sums determined by branching and other
  exponentially growing processes.
\newblock \emph{Stochastic Processes and their Applications}, 17\penalty0
  (1):\penalty0 47--71, 1984{\natexlab{b}}.
\newblock \doi{10.1016/0304-4149(84)90311-9}.

\bibitem[Janson(2004)]{Janson2004}
S.~Janson.
\newblock Functional limit theorems for multitype branching processes and
  generalized {P}\'olya urns.
\newblock \emph{Stochastic Processes and their Applications}, 110\penalty0
  (2):\penalty0 177--245, 2004.
\newblock \doi{10.1016/j.spa.2003.12.002}.

\bibitem[Janzen et~al.(2015)Janzen, H{\"o}hna, and Etienne]{Janzen2015}
T.~Janzen, S.~H{\"o}hna, and R.~S. Etienne.
\newblock Approximate {B}ayesian {C}omputation of diversification rates from
  molecular phylogenies: introducing a new efficient summary statistic, the
  {nLTT}.
\newblock \emph{Methods in Ecology and Evolution}, 6\penalty0 (5):\penalty0
  566--575, 2015.
\newblock \doi{10.1111/2041-210X.12350}.

\bibitem[Joffe and Waugh(1982)]{JoffeWaugh1982}
A.~Joffe and W.~A.~{\relax O'N}. Waugh.
\newblock Exact distributions of kin numbers in a {G}alton--{W}atson process.
\newblock \emph{Journal of Applied Probability}, 19\penalty0 (4):\penalty0
  767--775, 1982.
\newblock \doi{10.2307/3213829}.

\bibitem[Johnson et~al.(2023)Johnson, Shuai, Schweinsberg, and
  Curtius]{Johnson_cloneRate_2023}
B.~Johnson, Y.~Shuai, J.~Schweinsberg, and K.~Curtius.
\newblock {cloneRate}: fast estimation of single-cell clonal dynamics using
  coalescent theory.
\newblock \emph{Bioinformatics}, 39\penalty0 (9), 2023.
\newblock \doi{10.1093/bioinformatics/btad561}.
\newblock Article btad561.

\bibitem[Johnston(2019)]{Johnston2019}
S.~G.~G. Johnston.
\newblock The genealogy of {G}alton--{W}atson trees.
\newblock \emph{Electronic Journal of Probability}, 24\penalty0 (94):\penalty0
  1--35, 2019.
\newblock \doi{10.1214/19-EJP355}.

\bibitem[Johnston and Lambert(2023)]{johnston_coalescent_2021}
S.~G.~G. Johnston and A.~Lambert.
\newblock The coalescent structure of uniform and {P}oisson samples from
  multitype branching processes.
\newblock \emph{The Annals of Applied Probability}, 33\penalty0 (6A):\penalty0
  4820--4857, 2023.
\newblock \doi{10.1214/23-AAP1934}.

\bibitem[Kelleher et~al.(2018)Kelleher, Thornton, Ashander, and
  Ralph]{Kelleher2018}
J.~Kelleher, K.~R. Thornton, J.~Ashander, and P.~L. Ralph.
\newblock Efficient pedigree recording for fast population genetics simulation.
\newblock \emph{PLoS Computational Biology}, 14\penalty0 (11):\penalty0
  e1006581, 2018.
\newblock \doi{10.1371/journal.pcbi.1006581}.

\bibitem[Kimmel and Axelrod(2015)]{Kimmel_branching_2015}
M.~Kimmel and D.~E. Axelrod.
\newblock \emph{Branching Processes in Biology}, volume~19 of
  \emph{Interdisciplinary Applied Mathematics}.
\newblock Springer, New York, second edition, 2015.
\newblock \doi{10.1007/978-1-4939-1559-0}.

\bibitem[King et~al.(2022)King, Lin, and Ionides]{King2022}
A.~A. King, Q.~Lin, and E.~L. Ionides.
\newblock {M}arkov genealogy processes.
\newblock \emph{Theoretical Population Biology}, 143:\penalty0 77--91, 2022.
\newblock \doi{10.1016/j.tpb.2021.11.003}.

\bibitem[King et~al.(2026)King, Lin, and Ionides]{King2026}
A.~A. King, Q.~Lin, and E.~L. Ionides.
\newblock Exact phylodynamic likelihood via structured {M}arkov genealogy
  processes.
\newblock \emph{Theoretical Population Biology}, 171:\penalty0 79--105, 2026.
\newblock \doi{10.1016/j.tpb.2026.07.002}.

\bibitem[Kolesko and Sava-Huss(2025)]{KoleskoSavaHuss2025}
K.~Kolesko and E.~Sava-Huss.
\newblock {G}aussian fluctuations for the two-urn model.
\newblock \emph{Advances in Applied Probability}, 57\penalty0 (2):\penalty0
  607--641, 2025.
\newblock \doi{10.1017/apr.2024.37}.

\bibitem[Kolesko et~al.(2026{\natexlab{a}})Kolesko, Ko{\l}odziejska, and
  Meiners]{Kolesko_multitype_2026}
K.~Kolesko, A.~Ko{\l}odziejska, and M.~Meiners.
\newblock Asymptotic fluctuations in supercritical multi-type
  {C}rump--{M}ode--{J}agers processes, 2026{\natexlab{a}}.
\newblock Preprint, \href{https://arxiv.org/abs/2607.22414}{arXiv:2607.22414}.

\bibitem[Kolesko et~al.(2026{\natexlab{b}})Kolesko, Meiners, and
  Tomic]{KMT2026}
K.~Kolesko, M.~Meiners, and I.~Tomic.
\newblock Asymptotic expansions of solutions to {M}arkov renewal equations and
  their application to general branching processes.
\newblock \emph{Journal of Mathematical Analysis and Applications},
  564\penalty0 (1):\penalty0 130839, 2026{\natexlab{b}}.
\newblock \doi{10.1016/j.jmaa.2026.130839}.

\bibitem[Krasnowska et~al.(2026)Krasnowska, Jenkins, and
  Johansen]{Krasnowska2026}
J.~Krasnowska, P.~Jenkins, and A.~Johansen.
\newblock On the coalescence time distribution in multi-type supercritical
  branching processes, 2026.
\newblock Preprint, \href{https://arxiv.org/abs/2603.11990}{arXiv:2603.11990}.

\bibitem[Lambert(2003)]{Lambert2003}
A.~Lambert.
\newblock Coalescence times for the branching process.
\newblock \emph{Advances in Applied Probability}, 35\penalty0 (4):\penalty0
  1071--1089, 2003.
\newblock \doi{10.1239/aap/1067436335}.

\bibitem[Lambert(2008)]{lambert_population_2008}
A.~Lambert.
\newblock Population dynamics and random genealogies.
\newblock \emph{Stochastic Models}, 24\penalty0 (sup1):\penalty0 45--163, 2008.
\newblock \doi{10.1080/15326340802437728}.

\bibitem[Lambert(2018)]{lambert_coalescent_2018}
A.~Lambert.
\newblock The coalescent of a sample from a binary branching process.
\newblock \emph{Theoretical Population Biology}, 122:\penalty0 30--35, 2018.
\newblock \doi{10.1016/j.tpb.2018.04.005}.

\bibitem[Lambert and Popovic(2013)]{LambertPopovic2013}
A.~Lambert and L.~Popovic.
\newblock The coalescent point process of branching trees.
\newblock \emph{The Annals of Applied Probability}, 23\penalty0 (1):\penalty0
  99--144, 2013.
\newblock \doi{10.1214/11-AAP820}.

\bibitem[Lambert and Stadler(2013)]{lambert_birthdeath_2013}
A.~Lambert and T.~Stadler.
\newblock Birth--death models and coalescent point processes: The shape and
  probability of reconstructed phylogenies.
\newblock \emph{Theoretical Population Biology}, 90:\penalty0 113--128, 2013.
\newblock \doi{10.1016/j.tpb.2013.10.002}.

\bibitem[Le(2014)]{Le2014}
V.~Le.
\newblock Coalescence times for the {B}ienaym{\'e}--{G}alton--{W}atson process.
\newblock \emph{Journal of Applied Probability}, 51\penalty0 (1):\penalty0
  209--218, 2014.
\newblock \doi{10.1239/jap/1395771424}.

\bibitem[Maki and McDunnough(1989)]{Maki1989}
E.~Maki and P.~McDunnough.
\newblock Sampling a branching tree.
\newblock \emph{Stochastic Processes and their Applications}, 31\penalty0
  (2):\penalty0 283--305, 1989.
\newblock \doi{10.1016/0304-4149(89)90093-8}.

\bibitem[Mase(1992)]{Mase1992}
S.~Mase.
\newblock Approximations to the birthday problem with unequal occurrence
  probabilities and their application to the surname problem in {J}apan.
\newblock \emph{Annals of the Institute of Statistical Mathematics},
  44\penalty0 (3):\penalty0 479--499, 1992.
\newblock \doi{10.1007/BF00050700}.

\bibitem[Moreno et~al.(2024)Moreno, {Rodriguez Papa}, and Dolson]{Moreno2024}
M.~A. Moreno, S.~{Rodriguez Papa}, and E.~Dolson.
\newblock Analysis of phylogeny tracking algorithms for serial and multiprocess
  applications, 2024.
\newblock Preprint, \href{https://arxiv.org/abs/2403.00246}{arXiv:2403.00246}.

\bibitem[Nerman(1981)]{Nerman_convergence_1981}
O.~Nerman.
\newblock On the convergence of supercritical general ({C-M-J}) branching
  processes.
\newblock \emph{Zeitschrift f\"ur Wahrscheinlichkeitstheorie und Verwandte
  Gebiete}, 57\penalty0 (3):\penalty0 365--395, 1981.
\newblock \doi{10.1007/BF00534830}.

\bibitem[O'Connell(1995)]{OConnell1995}
N.~O'Connell.
\newblock The genealogy of branching processes and the age of our most recent
  common ancestor.
\newblock \emph{Advances in Applied Probability}, 27\penalty0 (2):\penalty0
  418--442, 1995.
\newblock \doi{10.2307/1427834}.

\bibitem[Popovic(2004)]{Popovic2004}
L.~Popovic.
\newblock Asymptotic genealogy of a critical branching process.
\newblock \emph{The Annals of Applied Probability}, 14\penalty0 (4):\penalty0
  2120--2148, 2004.
\newblock \doi{10.1214/105051604000000486}.

\bibitem[Schulte-Geers(2014)]{SchulteGeers2014}
E.~Schulte-Geers.
\newblock On ({M}ulti)-collision times, 2014.
\newblock Preprint, \href{https://arxiv.org/abs/1402.5547}{arXiv:1402.5547}.

\bibitem[Schweinsberg and Shuai(2025)]{SchweinsbergShuai2025}
J.~Schweinsberg and Y.~Shuai.
\newblock Asymptotics for the site frequency spectrum associated with the
  genealogy of a birth and death process.
\newblock \emph{The Annals of Applied Probability}, 35\penalty0 (1):\penalty0
  99--141, 2025.
\newblock \doi{10.1214/24-AAP2110}.

\bibitem[Snyder et~al.(2026)Snyder, Andersen, Gudmand-H{\o}yer, Larsen, Skov,
  Kj{\ae}r, Eickhardt-Dalb{\o}ge, Knudsen, Ellervik, Hasselbalch, Ottesen, and
  Stiehl]{Snyder_mathematical_2026}
J.~Snyder, M.~Andersen, J.~Gudmand-H{\o}yer, M.~K. Larsen, V.~Skov,
  L.~Kj{\ae}r, C.~S. Eickhardt-Dalb{\o}ge, T.~A. Knudsen, C.~Ellervik, H.~C.
  Hasselbalch, J.~T. Ottesen, and T.~Stiehl.
\newblock Mathematical modeling of {JAK2V617F} clonal expansion in a general
  population cohort.
\newblock \emph{Proceedings of the National Academy of Sciences of the United
  States of America}, 123\penalty0 (25), 2026.
\newblock \doi{10.1073/pnas.2507773123}.
\newblock Article e2507773123.

\bibitem[Stadler(2009)]{stadler_incomplete_2009}
T.~Stadler.
\newblock On incomplete sampling under birth--death models and connections to
  the sampling-based coalescent.
\newblock \emph{Journal of Theoretical Biology}, 261\penalty0 (1):\penalty0
  58--66, 2009.
\newblock \doi{10.1016/j.jtbi.2009.07.018}.

\bibitem[Toni et~al.(2009)Toni, Welch, Strelkowa, Ipsen, and
  Stumpf]{Toni_approximate_2009}
T.~Toni, D.~Welch, N.~Strelkowa, A.~Ipsen, and M.~P.~H. Stumpf.
\newblock Approximate {B}ayesian computation scheme for parameter inference and
  model selection in dynamical systems.
\newblock \emph{Journal of the Royal Society Interface}, 6\penalty0
  (31):\penalty0 187--202, 2009.
\newblock \doi{10.1098/rsif.2008.0172}.

\bibitem[{Van Egeren} et~al.(2021){Van Egeren}, Escabi, Nguyen, Liu, Reilly,
  Patel, Kamaz, Kalyva, DeAngelo, Galinsky, Wadleigh, Winer, Luskin, Stone,
  Garcia, Hobbs, Camargo, Michor, Mullally, Cortes-Ciriano, and
  Hormoz]{VanEgeren_reconstructing_2021}
D.~{Van Egeren}, J.~Escabi, M.~Nguyen, S.~Liu, C.~R. Reilly, S.~Patel,
  B.~Kamaz, M.~Kalyva, D.~J. DeAngelo, I.~Galinsky, M.~Wadleigh, E.~S. Winer,
  M.~R. Luskin, R.~M. Stone, J.~S. Garcia, G.~S. Hobbs, F.~D. Camargo,
  F.~Michor, A.~Mullally, I.~Cortes-Ciriano, and S.~Hormoz.
\newblock Reconstructing the lineage histories and differentiation trajectories
  of individual cancer cells in myeloproliferative neoplasms.
\newblock \emph{Cell Stem Cell}, 28\penalty0 (3):\penalty0 514--523.e9, 2021.
\newblock \doi{10.1016/j.stem.2021.02.001}.

\bibitem[Vatutin(1994)]{vatutin_total_1994}
V.~A. Vatutin.
\newblock The total number of particles in a reduced {B}ellman--{H}arris
  branching process.
\newblock \emph{Theory of Probability and Its Applications}, 38\penalty0
  (3):\penalty0 567--571, 1994.
\newblock \doi{10.1137/1138059}.

\bibitem[Villa et~al.(2025)Villa, Maini, Browning, Jenner, Hamis, and
  Cassidy]{Villa_reducing_2025}
C.~Villa, P.~K. Maini, A.~P. Browning, A.~L. Jenner, S.~Hamis, and T.~Cassidy.
\newblock Reducing phenotype-structured partial differential equations models
  of cancer evolution to systems of ordinary differential equations: a
  generalised moment dynamics approach.
\newblock \emph{Journal of Mathematical Biology}, 91\penalty0 (2):\penalty0 22,
  2025.
\newblock \doi{10.1007/s00285-025-02246-5}.

\bibitem[Waugh(1981)]{Waugh1981}
W.~A.~{\relax O'N}. Waugh.
\newblock Application of the {G}alton--{W}atson process to the kin number
  problem.
\newblock \emph{Advances in Applied Probability}, 13\penalty0 (4):\penalty0
  631--649, 1981.
\newblock \doi{10.2307/1426964}.

\bibitem[Williams et~al.(2022)Williams, Lee, Mitchell, Moore, Baxter, Hewinson,
  Dawson, Menzies, Godfrey, Green, Campbell, and Nangalia]{Williams_life_2022}
N.~Williams, J.~Lee, E.~Mitchell, L.~Moore, E.~J. Baxter, J.~Hewinson, K.~J.
  Dawson, A.~Menzies, A.~L. Godfrey, A.~R. Green, P.~J. Campbell, and
  J.~Nangalia.
\newblock Life histories of myeloproliferative neoplasms inferred from
  phylogenies.
\newblock \emph{Nature}, 602\penalty0 (7895):\penalty0 162--168, 2022.
\newblock \doi{10.1038/s41586-021-04312-6}.

\bibitem[Yakymiv(1981)]{yakymiv_reduced_1981}
A.~L. Yakymiv.
\newblock Reduced branching processes.
\newblock \emph{Theory of Probability and Its Applications}, 25\penalty0
  (3):\penalty0 584--588, 1981.
\newblock \doi{10.1137/1125069}.

\bibitem[Yakymiv(1986)]{yakymiv_asymptotic_1986}
A.~L. Yakymiv.
\newblock Asymptotic properties of subcritical and supercritical reduced
  branching processes.
\newblock \emph{Theory of Probability and Its Applications}, 30\penalty0
  (1):\penalty0 201--206, 1986.
\newblock \doi{10.1137/1130027}.

\end{thebibliography}

\begin{thebibliography}{13}

\bibitem[Athreya and Ney(1972)]{supp-Athreya_branching_1972}
K.~B. Athreya and P.~E. Ney.
\newblock \emph{Branching Processes}, volume 196 of \emph{Die Grundlehren der
  mathematischen Wissenschaften}.
\newblock Springer, Berlin, 1972.
\newblock \doi{10.1007/978-3-642-65371-1}.

\bibitem[Blackwell(1953)]{supp-Blackwell1953}
D.~Blackwell.
\newblock Extension of a renewal theorem.
\newblock \emph{Pacific Journal of Mathematics}, 3\penalty0 (2):\penalty0
  315--320, 1953.
\newblock \doi{10.2140/pjm.1953.3.315}.

\bibitem[Bokma et~al.(2012)Bokma, van~den Brink, and Stadler]{supp-Bokma2012}
F.~Bokma, V.~van~den Brink, and T.~Stadler.
\newblock Unexpectedly many extinct hominins.
\newblock \emph{Evolution}, 66\penalty0 (9):\penalty0 2969--2974, 2012.
\newblock \doi{10.1111/j.1558-5646.2012.01660.x}.

\bibitem[Charmoy et~al.(2017)Charmoy, Croydon, and
  Hambly]{supp-Charmoy_central_2017}
P.~H.~A. Charmoy, D.~A. Croydon, and B.~M. Hambly.
\newblock Central limit theorems for the spectra of classes of random fractals.
\newblock \emph{Transactions of the American Mathematical Society},
  369\penalty0 (12):\penalty0 8967--9013, 2017.
\newblock \doi{10.1090/tran/7147}.

\bibitem[Chung and Wolfowitz(1952)]{supp-ChungWolfowitz1952}
K.~L. Chung and J.~Wolfowitz.
\newblock On a limit theorem in renewal theory.
\newblock \emph{Annals of Mathematics}, 55\penalty0 (1):\penalty0 1--6, 1952.
\newblock \doi{10.2307/1969414}.

\bibitem[Contador and Hanlon(2025)]{supp-Contador2025}
G.~Contador and B.~M. Hanlon.
\newblock Sampling distributions and estimation for multi-type branching
  processes.
\newblock \emph{Communications in Statistics---Theory and Methods}, 54\penalty0
  (23):\penalty0 7527--7552, 2025.
\newblock \doi{10.1080/03610926.2025.2477291}.

\bibitem[Dieselhorst and Stadler(2026)]{supp-DieselhorstStadler2026}
T.~Dieselhorst and T.~Stadler.
\newblock Information on hidden birth events restores identifiability in
  phylodynamic inference, 2026.
\newblock Preprint, \href{https://arxiv.org/abs/2604.17926}{arXiv:2604.17926}.

\bibitem[Gernhard(2008)]{supp-Gernhard2008}
T.~Gernhard.
\newblock The conditioned reconstructed process.
\newblock \emph{Journal of Theoretical Biology}, 253\penalty0 (4):\penalty0
  769--778, 2008.
\newblock \doi{10.1016/j.jtbi.2008.04.005}.

\bibitem[Iksanov et~al.(2024)Iksanov, Kolesko, and
  Meiners]{supp-Iksanov_asymptotic_2024}
A.~Iksanov, K.~Kolesko, and M.~Meiners.
\newblock Asymptotic fluctuations in supercritical {C}rump--{M}ode--{J}agers
  processes.
\newblock \emph{The Annals of Probability}, 52\penalty0 (4):\penalty0
  1538--1606, 2024.
\newblock \doi{10.1214/24-AOP1697}.

\bibitem[Kolesko et~al.(2026)Kolesko, Ko{\l}odziejska, and
  Meiners]{supp-Kolesko_multitype_2026}
K.~Kolesko, A.~Ko{\l}odziejska, and M.~Meiners.
\newblock Asymptotic fluctuations in supercritical multi-type
  {C}rump--{M}ode--{J}agers processes, 2026.
\newblock Preprint, \href{https://arxiv.org/abs/2607.22414}{arXiv:2607.22414}.

\bibitem[Le(2014)]{supp-Le2014}
V.~Le.
\newblock Coalescence times for the {B}ienaym{\'e}--{G}alton--{W}atson process.
\newblock \emph{Journal of Applied Probability}, 51\penalty0 (1):\penalty0
  209--218, 2014.
\newblock \doi{10.1239/jap/1395771424}.

\bibitem[Maki and McDunnough(1989)]{supp-Maki1989}
E.~Maki and P.~McDunnough.
\newblock Sampling a branching tree.
\newblock \emph{Stochastic Processes and their Applications}, 31\penalty0
  (2):\penalty0 283--305, 1989.
\newblock \doi{10.1016/0304-4149(89)90093-8}.

\bibitem[Nee et~al.(1994)Nee, May, and Harvey]{supp-Nee1994}
S.~Nee, R.~M. May, and P.~H. Harvey.
\newblock The reconstructed evolutionary process.
\newblock \emph{Philosophical Transactions of the Royal Society of London.
  Series B, Biological Sciences}, 344\penalty0 (1309):\penalty0 305--311, 1994.
\newblock \doi{10.1098/rstb.1994.0068}.

\end{thebibliography}
\end{document}